\documentclass[11pt,reqno]{amsart}

\usepackage[margin=1.1in]{geometry}
\usepackage{amsmath,amssymb,amsfonts,mathtools}
\usepackage{microtype}
\usepackage{booktabs,array}
\usepackage{tikz}
\usepackage[dvipsnames]{xcolor}
\usepackage[colorlinks=true,citecolor=MidnightBlue,linkcolor=BrickRed,
  urlcolor=RoyalBlue]{hyperref}

\usepackage{bookmark}

\makeatletter
\renewcommand{\part}{\@startsection{part}{0}{\z@}
  {1.5\baselineskip}{.65\baselineskip}{\normalfont\Large\bfseries\centering}}
\makeatother

\numberwithin{equation}{section}

\newtheorem{theorem}{Theorem}[section]
\newtheorem{proposition}[theorem]{Proposition}
\newtheorem{lemma}[theorem]{Lemma}
\newtheorem{corollary}[theorem]{Corollary}
\theoremstyle{definition}
\newtheorem{definition}[theorem]{Definition}
\theoremstyle{remark}

\newcommand{\tr}{\operatorname{Tr}}
\newcommand{\diag}{\operatorname{diag}}
\newcommand{\Var}{\operatorname{Var}}

\newcommand{\ind}[1]{\mathbf{1}_{\{#1\}}}
\newcommand{\ones}{\boldsymbol{1}}
\newcommand{\E}{\mathbb{E}}
\newcommand{\PP}{\mathbb{P}}
\renewcommand{\S}{\ensuremath{\mathsection}}
\newcommand{\C}{\mathbb C}

\newcommand{\M}{\mathcal M}
\newcommand{\U}{\mathcal U}

\newcommand{\dd}{\mathrm d}
\newcommand{\ext}{\mathrm{ext}}

\newcommand{\one}{\mathbf1}
\newcommand{\HS}{\mathrm{HS}}

\newcommand{\Law}{\mathcal L}
\newcommand{\CN}{\mathcal{CN}}

\title[Non-Hermitian Gaussian block band matrices]{Poisson and Ginibre Statistics for Non-Hermitian Gaussian Block Band Matrices}
\author{Yi Han}
\thanks{Department of Mathematics, Massachusetts Institute of Technology,
Cambridge, MA.\newline Email: \texttt{hanyi16@mit.edu}.\newline
Lean~4 formalization of the main results at
\url{https://github.com/hanyi162013-Yihan/NHBandPoisson}.}
\hypersetup{
  pdftitle={Poisson and Ginibre Statistics for Non-Hermitian Gaussian Block Band Matrices},
  pdfauthor={Yi Han}
}

\newcommand{\ipbracket}[1]{\langle #1\rangle}
\DeclareMathOperator{\dist}{dist}

\begin{document}

\begin{abstract}
For a periodic complex Gaussian matrix with three blocks of width
$W$ per block row, the bulk transition occurs at $W\asymp\sqrt N$.
Below this scale eigenvectors localize on scale $W^2$ and unfolded
eigenvalues have Poisson statistics. Above it, block quantum unique
ergodicity and convergence of fixed-order correlations to Ginibre
hold with error $O(\sqrt N/W)$. At criticality the limit at $a$
depends only on the limiting value of $N/[W^2(1-|a|^2)]$. We express
its correlations using Brownian bridges on the positive Hermitian
cone and the unitary group, and obtain Ginibre and Poisson statistics
at the two ends of this family.
At a prescribed critical eigenvalue the block masses converge,
after rescaling, to a normalized exponential of a real Brownian
bridge with a random shift determined by two points on the circle.
\end{abstract}

\maketitle

\section{Introduction and main results}\label{sec:intro}

Random band matrices provide a canonical model for the Anderson
localization--delocalization transition~\cite{anderson,awbook,bourgadesurvey}.
In one dimension, a band matrix of size $N$ and bandwidth $W$ is predicted to
undergo a sharp transition at $W \asymp \sqrt{N}$~\cite{cmi,fm}. Below this
scale, eigenvectors are localized and local eigenvalue statistics are Poisson.
Above it, eigenvectors are delocalized and local statistics match the
corresponding mean-field Gaussian ensemble. In the non-Hermitian setting, each
eigenvalue carries distinct left and right eigenvectors, and the eigenvalues
form a planar point process whose mean-field reference is the infinite Ginibre
process~\cite{gin,hkpv}.

We establish both the eigenvector and local-statistics sides of this transition
for a periodic non-Hermitian Gaussian block band matrix.
For $W \gg \sqrt{N}$ we prove delocalization, block-scale quantum unique
ergodicity, and Ginibre statistics. For $W = o(\sqrt{N})$ we prove
localization on scale $W^2$ and Poisson statistics (with limiting
intensity $1/\pi$ at scale $\sqrt{N}$ when $W \to \infty$). We obtain
the full critical crossover process when $N/W^2 \to \tau \in (0,\infty)$.

\subsection{The model}\label{subsec:model}\label{read:model}

Let $W \ge 1$ and let $N$ be a multiple of $W$ with $N/W \ge 4$. Partition
$\{1,\ldots,N\}$ into $N/W$ consecutive blocks $B_1,\ldots,B_{N/W}$ of size
$W$, with block indices read modulo $N/W$. The matrix
$X \in \mathbb{C}^{N\times N}$ is a periodic block-tridiagonal random matrix
supported on
\[
  \bigcup_{1 \le j \le N/W} B_j \times (B_{j-1} \cup B_j \cup B_{j+1}),
\]
whose nonzero entries are independent centered circular complex Gaussian
random variables of variance $1/(3W)$. In particular, forward and reverse
bonds between adjacent blocks (including the two corner blocks) are
independent. The Hermitian band matrix of~\cite{yy} shares the same variance
profile.

We work throughout in the closed bulk disk
\[
  K_\delta = \{z \in \mathbb{C} : |z|^2 \le 1 - \delta\}
\]
for a fixed margin $0 < \delta < 1$, leaving edge eigenvalues ($|z| \approx 1$)
for future work. We write $q=|z|^2$ for the squared modulus of the
spectral parameter $z$. In Parts~\ref{part:ginibre}
and~\ref{part:critical} the spectral parameter is a bulk center $a$,
since the letters $z_j$ denote the $k$ marked eigenvalues there, that is,
the arguments of the $k$-point correlation function, and $q=|a|^2$. Deleting the two corner blocks of $X$, that is, the couplings between
the first and the last block, gives the ordinary open
chain $X^{\rm op}$. The same construction on a ring of $\ell$ blocks gives
an \emph{ordinary path} (also called an ordinary open chain or ordinary
open box) of $m=W\ell$ sites. This is a block band matrix on $\ell$ blocks in a
row, in which the first and the last block are not coupled. For $X^{\rm op}$, see Theorem~\ref{thm:openloc} for localization.

We write $\mathsf L=\ell=N/W$ for the number of blocks on the ring,
$\mathsf h=N/W^2=\mathsf L/W$ and $r=1-q$.
Table~\ref{tab:regimes} summarizes the main results across all three regimes.

\begin{table}[!htbp]
\centering
\caption{The main results by regime, at bulk energies.}\label{tab:regimes}
\small
\renewcommand{\arraystretch}{1.15}
\begin{tabular}{@{}>{\raggedright\arraybackslash}p{0.2\textwidth}>{\raggedright\arraybackslash}p{0.42\textwidth}>{\raggedright\arraybackslash}p{0.32\textwidth}@{}}
\toprule
Regime & Eigenvectors & Local eigenvalue statistics \\
\midrule
$W/\sqrt{N}\to\infty$ & all bulk eigenvectors are delocalized (Thm.~\ref{wide}). The block masses of a typical eigenline are equidistributed (Cor.~\ref{cor:wide-que}) & Ginibre (Thm.~\ref{thm:gin-bulk}) \\
$N/W^2\to\tau\in(0,\infty)$ & Brownian profile of a marked eigenvector (Thm.~\ref{thm:nb-scalar}) & crossover process $\mathcal{X}_{\tau/(1-q)}$ at energy $a$, $q=|a|^2$ (Thm.~\ref{thm:iv-intro}) \\
$W=o(\sqrt{N})$ & a typical eigenvector carries most of its mass on $O(W^2)$ sites (Thm.~\ref{mass}) & Poisson (Thm.~\ref{thm:bulkppp}) with intensity $1/\pi$ at scale $\sqrt{N}$ if $W\to\infty$ \\
\bottomrule
\end{tabular}
\end{table}

\subsection{Poisson statistics below the square-root scale}\label{subsec:intro-poisson}\label{read:narrow}

Unfolding the eigenvalues in the localized regime requires the infinite-volume
mean eigenvalue density. We first record its properties
(Theorem~\ref{thm:intro-density}) and then state the Poisson limit
(Theorem~\ref{thm:bulkppp}).

\begin{definition}[Mean density]\label{def:density}
For a ring of $m$ sites (a box) and Borel $U$, define
\begin{equation}\label{eq:densitydef}
 \E\#\{j:\lambda_j\in U\}=m\int_U\nu_{W,m}(z)\,d^2z,\qquad
 \nu_W(z)=\lim_{m\to\infty,\ W\mid m}\nu_{W,m}(z)
\end{equation}
when the limit exists.
\end{definition}

Because $\gamma_X := m^{-1}\tr X$ is a circular Gaussian independent of
$X - \gamma_X I$ and shifts all eigenvalues while preserving eigenlines,
$\nu_{W,m}$ is a smooth radial Gaussian convolution. Lemma~\ref{lem:density}
bounds the error $|\nu_{W,m}-\nu_W|$ on $K_\delta$ by $CW^A e^{-cm/W^2}$
for $m\ge CW^2$.

\begin{theorem}[The infinite-volume density]\label{thm:intro-density}
Fix $\delta \in (0,1)$. There is $c_\delta > 0$ such that
$\nu_W(z) \ge c_\delta$ for every $W \ge 1$ and $z \in K_\delta$. For all
sufficiently large $W$,
\begin{equation}\label{eq:bulk-density-limit}
  \sup_{z\in K_\delta} |\pi\nu_W(z) - 1| \le C_\delta W^{-1/2}\log^{5/2}(2W);
\end{equation}
in particular $\nu_W \to 1/\pi$ uniformly on $K_\delta$ as $W \to \infty$.
\end{theorem}

The lower bound follows from Lemma~\ref{lem:density} for bounded $W$
and from Proposition~\ref{prop:growing-density} for growing $W$.
The latter also gives the rate~\eqref{eq:bulk-density-limit}.
By the lower bound, the unfolding scale $(N\nu_W(z))^{-1/2}$ is well defined
throughout the bulk.

\begin{theorem}[Poisson statistics throughout the bulk]\label{thm:bulkppp}
Fix $\delta \in (0,1)$, and suppose that $W = W(N) \ge 1$ satisfies
$W = o(\sqrt{N})$. Then for every $f \in C_c(\mathbb{C})$ with
$f \ge 0$,
\[
  \sup_{z\in K_\delta} \biggl|\E\exp\!\Bigl(-\sum_{j=1}^N
    f\bigl(\sqrt{N\nu_W(z)}(\lambda_j - z)\bigr)\Bigr)
    - \exp\!\Bigl(-\int_{\mathbb{C}} (1 - e^{-f(w)})\,d^2w\Bigr)\biggr|
  \longrightarrow 0.
\]
Hence, for every sequence $z_N \in K_\delta$, the unfolded process
$\sum_{j=1}^N \delta_{\sqrt{N\nu_W(z_N)}(\lambda_j - z_N)}$ converges in law to the
unit-intensity planar Poisson process. If also $W \to \infty$, then
\[
  \sum_{j=1}^N \delta_{\sqrt{N}(\lambda_j - z_N)}
  \ \Longrightarrow\ \mathrm{PPP}(\pi^{-1} d^2w).
\]
The corresponding vectors of counts in disjoint bounded rectangles
also converge in $W_1$ for the $\ell^1$ distance.
\end{theorem}

Theorem~\ref{thm:bulkppp} is proved in Section~\ref{u:end}. The
intensity $1/\pi$ for growing $W$ follows from the first assertion
and Theorem~\ref{thm:intro-density}.

\subsection{Localization of a typical eigenvector}\label{subsec:intro-loc}

To describe a typical eigenvector, let $J$ be uniform on $\{1,\ldots,N\}$
independently of $X$, and write $\mathsf{Q}_z^{\rm R}$ (resp.\
$\mathsf{Q}_z^{\rm L}$) for the conditional law of the right (resp.\ left)
eigenline $[R_J]$ (resp.\ $[L_J]$) given $\lambda_J = z$, in the version
specified by Definition~\ref{def:intensity}. We call this the one-point Palm law.

\begin{theorem}[Mass of a bulk eigenvector]\label{mass}
Fix $z \in K_\delta$ and $0 < \varepsilon < 1/2$. With
$\mathsf{Q}_z^{\rm R}$-probability at least $1 - \varepsilon$, a direction
$[v]$ sampled from $\mathsf{Q}_z^{\rm R}$ admits a cyclic interval
$I \subset \{1,\ldots,N\}$ of at most $C_\delta \varepsilon^{-2}\log^2(2/\varepsilon) W(W+1)$ sites
such that $\|v_I\|_2^2 \ge (1 - \varepsilon)\|v\|_2^2$. The same holds with
$\mathsf{Q}_z^{\rm L}$ in place of $\mathsf{Q}_z^{\rm R}$.
\end{theorem}

Theorem~\ref{mass} (proved in Section~\ref{subsec:masslocal}) covers the
entire localized regime $W = o(\sqrt{N})$. Simultaneous exponential
localization envelopes for all bulk eigenvectors are given in
Corollary~\ref{cor:envelope}, at the cost of a logarithmic factor in the core
size.

\subsection{Delocalization above the square-root scale}\label{subsec:intro-deloc}\label{read:wide}

\begin{theorem}[Delocalized regime]\label{wide}
Suppose that $W/\sqrt{N} \to \infty$, and let $D > 0$. Then with probability
$1 - O_{\delta,D}(N^{-D})$, every normalized left or right eigenvector $v$ of
$X$ whose eigenvalue lies in $K_\delta$ satisfies
\[
  \|v\|_\infty \le N^{-1/2 + o(1)}.
\]
If moreover $W^2/(N\log N) \to \infty$, then these eigenvectors further
satisfy mass equidistribution:
\[
  \|v_{B_j}\|_2^2 = (1 + o(1))\,\frac{W}{N}
\]
uniformly over all blocks $j$ and all bulk eigenpairs.
\end{theorem}

Theorem~\ref{wide} is proved in Section~\ref{sec:ginibre-limits}. Both bounds hold
simultaneously over all bulk left and right eigenvectors. The extra logarithm
in the second statement matches the high-probability range
$O(\sqrt{N\log N}/W)$ of the log-masses.

\subsection{Ginibre statistics and equidistribution above the square-root scale}\label{subsec:intro-ginibre}

Let $\rho_N^{(k)}$ be the $k$-point factorial correlation density of $X$
(so $\rho_N^{(1)} = N\nu_{W,N}$), set $\mathcal{V}(u) = \prod_{i<j}(u_j - u_i)$,
and recall the infinite Ginibre kernel
\[
  K_{\rm Gin}(u,v) = \pi^{-1}\exp\!\bigl\{u\bar v - (|u|^2 + |v|^2)/2\bigr\}.
\]

\begin{theorem}[Ginibre statistics throughout the bulk]\label{thm:gin-bulk}
Suppose $W/\sqrt{N} \to \infty$. For every deterministic sequence
$a_N \in K_\delta$, the point process
$\sum_{j=1}^N \delta_{\sqrt{N}(\lambda_j - a_N)}$ converges vaguely in law to
the infinite Ginibre process, and on every fixed bounded Borel window the
restricted laws converge in total variation uniformly over $a_N \in K_\delta$.

For each fixed $k \ge 1$ and $R < \infty$, uniformly for $a \in K_\delta$ and
$\max_{1\le j\le k} |u_j| \le R$,
\begin{equation}
  \frac{\rho_N^{(k)}(a + u_1/\sqrt{N}, \ldots, a + u_k/\sqrt{N})}{N^k}
  = \det\bigl[K_{\rm Gin}(u_i, u_j)\bigr]_{i,j=1}^k
    + O_{k,\delta,R}\!\left(\frac{\sqrt{N}}{W}|\mathcal{V}(u)|^2\right).
  \label{eq:gin-main-rho}
\end{equation}
After division by $|\mathcal{V}(u)|^2$, both sides extend continuously across
coincidences with absolute error $O_{k,\delta,R}(\sqrt{N}/W)$.
\end{theorem}

Theorem~\ref{thm:gin-bulk} is proved in Section~\ref{gin-sec:join}.
In particular, $\nu_{W,N}(a) = \pi^{-1} + O_\delta(\sqrt{N}/W)$ uniformly on
$K_\delta$. The rank-one case of the same computation also yields block-scale
quantum unique ergodicity. For a unit eigenvector $v$, define its
\emph{block equidistribution error}
\[
  \mathcal{E}(v) = \max_{1\le i\le N/W} \left|\frac{N}{W}\|v_{B_i}\|_2^2 - 1\right|.
\]

\begin{corollary}[Wide-band quantum unique ergodicity]\label{cor:wide-que}
Suppose $W/\sqrt{N} \to \infty$. For every $1 \le p < \infty$,
$\mathsf{Q}_z \in \{\mathsf{Q}_z^{\rm R}, \mathsf{Q}_z^{\rm L}\}$, and
deterministic Hermitian matrix $A = A_N$ with $\|A\| \le 1$,
\begin{equation}
  \sup_{z\in K_\delta}\Bigl(\|\mathcal{E}(v)\|_{L^p(\mathsf{Q}_z)}
    + \|v^* A v - N^{-1}\tr A\|_{L^p(\mathsf{Q}_z)}\Bigr)
  \le C_{p,\delta}\frac{\sqrt{N}}{W}.
  \label{eq:wide-que}
\end{equation}
For fixed $R$ and $a_N \in K_\delta$, both errors are $O_{\PP}(\sqrt{N}/W)$
simultaneously over all left and right unit eigenvectors with
$|\lambda_j - a_N| \le R/\sqrt{N}$, and likewise for any fixed number of
eigenvalues closest to $a_N$.

If $W^2/(N\log N) \to \infty$, then for every fixed $C, D > 0$ and every
deterministic family $\mathcal{A}_N$ of at most $N^C$ Hermitian contractions,
with probability $1 - O_{\delta,C,D}(N^{-D})$,
\[
  \sup_v \Bigl(\mathcal{E}(v) + \max_{A\in\mathcal{A}_N} |v^* A v - N^{-1}\tr A|\Bigr)
  \le C_{\delta,C,D}\frac{\sqrt{N\log N}}{W},
\]
where the supremum runs over all bulk left and right unit eigenvectors.
\end{corollary}

Corollary~\ref{cor:wide-que} is proved in Section~\ref{sec:ginibre-limits}.

\subsection{The critical crossover at the square-root scale}\label{subsec:intro-crossover}\label{read:critical}

On the critical scale
$\mathsf L/W=N/W^2\to\tau\in(0,\infty)$, the
limiting local process depends on the bulk energy $a$ only through the
effective width ratio $\tau/(1-q)$, where $q=|a|^2$. Its correlation functions are averages
over two independent matrix-valued Brownian bridges. We state the result
first and give the formula in Definition~\ref{def:crit} below.

\begin{theorem}[Critical crossover throughout the bulk]\label{thm:iv-intro}
There exists a family $(\mathcal{X}_s)_{s>0}$ of stationary, isotropic, simple
planar point processes of intensity $1/\pi$ such that:
\begin{enumerate}
\item[(a)] \emph{Critical limit.} If $N = \mathsf{L}W$ with
$\mathsf{L}, W \to \infty$, $\mathsf{L}/W \to \tau \in (0,\infty)$, and
$a_N \to a \in K_\delta$, then, with $q=|a|^2$, on every bounded Borel window,
\[
  \sum_{j=1}^N \delta_{\sqrt{N}(\lambda_j - a_N)}
  \ \longrightarrow\ \mathcal{X}_{\tau/(1-q)}
  \qquad \text{in total variation.}
\]
For every fixed $k \ge 1$, locally uniformly in $x \in \mathbb{C}^k$ (also
after dividing by $|\mathcal{V}(x)|^2$ and extending across coincidences),
\[
  \frac{\rho_N^{(k)}(a_N + x_1/\sqrt{N}, \ldots, a_N + x_k/\sqrt{N})}{N^k}
  \longrightarrow
  \frac{|\mathcal{V}(x)|^2\, C_{\tau/(1-q),k}(x)}{\pi^k \prod_{j=0}^{k-1} j!}.
\]
Here $C_{s,k}$ is the critical correlation function of
Definition~\ref{def:crit} below.
\item[(b)] \emph{Ginibre endpoint.} As $s \downarrow 0$, $\mathcal{X}_s$
converges in total variation on every bounded window to the infinite Ginibre
process.
\item[(c)] \emph{Poisson endpoint.} As $s \to \infty$, $\mathcal{X}_s$
converges vaguely in law to the homogeneous planar Poisson process of
intensity $1/\pi$; moreover, counts in any fixed finite family of disjoint
bounded rectangles converge in $W_1$ to independent Poisson counts.
\end{enumerate}
\end{theorem}

In both endpoint statements the matrix limit is taken first with the width
ratio fixed. The direct narrow-band limit of Theorem~\ref{thm:bulkppp} gives
the same Poisson intensity at scale $\sqrt N$ when $W\to\infty$ and
$W=o(\sqrt N)$. Part~\ref{part:critical} proves
Theorem~\ref{thm:iv-intro}. Corollary~\ref{cor:oneparameter} gives
uniform interpolation in $W_1$ for counts.

\pdfbookmark[3]{Critical eigenvector profile and sampling rule}{critical-profile}
\paragraph{\textbf{The critical eigenvector profile} (Theorem~\ref{thm:nb-scalar}).}
Under the hypotheses of Theorem~\ref{thm:iv-intro}(a), sample a
unit right eigenvector $v$ under $\mathsf Q^{\rm R}_{a_N}$.
Linearly interpolate the rescaled masses
\[
 F_N((i-1)/\mathsf L)=\mathsf L\|v_{B_i}\|^2,\qquad F_N(1)=F_N(0).
\]
Write $\mathsf T_0=3\tau/[2(1-|a|^2)]$. Take three independent
objects, a standard real Brownian bridge $B$ on $[0,1]$, a uniform
point $S$ on the circle of length one and a standard real Gaussian
$G_0$. Define
\[
 T_*=\left(S-\tfrac12+G_0/\sqrt{\mathsf T_0}\right)\bmod 1,\qquad
 \mathsf C(x,y)=\min(x,y)-xy .
\]
Then in $C[0,1]$ with the uniform norm,
\begin{equation}\label{read:profile}
 F_N\ \Longrightarrow\ F,\qquad
 F(x)=\frac{e^{Y(x)}}{\int_0^1 e^{Y(u)}\,du},\qquad
 Y(x)=\sqrt{\mathsf T_0}B(x)+
 \mathsf T_0\big[\mathsf C(x,S)-\mathsf C(x,T_*)\big].
\end{equation}
The Fourier coefficients of $T_*-S+1/2$ modulo one are
$e^{-2\pi^2 m^2/\mathsf T_0}$, $m\in\mathbb Z$, so this sampling
rule gives the density of Section~\ref{sec:nb-scalar}. That result
allows bounded microscopic offsets and gives intensity $1/\pi$.
Adjoint symmetry gives the same marginal law on the left.

To see the effect of the two points, fix $S,T_*$ and put
$d_*=|S-T_*|$, $v_*=\mathsf T_0d_*(1-d_*)$. Then
\[
 \log\frac{F(S)}{F(T_*)}\ \bigg|\ (S,T_*)\ \sim\ N(v_*,v_*).
\]
Indeed the normalization cancels. The bridge increment has variance
$d_*(1-d_*)$ and the difference of the shifts is $v_*$. Thus $S$
is more likely to carry the larger mass, but the maximum need not
occur there. The calculation on page~\pageref{read:scalar} explains
both the shift and the half-turn in $T_*$.

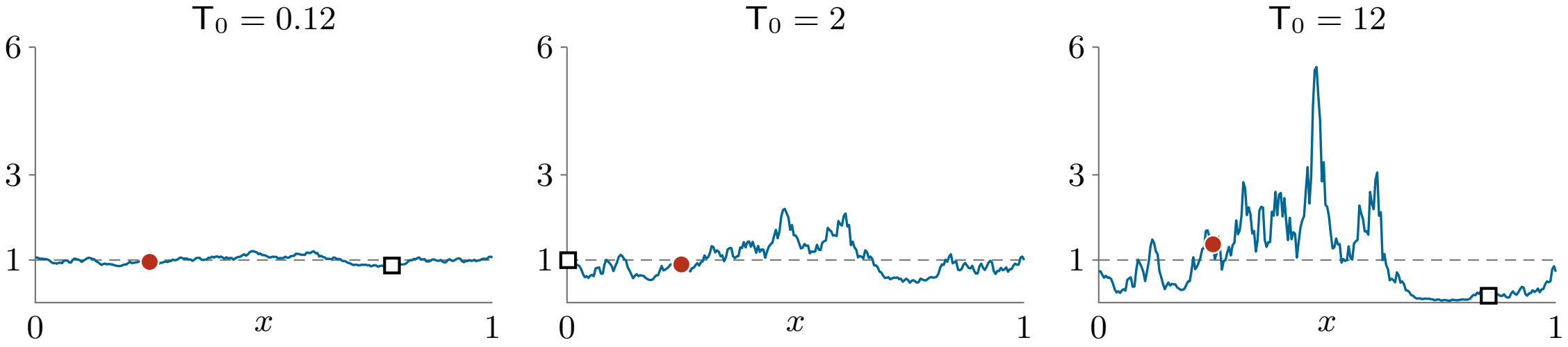
\begin{figure}[!htb]
\centering
\begin{tikzpicture}[x=4.35cm,y=.405cm,font=\footnotesize]

\begin{scope}[xshift=0.0cm]
\draw[black!55] (0,6)--(0,0)--(1,0);
\foreach \h in {1,3,6}{\draw[black!55] (0,\h)--(-.014,\h) node[left,black,inner sep=1.7pt] {$\h$};}
\draw[black!52,densely dashed] (0,1)--(1,1);
\node[below] at (0,0) {$0$};
\node[below] at (.5,0) {$x$};
\node[below] at (1,0) {$1$};
\node[above] at (.5,6) {$\mathsf T_0=0.12$};
\draw[MidnightBlue,line width=.64pt,line join=round] plot coordinates {
(0.000000,1.058246) (0.003906,1.057180) (0.007812,1.041604) (0.011719,1.027610)
(0.015625,1.032486) (0.019531,1.022291) (0.023438,1.020889) (0.027344,1.011185)
(0.031250,0.986798) (0.035156,0.949338) (0.039062,0.922315) (0.042969,0.930633)
(0.046875,0.913648) (0.050781,0.933048) (0.054688,0.939111) (0.058594,0.925788)
(0.062500,0.984891) (0.066406,0.988491) (0.070312,0.990043) (0.074219,0.942856)
(0.078125,0.941202) (0.082031,1.006609) (0.085938,1.033489) (0.089844,1.022126)
(0.093750,1.009033) (0.097656,0.991727) (0.101562,0.954348) (0.105469,0.986075)
(0.109375,1.011347) (0.113281,1.042285) (0.117188,1.051982) (0.121094,1.043533)
(0.125000,1.025203) (0.128906,1.016774) (0.132812,0.971391) (0.136719,0.948967)
(0.140625,0.917863) (0.144531,0.884569) (0.148438,0.904328) (0.152344,0.916701)
(0.156250,0.899067) (0.160156,0.905724) (0.164062,0.900968) (0.167969,0.898155)
(0.171875,0.878914) (0.175781,0.869939) (0.179688,0.859536) (0.183594,0.858152)
(0.187500,0.861778) (0.191406,0.880755) (0.195312,0.895562) (0.199219,0.894708)
(0.203125,0.928993) (0.207031,0.959237) (0.210938,0.927735) (0.214844,0.932178)
(0.218750,0.940247) (0.222656,0.949028) (0.226562,0.962987) (0.230469,0.962288)
(0.234375,0.986088) (0.238281,0.984497) (0.242188,0.972016) (0.246094,0.963208)
(0.250000,0.957124) (0.253906,0.930108) (0.257812,0.941918) (0.261719,0.972563)
(0.265625,0.954163) (0.269531,0.910470) (0.273438,0.933663) (0.277344,0.936360)
(0.281250,0.954120) (0.285156,0.965779) (0.289062,0.951422) (0.292969,0.972073)
(0.296875,0.977197) (0.300781,1.010688) (0.304688,0.993842) (0.308594,1.001170)
(0.312500,1.021696) (0.316406,1.056916) (0.320312,1.053059) (0.324219,1.027063)
(0.328125,1.037663) (0.332031,1.031283) (0.335938,1.008063) (0.339844,1.013449)
(0.343750,0.981177) (0.347656,1.002877) (0.351562,1.044324) (0.355469,1.050122)
(0.359375,1.050966) (0.363281,1.009993) (0.367188,0.999667) (0.371094,1.009469)
(0.375000,1.011298) (0.378906,1.054934) (0.382812,1.051923) (0.386719,1.079589)
(0.390625,1.056053) (0.394531,1.080288) (0.398438,1.083804) (0.402344,1.059662)
(0.406250,1.082156) (0.410156,1.057450) (0.414062,1.031316) (0.417969,1.065061)
(0.421875,1.036127) (0.425781,1.048732) (0.429688,1.047963) (0.433594,1.006332)
(0.437500,1.038824) (0.441406,1.062495) (0.445312,1.073867) (0.449219,1.080997)
(0.453125,1.111104) (0.457031,1.134593) (0.460938,1.101366) (0.464844,1.129819)
(0.468750,1.183712) (0.472656,1.205405) (0.476562,1.208943) (0.480469,1.195247)
(0.484375,1.181838) (0.488281,1.136790) (0.492188,1.155496) (0.496094,1.116277)
(0.500000,1.115776) (0.503906,1.105085) (0.507812,1.082474) (0.511719,1.059320)
(0.515625,1.063095) (0.519531,1.080776) (0.523438,1.071851) (0.527344,1.074319)
(0.531250,1.036019) (0.535156,1.046705) (0.539062,1.043934) (0.542969,1.046974)
(0.546875,1.079045) (0.550781,1.056469) (0.554688,1.053765) (0.558594,1.089907)
(0.562500,1.095488) (0.566406,1.099829) (0.570312,1.150868) (0.574219,1.143156)
(0.578125,1.137542) (0.582031,1.121076) (0.585938,1.123261) (0.589844,1.119585)
(0.593750,1.177618) (0.597656,1.166333) (0.601562,1.161526) (0.605469,1.195578)
(0.609375,1.204648) (0.613281,1.158806) (0.617188,1.165356) (0.621094,1.082160)
(0.625000,1.098676) (0.628906,1.072445) (0.632812,1.061761) (0.636719,1.021407)
(0.640625,1.030197) (0.644531,1.025948) (0.648438,1.016740) (0.652344,1.060130)
(0.656250,1.051308) (0.660156,1.020053) (0.664062,1.028088) (0.667969,1.014858)
(0.671875,0.976198) (0.675781,0.977062) (0.679688,0.964892) (0.683594,0.933823)
(0.687500,0.928813) (0.691406,0.904177) (0.695312,0.883729) (0.699219,0.886459)
(0.703125,0.890855) (0.707031,0.872849) (0.710938,0.880042) (0.714844,0.889206)
(0.718750,0.885454) (0.722656,0.890636) (0.726562,0.875895) (0.730469,0.879406)
(0.734375,0.850726) (0.738281,0.864799) (0.742188,0.880394) (0.746094,0.868061)
(0.750000,0.840968) (0.753906,0.860952) (0.757812,0.867503) (0.761719,0.856302)
(0.765625,0.842533) (0.769531,0.849108) (0.773438,0.883249) (0.777344,0.874842)
(0.781250,0.868735) (0.785156,0.867301) (0.789062,0.880904) (0.792969,0.894457)
(0.796875,0.900406) (0.800781,0.894195) (0.804688,0.897602) (0.808594,0.903816)
(0.812500,0.928819) (0.816406,0.974170) (0.820312,0.997479) (0.824219,0.994449)
(0.828125,1.027485) (0.832031,1.015388) (0.835938,1.046105) (0.839844,1.060151)
(0.843750,1.007929) (0.847656,1.016337) (0.851562,1.020438) (0.855469,0.967095)
(0.859375,0.963962) (0.863281,0.973576) (0.867188,1.003211) (0.871094,1.015981)
(0.875000,1.000282) (0.878906,0.983777) (0.882812,0.981583) (0.886719,1.000354)
(0.890625,0.965558) (0.894531,0.944836) (0.898438,0.947318) (0.902344,0.999412)
(0.906250,1.017715) (0.910156,0.991097) (0.914062,0.975966) (0.917969,0.999463)
(0.921875,1.025467) (0.925781,1.038935) (0.929688,1.030623) (0.933594,0.971311)
(0.937500,0.949224) (0.941406,0.974189) (0.945312,0.974095) (0.949219,0.998072)
(0.953125,0.981211) (0.957031,0.987607) (0.960938,1.003569) (0.964844,0.971238)
(0.968750,0.991858) (0.972656,0.992628) (0.976562,1.018412) (0.980469,1.032407)
(0.984375,1.025446) (0.988281,1.027347) (0.992188,1.071961) (0.996094,1.078487)
(1.000000,1.058246)
};
\node[circle,fill=BrickRed,draw=white,line width=.5pt,inner sep=0pt,minimum size=4.8pt] at (0.250165,0.955980) {};
\node[rectangle,fill=white,draw=black,line width=.78pt,inner sep=0pt,minimum size=4.0pt] at (0.780245,0.870305) {};
\end{scope}
\begin{scope}[xshift=5.06cm]
\draw[black!55] (0,6)--(0,0)--(1,0);
\foreach \h in {1,3,6}{\draw[black!55] (0,\h)--(-.014,\h) node[left,black,inner sep=1.7pt] {$\h$};}
\draw[black!52,densely dashed] (0,1)--(1,1);
\node[below] at (0,0) {$0$};
\node[below] at (.5,0) {$x$};
\node[below] at (1,0) {$1$};
\node[above] at (.5,6) {$\mathsf T_0=2$};
\draw[MidnightBlue,line width=.64pt,line join=round] plot coordinates {
(0.000000,0.998828) (0.003906,0.994626) (0.007812,0.940708) (0.011719,0.894508)
(0.015625,0.916409) (0.019531,0.884316) (0.023438,0.883663) (0.027344,0.854015)
(0.031250,0.776770) (0.035156,0.666482) (0.039062,0.595250) (0.042969,0.620483)
(0.046875,0.578341) (0.050781,0.633211) (0.054688,0.653348) (0.058594,0.619333)
(0.062500,0.801233) (0.066406,0.817222) (0.070312,0.826483) (0.074219,0.680395)
(0.078125,0.678830) (0.082031,0.897412) (0.085938,1.004215) (0.089844,0.964579)
(0.093750,0.919583) (0.097656,0.861055) (0.101562,0.739649) (0.105469,0.849416)
(0.109375,0.946456) (0.113281,1.075568) (0.117188,1.122452) (0.121094,1.091399)
(0.125000,1.020177) (0.128906,0.991172) (0.132812,0.826618) (0.136719,0.755107)
(0.140625,0.662267) (0.144531,0.572317) (0.148438,0.629387) (0.152344,0.668534)
(0.156250,0.620578) (0.160156,0.642670) (0.164062,0.632072) (0.167969,0.627096)
(0.171875,0.576832) (0.175781,0.555857) (0.179688,0.531799) (0.183594,0.530887)
(0.187500,0.542737) (0.191406,0.596101) (0.195312,0.641196) (0.199219,0.641818)
(0.203125,0.751961) (0.207031,0.861209) (0.210938,0.755122) (0.214844,0.773749)
(0.218750,0.805364) (0.222656,0.840593) (0.226562,0.896574) (0.230469,0.898281)
(0.234375,0.997336) (0.238281,0.995610) (0.242188,0.949690) (0.246094,0.919503)
(0.250000,0.900393) (0.253906,0.800433) (0.257812,0.841872) (0.261719,0.958435)
(0.265625,0.885620) (0.269531,0.730618) (0.273438,0.808798) (0.277344,0.817531)
(0.281250,0.881794) (0.285156,0.925660) (0.289062,0.869856) (0.292969,0.948570)
(0.296875,0.968148) (0.300781,1.109785) (0.304688,1.035114) (0.308594,1.065524)
(0.312500,1.156366) (0.316406,1.326584) (0.320312,1.305576) (0.324219,1.177699)
(0.328125,1.226846) (0.332031,1.195104) (0.335938,1.087873) (0.339844,1.110648)
(0.343750,0.972186) (0.347656,1.061904) (0.351562,1.251517) (0.355469,1.278802)
(0.359375,1.281674) (0.363281,1.088483) (0.367188,1.042681) (0.371094,1.083932)
(0.375000,1.090839) (0.378906,1.294819) (0.382812,1.278475) (0.386719,1.419941)
(0.390625,1.296404) (0.394531,1.420752) (0.398438,1.438232) (0.402344,1.310509)
(0.406250,1.426370) (0.410156,1.296687) (0.414062,1.169545) (0.417969,1.332446)
(0.421875,1.189511) (0.425781,1.248412) (0.429688,1.243391) (0.433594,1.052657)
(0.437500,1.197228) (0.441406,1.311215) (0.445312,1.368045) (0.449219,1.404055)
(0.453125,1.569058) (0.457031,1.707183) (0.460938,1.510539) (0.464844,1.674574)
(0.468750,2.023358) (0.472656,2.176812) (0.476562,2.200735) (0.480469,2.098536)
(0.484375,2.001997) (0.488281,1.706522) (0.492188,1.822213) (0.496094,1.580980)
(0.500000,1.576454) (0.503906,1.514123) (0.507812,1.390138) (0.511719,1.271371)
(0.515625,1.288635) (0.519531,1.376969) (0.523438,1.329760) (0.527344,1.340912)
(0.531250,1.155015) (0.535156,1.203185) (0.539062,1.189003) (0.542969,1.201956)
(0.546875,1.358106) (0.550781,1.244500) (0.554688,1.230274) (0.558594,1.410404)
(0.562500,1.438628) (0.566406,1.460529) (0.570312,1.755851) (0.574219,1.706543)
(0.578125,1.670854) (0.582031,1.572668) (0.585938,1.583576) (0.589844,1.560906)
(0.593750,1.916582) (0.597656,1.840790) (0.601562,1.808139) (0.605469,2.032418)
(0.609375,2.093938) (0.613281,1.785364) (0.617188,1.825029) (0.621094,1.347404)
(0.625000,1.431870) (0.628906,1.296013) (0.632812,1.242819) (0.636719,1.059885)
(0.640625,1.096482) (0.644531,1.077018) (0.648438,1.037026) (0.652344,1.228666)
(0.656250,1.186224) (0.660156,1.047630) (0.664062,1.080612) (0.667969,1.023894)
(0.671875,0.872862) (0.675781,0.875113) (0.679688,0.830599) (0.683594,0.725958)
(0.687500,0.709455) (0.691406,0.635057) (0.695312,0.577839) (0.699219,0.584553)
(0.703125,0.595861) (0.707031,0.547638) (0.710938,0.565711) (0.714844,0.589537)
(0.718750,0.578847) (0.722656,0.592188) (0.726562,0.552611) (0.730469,0.561129)
(0.734375,0.489582) (0.738281,0.522959) (0.742188,0.561960) (0.746094,0.529959)
(0.750000,0.465130) (0.753906,0.511402) (0.757812,0.526929) (0.761719,0.499185)
(0.765625,0.466736) (0.769531,0.481286) (0.773438,0.564737) (0.777344,0.542550)
(0.781250,0.526447) (0.785156,0.521370) (0.789062,0.553934) (0.792969,0.587823)
(0.796875,0.602171) (0.800781,0.583667) (0.804688,0.591055) (0.808594,0.606148)
(0.812500,0.675585) (0.816406,0.818315) (0.820312,0.898591) (0.824219,0.884887)
(0.828125,1.008208) (0.832031,0.957792) (0.835938,1.078524) (0.839844,1.135526)
(0.843750,0.921202) (0.847656,0.950172) (0.851562,0.963081) (0.855469,0.771238)
(0.859375,0.758847) (0.863281,0.787895) (0.867188,0.887875) (0.871094,0.932175)
(0.875000,0.872179) (0.878906,0.812504) (0.882812,0.802759) (0.886719,0.864750)
(0.890625,0.746172) (0.894531,0.680917) (0.898438,0.686222) (0.902344,0.851325)
(0.906250,0.914094) (0.910156,0.817940) (0.914062,0.765884) (0.917969,0.841517)
(0.921875,0.931800) (0.925781,0.979886) (0.929688,0.945480) (0.933594,0.740085)
(0.937500,0.671766) (0.941406,0.744675) (0.945312,0.742188) (0.949219,0.817232)
(0.953125,0.760078) (0.957031,0.778209) (0.960938,0.828404) (0.964844,0.722606)
(0.968750,0.784998) (0.972656,0.785168) (0.976562,0.869257) (0.980469,0.916360)
(0.984375,0.888773) (0.988281,0.892882) (0.992188,1.058967) (0.996094,1.082341)
(1.000000,0.998828)
};
\node[circle,fill=BrickRed,draw=white,line width=.5pt,inner sep=0pt,minimum size=4.8pt] at (0.250165,0.896158) {};
\node[rectangle,fill=white,draw=black,line width=.78pt,inner sep=0pt,minimum size=4.0pt] at (0.002482,0.996158) {};
\end{scope}
\begin{scope}[xshift=10.12cm]
\draw[black!55] (0,6)--(0,0)--(1,0);
\foreach \h in {1,3,6}{\draw[black!55] (0,\h)--(-.014,\h) node[left,black,inner sep=1.7pt] {$\h$};}
\draw[black!52,densely dashed] (0,1)--(1,1);
\node[below] at (0,0) {$0$};
\node[below] at (.5,0) {$x$};
\node[below] at (1,0) {$1$};
\node[above] at (.5,6) {$\mathsf T_0=12$};
\draw[MidnightBlue,line width=.64pt,line join=round] plot coordinates {
(0.000000,0.725357) (0.003906,0.736837) (0.007812,0.651786) (0.011719,0.584193)
(0.015625,0.628510) (0.019531,0.584000) (0.023438,0.591085) (0.027344,0.551275)
(0.031250,0.443139) (0.035156,0.308789) (0.039062,0.237379) (0.042969,0.266459)
(0.046875,0.227422) (0.050781,0.287925) (0.054688,0.315215) (0.058594,0.280382)
(0.062500,0.534209) (0.066406,0.568532) (0.070312,0.592605) (0.074219,0.373141)
(0.078125,0.376225) (0.082031,0.755829) (0.085938,1.009411) (0.089844,0.927369)
(0.093750,0.836481) (0.097656,0.721976) (0.101562,0.504505) (0.105469,0.717946)
(0.109375,0.948837) (0.113281,1.315991) (0.117188,1.481376) (0.121094,1.402307)
(0.125000,1.205249) (0.128906,1.138720) (0.132812,0.740137) (0.136719,0.601284)
(0.140625,0.442122) (0.144531,0.313529) (0.148438,0.401253) (0.152344,0.471663)
(0.156250,0.398539) (0.160156,0.440256) (0.164062,0.428587) (0.167969,0.426240)
(0.171875,0.352208) (0.175781,0.326152) (0.179688,0.296738) (0.183594,0.299620)
(0.187500,0.320685) (0.191406,0.409139) (0.195312,0.495989) (0.199219,0.504111)
(0.203125,0.753416) (0.207031,1.065037) (0.210938,0.782606) (0.214844,0.842344)
(0.218750,0.942138) (0.222656,1.060921) (0.226562,1.259774) (0.230469,1.283334)
(0.234375,1.681286) (0.238281,1.697549) (0.242188,1.533249) (0.246094,1.436392)
(0.250000,1.383421) (0.253906,1.023894) (0.257812,1.142686) (0.261719,1.548284)
(0.265625,1.258265) (0.269531,0.774601) (0.273438,0.979936) (0.277344,0.992200)
(0.281250,1.177807) (0.285156,1.308265) (0.289062,1.107965) (0.292969,1.351008)
(0.296875,1.400771) (0.300781,1.930155) (0.304688,1.604982) (0.308594,1.699216)
(0.312500,2.047674) (0.316406,2.826986) (0.320312,2.681140) (0.324219,2.054177)
(0.328125,2.239273) (0.332031,2.071086) (0.335938,1.622438) (0.339844,1.683393)
(0.343750,1.198161) (0.347656,1.466885) (0.351562,2.163450) (0.355469,2.249399)
(0.359375,2.230644) (0.363281,1.474351) (0.367188,1.308715) (0.371094,1.419377)
(0.375000,1.421777) (0.378906,2.133871) (0.382812,2.040006) (0.386719,2.601664)
(0.390625,2.053050) (0.394531,2.534034) (0.398438,2.575119) (0.402344,2.022281)
(0.406250,2.454372) (0.410156,1.916529) (0.414062,1.467946) (0.417969,1.992548)
(0.421875,1.488235) (0.425781,1.652196) (0.429688,1.613435) (0.433594,1.058227)
(0.437500,1.430400) (0.441406,1.762713) (0.445312,1.928827) (0.449219,2.027261)
(0.453125,2.624742) (0.457031,3.182840) (0.460938,2.325980) (0.464844,2.952921)
(0.468750,4.629131) (0.472656,5.460630) (0.476562,5.531550) (0.480469,4.855550)
(0.484375,4.266933) (0.488281,2.845878) (0.492188,3.295888) (0.496094,2.295526)
(0.500000,2.248067) (0.503906,2.008492) (0.507812,1.606805) (0.511719,1.273312)
(0.515625,1.297955) (0.519531,1.505801) (0.523438,1.363429) (0.527344,1.372440)
(0.531250,0.939100) (0.535156,1.023658) (0.539062,0.980658) (0.542969,0.993163)
(0.546875,1.321086) (0.550781,1.051905) (0.554688,1.008611) (0.558594,1.390134)
(0.562500,1.439166) (0.566406,1.472857) (0.570312,2.280559) (0.574219,2.097570)
(0.578125,1.964312) (0.582031,1.670173) (0.585938,1.675297) (0.589844,1.594884)
(0.593750,2.600635) (0.597656,2.323451) (0.601562,2.193166) (0.605469,2.880293)
(0.609375,3.055878) (0.613281,2.039469) (0.617188,2.122607) (0.621094,0.995570)
(0.625000,1.139540) (0.628906,0.880354) (0.632812,0.783518) (0.636719,0.523173)
(0.640625,0.560706) (0.644531,0.529247) (0.648438,0.475753) (0.652344,0.710803)
(0.656250,0.643175) (0.660156,0.467880) (0.664062,0.497836) (0.667969,0.430238)
(0.671875,0.287020) (0.675781,0.284858) (0.679688,0.247212) (0.683594,0.175307)
(0.687500,0.163423) (0.691406,0.122868) (0.695312,0.096155) (0.699219,0.097553)
(0.703125,0.100832) (0.707031,0.080872) (0.710938,0.086360) (0.714844,0.094228)
(0.718750,0.088856) (0.722656,0.092663) (0.726562,0.077143) (0.730469,0.078986)
(0.734375,0.055773) (0.738281,0.064648) (0.742188,0.076042) (0.746094,0.064962)
(0.750000,0.046540) (0.753906,0.057902) (0.757812,0.061445) (0.761719,0.053079)
(0.765625,0.044402) (0.769531,0.047210) (0.773438,0.068883) (0.777344,0.061581)
(0.781250,0.056412) (0.785156,0.054330) (0.789062,0.062154) (0.792969,0.070895)
(0.796875,0.074173) (0.800781,0.067767) (0.804688,0.068925) (0.808594,0.072307)
(0.812500,0.093010) (0.816406,0.146691) (0.820312,0.181941) (0.824219,0.172806)
(0.828125,0.234600) (0.832031,0.204048) (0.835938,0.269155) (0.839844,0.301139)
(0.843750,0.177921) (0.847656,0.189297) (0.851562,0.192964) (0.855469,0.113528)
(0.859375,0.112773) (0.863281,0.127791) (0.867188,0.176979) (0.871094,0.206088)
(0.875000,0.180974) (0.878906,0.157237) (0.882812,0.157781) (0.886719,0.195668)
(0.890625,0.140916) (0.894531,0.116397) (0.898438,0.122611) (0.902344,0.214888)
(0.906250,0.264378) (0.910156,0.208125) (0.914062,0.183107) (0.917969,0.238354)
(0.921875,0.316206) (0.925781,0.369686) (0.929688,0.350061) (0.933594,0.198574)
(0.937500,0.161891) (0.941406,0.215362) (0.945312,0.220772) (0.949219,0.288898)
(0.953125,0.250006) (0.957031,0.273756) (0.960938,0.329755) (0.964844,0.243878)
(0.968750,0.308750) (0.972656,0.319280) (0.976562,0.423387) (0.980469,0.497977)
(0.984375,0.477558) (0.988281,0.499191) (0.992188,0.783573) (0.996094,0.854356)
(1.000000,0.725357)
};
\node[circle,fill=BrickRed,draw=white,line width=.5pt,inner sep=0pt,minimum size=4.8pt] at (0.250165,1.368190) {};
\node[rectangle,fill=white,draw=black,line width=.78pt,inner sep=0pt,minimum size=4.0pt] at (0.853173,0.160204) {};
\end{scope}
\end{tikzpicture}
\caption{One realization of \eqref{read:profile} at three bridge
durations with the same $B,S,G_0$. The dot marks $S$, the square
$T_*$ and the dashed line the uniform profile. In the middle panel
$F(S)<F(T_*)$. Each sample of the limiting law uses 256 equal
intervals and is normalized by its trapezoidal integral.}
\label{read:fig}
\end{figure}

\paragraph{From one point to several points.}\label{read:several}
For $k>1$ take an orthonormal Schur frame in the prescribed order.
Its first column is an eigenvector and its first $j$ columns span
the invariant subspace of the first $j$ eigenvalues. Throughout,
the block Gram matrices refer to this frame, since eigenvectors
of $X$ at distinct eigenvalues need not be orthogonal.

We now define $C_{\tau,k}$. In words, it is an average over two independent
matrix Brownian bridges of duration $\mathsf T=3\tau/2$. The first is a bridge $\mathsf Y$ on the cone of
positive Hermitian matrices, which after normalization by its time average is
the scaling limit of the rescaled block Gram matrices of the ordered Schur
frame along the ring. The second is a bridge $U$ with Haar starting point on $\mathrm{U}(k)$, the scaling limit of the
unitary field produced by Gaussian duality. The microscopic positions $x$
enter through an exponent $\mathcal S$ and through a determinant $\mathcal B$
computed from a linear ODE driven by the two bridges.

In Definition~\ref{def:crit}, $\tau$ denotes the argument of
$C_{\tau,k}$. To apply it at a center $a$ with $N/W^2\to\tau$,
insert $\tau/(1-|a|^2)$ as that argument. The bridge duration is
then $\mathsf T_0$ from \eqref{read:profile}.

\begin{definition}[Critical correlation functions]\label{def:crit}
Fix $\tau>0$ and $k\ge1$, and put $\mathsf T=3\tau/2$, $d=k^2$,
$b=k(k-1)/2$.

\emph{The two bridges.} On $[0,1]$ let $\mathsf Y$ be the bridge from
$I_k$ to $I_k$ of the Brownian motion with generator
$\mathsf T\Delta/2$ on the cone of positive Hermitian $k\times k$
matrices with the metric $\tr[(\mathsf Y^{-1}d\mathsf Y)^2]$.
Independently, let $U_0$ be the bridge from $I_k$ to $I_k$ of the
Brownian motion with generator $\mathsf T\Delta/2$ on $\mathrm U(k)$
with the Frobenius metric. Let $U=U_{\rm Haar}U_0$ with an independent
Haar unitary, and let $m$ be the winding number of $\det U$.

\emph{Normalized fields.} Put $K=\int_0^1\mathsf Y(s)\,ds$ and
$F=K^{-1/2}\mathsf YK^{-1/2}$, so that $\int_0^1F=I_k$, and on
$\C^k\otimes\C^k$
\[
 \mathsf P(s)=F(s)\otimes U(s)^*,\qquad
 \mathsf Q(s)=F(s)^{-1}\otimes U(s).
\]

\emph{The source.} For $x\in\C^k$ let $D=\diag(x)$, and for a strictly
upper triangular matrix $t$, with $b$ complex entries, set $A=D+t$ and
$M_1=I_k\otimes D-A\otimes I_k$. Let $\Phi_{\rm ev}$ solve
\[
  \Phi_{\rm ev}'(s) = \sqrt{\mathsf T}\begin{pmatrix} 0 & M_1 \mathsf Q(s) \\ M_1^* \mathsf P(s) & 0 \end{pmatrix}\Phi_{\rm ev}(s),
  \qquad \Phi_{\rm ev}(0) = I_{2d},
\]
and define
\[
  \mathcal{B} = \det\int_0^1 \diag(\mathsf P(s), \mathsf Q(s))\,\Phi_{\rm ev}(s)\,ds, \qquad
  \mathcal{S} = \int_0^1 \bigl\{\tr(U^* D U D^*) - \tr(A^* F A F^{-1})\bigr\}\,ds.
\]
Then
\[
  C_{\tau,k}(x) = \xi_k(\mathsf T) \int_{\mathbb{C}^b}
  \E\bigl[(-1)^{km}\,\mathcal{B}\,e^{\mathcal{S}}\bigr]\,\frac{d^{2b}t}{\pi^b},
\]
where
$\xi_k(\mathsf T)=c_k(2\pi\mathsf T)^{d/2}p_{\mathsf T}^{\mathrm U(k)}(I)e^{-\tau k(k^2-1)/16}$,
$p^{\mathrm U(k)}$ is the heat kernel with respect to Haar probability
measure, and $c_k=\prod_{j=1}^{k-1}j!/(2\pi)^{k(k+1)/2}$ is the
reciprocal of the Frobenius volume of $\mathrm U(k)$.
\end{definition}

Absolute convergence of the integral is proved in
Theorem~\ref{thm:critical-hierarchy}. For $k=2$ the ODE is eight-dimensional.

\subsection{Relation to earlier work}\label{section1.2literature}\label{read:literature}

\emph{Hermitian random band matrices.}
The scaling $W \asymp \sqrt{N}$ and localization length $W^2$ go back
to~\cite{cmi,fm}. On the delocalized side, quantum diffusion and
delocalization were established in~\cite{ek,eky,ekyy}, bulk universality for
$W \asymp N$ in~\cite{beyy}, bulk QUE and universality for
$W \ge N^{3/4+\varepsilon}$ in~\cite{byy,byyy,yangyin}, and for periodic
Gaussian blocks down to $W \ge N^{1/2+c}$ in~\cite{yy} (see
also~\cite{er,fyy,dyyy2d,dyyy3d}). Supersymmetric methods yield the density of
states~\cite{dps}, second moments of characteristic polynomials on both sides
of the transition~\cite{shc14,sslocside}, and Wigner--Dyson two-point
correlations for $W \gg \sqrt{N}$~\cite{ssh}. Ghosal and Remy~\cite{gr} proved
QUE for $W^2/N \to \infty$ and constructed the joint critical crossover of
eigenvalues and profiles. On the localized side, transfer-matrix and
fractional-moment methods~\cite{am,awbook,bl,gm,sch,cpss,cs,goldstein,psss}
yield localization, culminating in Drogin's eigenfunction correlator bound
$CW^A e^{-c|x-y|/W^2}$~\cite{drogin} (Proposition~\ref{prop:corr} is its
non-Hermitian analogue). For Hermitian Poisson statistics see
\cite{molchanov,minami,bh,hk,fz}.

\emph{Non-Hermitian mean-field, directed, and global-law results.}
Directed non-Hermitian disorder of Hatano--Nelson type~\cite{hn,gk,gs,efetovdirected}
and weak non-Hermiticity~\cite{fks} have a preferred direction or small
skew-Hermitian part. Our model is isotropic and fully non-Hermitian. The
circular law via Girko's Hermitization~\cite{girko,bai,tvk,bc} has been proved
for structured matrices~\cite{cook,chnr,aek,aekradius,tikh,handiscrete} and
sublinear bands~\cite{jjlo,hanwide,hanopen}, down to $W \to \infty$ on the
present ring~\cite{hanring,hs} (see also~\cite{hanweak,hanradius,hanout,hansparse}),
though global laws do not control microscopic counts. For i.i.d.\ matrices,
Ginibre universality was proved in~\cite{tv15,ces,mo,osman,dy,cesbulk},
delocalization in~\cite{rv,lo}, eigenvector overlaps in~\cite{cm,bd,fyo,cehs},
and eigenvector normality in~\cite{dyyy}.

\emph{Kac--Rice formulas and non-Hermitian band statistics.}
Kac--Rice formulas~\cite{aw,at,hkpv} have been applied to real Ginibre
eigenvalues~\cite{eks} and deformed Ginibre eigenpairs~\cite{fyokr}. Our
projective formula in Section~\ref{sec:kacrice-general} and its ordered-flag
extension in Part~\ref{part:ginibre} belong to this tradition. Closest in
scope to our paper are Shcherbina and Shcherbina~\cite{ss,ssc}, who analyzed
characteristic-polynomial correlations across the $W \asymp \sqrt{N}$
threshold for a non-Hermitian Gaussian band ensemble with exponentially
decaying variance profile $J=(I-W^2\Delta)^{-1}$ and Neumann boundary
conditions. For the periodic three-block model, we obtain the bulk
eigenvalue point processes and the localization and delocalization of their
eigenvectors.

\emph{Critical crossover processes.}
The one-parameter family $\mathcal{X}_s$ is the planar non-Hermitian
counterpart of the Hermitian band crossover of~\cite{gr} and the critical
random Schr\"odinger limit $\mathrm{Sch}_\tau$ of~\cite{kvv} (see
also~\cite{ad,hansch}). A related transition from Ginibre to normality occurs
for products of $M$ independent $N\times N$ Gaussian matrices at
$M/N \to \gamma \in (0,\infty)$~\cite{lww,lw}. Whether $\mathcal{X}_s$
coincides with their critical process is one of the open questions listed
at the end of this subsection.

\emph{The difficulty of non-normality.}
Even when $R_j$ and $L_j$ are localized, the
projector $P_j = R_j L_j^* / (L_j^* R_j)$ can blow up when $L_j^* R_j$ is
small. This obstructs the usual Hermitian arguments for Wegner and
Minami estimates~\cite{wegner,minami}.
We overcome this by Gaussian row resampling, which gives an exact
weighted intensity. An overlap bound controls the cost of removing
the weight. Comparing the residues of resolvent columns on the ring
and on a collection of independent open chains then allows us to
count eigenvalues throughout the range $W=o(\sqrt N)$.

\emph{Open questions.}
\begin{itemize}
\item The spectral edge $|z| \approx 1$, which is excluded by working in the
bulk disk $K_\delta$.
\item Non-Gaussian entries. Each Gaussian identity listed under \emph{Role of
Gaussianity} in Section~\ref{subsec:heuristic} would need a substitute.
\item Whether $\mathcal{X}_s$ coincides with the critical process for
products of Gaussian matrices~\cite{lww,lw}.
\end{itemize}

\subsection{Heuristic picture and proof strategy}\label{subsec:heuristic}\label{subsec:strategy}\label{read:strategy}

\emph{Origin of the scales $W^2$ and $W \asymp \sqrt{N}$.}
Let $\mu_k = \|v_{B_k}\|_2^2$ be the block masses of an eigenvector $v$,
$y_k = \log(\mu_{k+1}/\mu_k)$ their log increments, and
$D_k = \sum_{j\in J_k} \mu_j/\mu_k$, where $J_k=\{k-1,k,k+1\}$ is the set
of blocks coupled to block $k$ (Section~\ref{subsec:notation}). Under the eigenpair intensity at $z$,
Lemma~\ref{lem:jac} shows that the increments have density proportional to
$e^{-WV_z(y)}$ times a positive prefactor rational in the masses, where
\begin{equation}\label{eq:intro-energy}
  V_z(y) = \sum_k \bigl[\log(D_k/3) + q(3/D_k - 1)\bigr].
\end{equation}
On the ring, $D_k = 1 + e^{-y_{k-1}} + e^{y_k}$ and $\sum_k y_k = 0$, so
expanding around $y = 0$ yields
\begin{equation}\label{eq:heuristicV}
  V_z(y) = \frac{1 - q}{3}\sum_k y_k^2
    + \frac{2q - 1}{18}\sum_k (y_k - y_{k-1})^2
    + O\!\Bigl(\sum_k |y_k|^3\Bigr).
\end{equation}
In the quadratic approximation, the variance of the sum of $n$ consecutive
increments is of order $n/W$ on scales up to half the ring. This predicts
order-one variation of the log-masses over $W$ blocks, or $W^2$ sites, and
fluctuations of order $\sqrt N/W$ on the scale of the ring. The prefactor
in the exact density also enters the proofs.

At $q=1/2$ the second sum in~\eqref{eq:heuristicV} disappears. In the quadratic model the
increments then have variance $3/W$ before conditioning their sum
to vanish. Consequently
\[
 \Var(\log(\mu_{i+l}/\mu_i))=\frac{3l}{W}
             \left(1-\frac l{\mathsf L}\right),\qquad
 0\le l\le\mathsf L .
\]
This calculation explains both the $W$ blocks in a localization
length and the return to zero at the end of a circuit. For general
$q$ the unconditioned inverse precision at frequency zero is $3/[2W(1-q)]$.
Multiplying by $\mathsf L$ gives the bridge time
$3\mathsf h/[2(1-q)]$. Section~\ref{gin-sec:kpos-closure} shows how
to remove the neighboring-increment term by a linear filter and
then to perform the analogous operation on matrix fields.

To see how the Jacobian produces spatial decay, delete one row in the last
block of an open chain of $n$ blocks. For the resulting kernel line, set
$S=\log(\mu_n/\mu_1)$. Its Jacobian prefactor contains $e^{S/2}$
in~\eqref{eq:profilealloc}. In the approximation retaining just the long-wavelength
quadratic term in~\eqref{eq:heuristicV}, the unweighted
$S$ is centered Gaussian with variance
$\sigma_S^2=3(n-1)/[2W(1-q)]$. Tilting this Gaussian by $e^{S/2}$ shifts
its mean to $\sigma_S^2/2$, giving
\[
  \E_{\rm tilt}e^{-pS}=\exp\{-p(1-p)\sigma_S^2/2\},\qquad 0<p<1.
\]
For large $W$ and $2\le n\le W^2$, \eqref{u:tilts} proves the
corresponding exponential upper bound
for the exact kernel-line law at $p=3/4$. Row averaging then turns this
far-end mass estimate into decay of the Green function
(Proposition~\ref{prop:green}).

\begin{figure}[!htbp]
\centering
\begin{tikzpicture}[x=1cm,y=1cm,
  box/.style={draw, fill=white, rounded corners=2pt, font=\footnotesize, inner sep=2.2pt, align=center, minimum width=2.66cm, minimum height=0.78cm},
  thm/.style={box, fill=black!9, thick},
  dep/.style={->, >=stealth, thin},
  weak/.style={->, >=stealth, thin, dashed},
  lane/.style={font=\footnotesize\bfseries, text=black!70, align=left},
  band/.style={fill=black!5, rounded corners=5pt}]
\def\ca{4.00}\def\cb{7.30}\def\cc{10.60}\def\cd{13.90}
\foreach \y in {0,-1.52,-3.04,-4.56}
  \fill[band] (0,\y-.63) rectangle (15.58,\y+.63);
\node[lane,anchor=west] at (.04,0) {Part~\ref{part:foundations}\\{\mdseries Spatial decay}};
\node[box] (curv) at (\ca,0) {Lem.~\ref{lem:jac}\\curvature};
\node[thm] (mass) at (\cb,0) {Thm.~\ref{mass}\\localization};
\node[box] (tilt) at (\cc,0) {\S\ref{u:aux}\\mass ratios};
\node[box] (green) at (\cd,0) {Prop.~\ref{prop:green}\\Green function};
\draw[dep] (curv)--(mass); \draw[dep] (tilt)--(green);
\node[lane,anchor=west] at (.04,-1.52) {Part~\ref{part:poisson}\\{\mdseries $W=o(\sqrt N)$}};
\node[box] (row) at (\ca,-1.52) {Lem.~\ref{lem:area}\\row averaging};
\node[box] (hits) at (\cb,-1.52) {Lem.~\ref{lem:unmark}\\multiple hits};
\node[box] (cut) at (\cc,-1.52) {\S\ref{u:end}\\residue test};
\node[thm] (poisson) at (\cd,-1.52) {Thm.~\ref{thm:bulkppp}\\Poisson limit};
\draw[dep] (row)--(hits); \draw[dep] (hits)--(cut); \draw[dep] (cut)--(poisson);
\node[lane,anchor=west] at (.04,-3.04) {Part~\ref{part:ginibre}\\{\mdseries $W\gg\sqrt N$}};
\node[box] (flag) at (\ca,-3.04) {Prop.~\ref{gin-prop:flag}\\ordered flag};
\node[box] (fields) at (\cb,-3.04) {\S\ref{sec:ginibre-fields}--\ref{gin-sec:kbr-ordinary}\\matrix fields};
\node[box] (forward) at (\cc,-3.04) {\S\ref{gin-sec:kbulk-special}--\ref{sec:nb-rank-defects}\\forward sum};
\node[thm] (gin) at (\cd,-3.04) {\S\ref{sec:ginibre-limits}\\Ginibre and QUE};
\draw[dep] (flag)--(fields); \draw[dep] (fields)--(forward); \draw[dep] (forward)--(gin);
\node[lane,anchor=west] at (.04,-4.56) {Part~\ref{part:critical}\\{\mdseries $N/W^2\to\tau$}};
\node[box] (bridges) at (\ca,-4.56) {Lem.~\ref{lem:nb-bridges}\\two bridges};
\node[box] (ode) at (\cb,-4.56) {\S\ref{iv:center-det}\\limiting ODE};
\node[box] (hier) at (\cc,-4.56) {Thm.~\ref{thm:critical-hierarchy}\\correlations};
\node[thm] (crit) at (\cd,-4.56) {Thm.~\ref{thm:iv-intro}\\crossover};
\draw[dep] (bridges)--(ode); \draw[dep] (ode)--(hier); \draw[dep] (hier)--(crit);
\draw[weak] (forward.south west)--(ode.north east);
\end{tikzpicture}
\caption{Main steps in the four parts. The dashed arrow indicates
where the same forward sum enters the critical limit.}\label{fig:roadmap}
\end{figure}
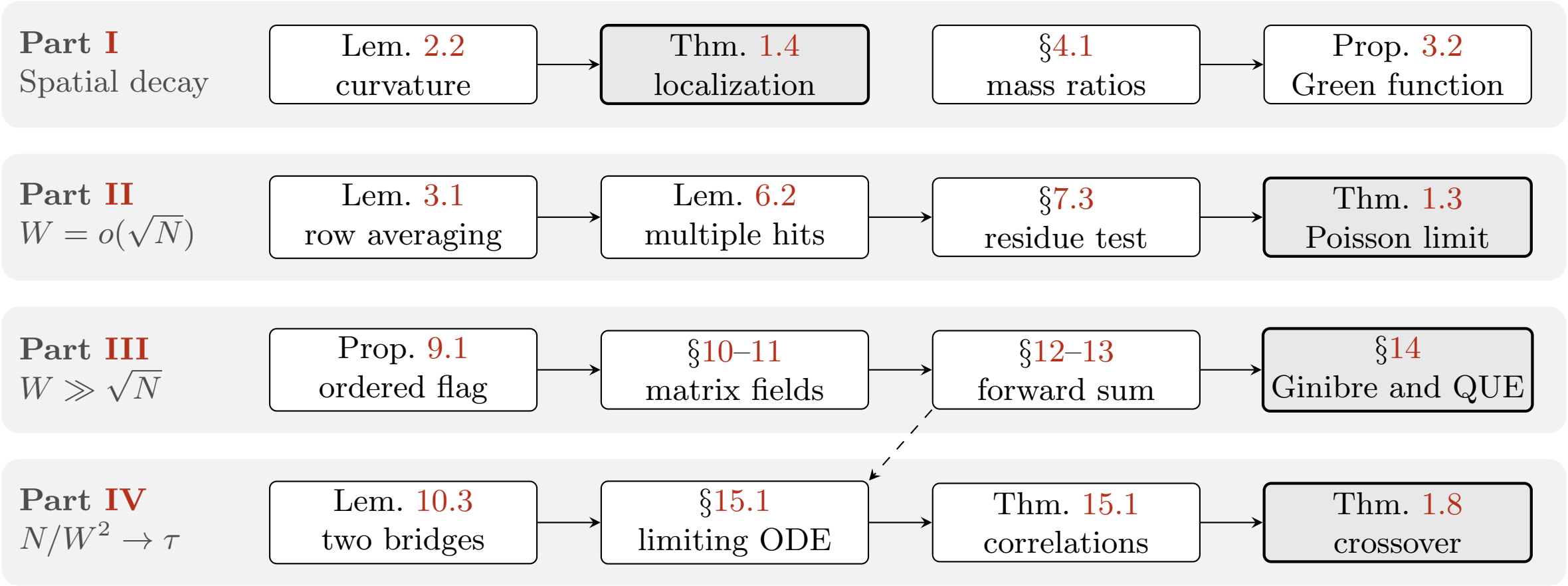

\emph{Proof overview across the four parts.}
All four parts start from the projective Kac--Rice formula~\eqref{eq:kacrice}
in Section~\ref{sec:kacrice-general}. Figure~\ref{fig:roadmap} maps the main
dependencies.
\begin{itemize}
\item \textbf{Part~\ref{part:foundations} (Eigenvectors and spatial decay,
Sections~\ref{sec:mass}--\ref{sec:gibbsproofs}).}
We control the prefactor $\Psi_z$ in Lemma~\ref{lem:jac} through
directional derivatives of $-\log\rho_z$. An upper curvature bound
along cutoffs proves localization (Theorem~\ref{mass}). An exact
allocation-table expansion of the drift along the path
(Appendix~\ref{app:kernel}) yields exponential decay of the far-end
mass ratio~\eqref{u:tilts} and hence of the resolvent
(Proposition~\ref{prop:green}).
Averaging a whole Gaussian row replaces the Hermitian Wegner estimate and
gives eigenvector correlation decay (Proposition~\ref{prop:corr}).
\item \textbf{Part~\ref{part:poisson} (Poisson statistics,
Sections~\ref{sec:stats}--\ref{prf:prop:overlap}).}
Row locality yields the infinite-volume density (Lemma~\ref{lem:density}).
Resampling the marked row gives a ratio of two characteristic
polynomials. On a disk free of poles, a second zero close to the mark
forces the derivative there to be small relative to its supremum on
the disk. Cauchy's estimates
(Lemma~\ref{lem:unmark}) and an overlap second-moment bound
(Proposition~\ref{prop:overlap}) replace the Minami estimate.
We compare a normalized resolvent column across a cut in~\eqref{u:local}.
The absence of a power of $W$ in the leading error lets us
match poles in a microscopic window even when $N/W^2$
tends to infinity arbitrarily slowly (Section~\ref{u:end}).
Appendix~\ref{app:growing-density} proves the
polynomial rate~\eqref{eq:bulk-density-limit} and sharpens it
in~\eqref{eq:improvedring}.
\item \textbf{Part~\ref{part:ginibre} (Ginibre statistics and QUE,
Sections~\ref{sec:ginibre}--\ref{sec:ginibre-limits}).}
Extending~\eqref{eq:kacrice} to ordered Schur
flags extracts $|\mathcal{V}(z)|^2$ exactly (Proposition~\ref{gin-prop:flag}),
and Gaussian duality splits the complementary determinant into a positive
frame field, a compact unitary field, and a special determinant, whose
fluctuation determinants cancel mode by mode. With $q=|a|^2$ and $P$ the
three-block averaging matrix, let $\Delta_q=\det'[(I-P)(I+(1-2q)P)]$,
where $\det'$ is the product of the eigenvalues over the nonconstant
Fourier modes (see Section~\ref{sec:ginibre}). The two fields contribute
$\Delta_q^{-k^2/2}$ each, and the special determinant contributes
$\Delta_q^{k^2}$ (Lemmas~\ref{gin-lem:quadratic}
and~\ref{gin-lem:sp-local}).
As $\mathsf h\to0$, only the common Haar unitary survives, giving the Ginibre kernel via the
Harish-Chandra--Itzykson--Zuber integral~\cite{hc,iz}.
\item \textbf{Part~\ref{part:critical} (Critical crossover,
Sections~\ref{iv:center}--\ref{rev:windows}).}
Starting from the same ordered-flag formula at $\mathsf{L}/W \to \tau$, the
positive and unitary reference fields converge to Brownian bridges of duration
$\mathsf T=3\tau/2$ at the origin and $\mathsf T/(1-q)$ at energy $a$.
The forward sum~\eqref{eq:border} in the special determinant becomes
a $2k^2$-dimensional linear ODE (Section~\ref{iv:center-det}).
Pinned characteristic-polynomial bounds upgrade correlation limits to
window total variation (Section~\ref{rev:windows}). A diagonal argument
using Theorem~\ref{thm:bulkppp} gives the Poisson endpoint as
$\tau\to\infty$ (Corollary~\ref{cor:oneparameter}).
\end{itemize}

\phantomsection\label{read:guide}\emph{Reading guide.}
After Section~\ref{sec:kacrice-general}, the parts can be read according to
the regime of interest.
\begin{itemize}
\item For the \emph{localized regime} (Theorems~\ref{mass},
\ref{thm:intro-density} and~\ref{thm:bulkppp}), read
Parts~\ref{part:foundations} and~\ref{part:poisson}, with
Appendices~\ref{app:tech}--\ref{app:growing-density}.
\item For \emph{Ginibre statistics, delocalization and QUE}
(Theorems~\ref{thm:gin-bulk} and~\ref{wide}, Corollary~\ref{cor:wide-que}),
start with the calculation for $k=1$ on page~\pageref{read:scalar}
and continue through Part~\ref{part:ginibre}.
\item For the \emph{critical crossover} (Theorem~\ref{thm:iv-intro}),
read Sections~\ref{sec:ginibre}--\ref{sec:nb-rank-defects} of
Part~\ref{part:ginibre}, then Part~\ref{part:critical}.
On a first reading one may take the bridge comparison
(Lemma~\ref{lem:nb-bridges}) and the joint tail bound
\eqref{eq:joint-tail} as inputs.
\end{itemize}

\emph{Role of Gaussianity.}
Our arguments rely heavily on the complex Gaussian law. Block-unitary
invariance reduces directions to a fixed frame. Gaussian regression and Wick
contraction make the Kac--Rice formula and determinant duality explicit.
Row resampling drives the spectral averaging and pencil bounds. Radial
variables become Wishart matrices. Extending these results to non-Gaussian
entries would require substitutes for each identity.

\subsection{Notation and conventions}\label{subsec:notation}

\emph{Distances and blocks.}
On a cycle of length $L$ we write $d_L(i,j) = \min(|i-j|, L - |i-j|)$ and
$d_L(i,A)=\min_{j\in A}d_L(i,j)$ for a set $A$. Thus $d_\ell$ is the
distance between block indices on a ring of $\ell$ blocks, and $d_m$ the
distance between sites on a ring of $m$ sites. On an open chain we use
$|i-j|$ instead. We write
\[
 J_k=\{k-1,k,k+1\}
\]
for the block neighborhood of $k$, with indices read modulo $\ell$ on a
ring of $\ell$ blocks and intersected with $\{1,\ldots,n\}$ on an open chain
of $n$ blocks, and $k(i)$ for the block containing site $i$. Integrals
over $\mathbb{C}$ use planar Lebesgue measure $d^2 z$.

\emph{Index ranges.}
In Parts~\ref{part:foundations} and~\ref{part:poisson}, a sum or product
without a displayed range runs over the full range of its index. A block
index runs over all blocks of the ring or path under consideration, that is,
over $1,\ldots,\ell$ on a ring or path of $\ell$ blocks, with indices read
modulo $\ell$ on a ring. An edge index $e$, where edge $e$ joins blocks
$e$ and $e+1$, runs over $1,\ldots,\ell$ on a ring and over $1,\ldots,\ell-1$ on
a path.
When $n$ denotes the number of blocks of an open path, the ranges
are $1,\ldots,n$ and $1,\ldots,n-1$, respectively. A scalar site
index runs over all sites, and the index $j$ of $\lambda_j$ over all
eigenvalues.

\emph{Submatrices, resolvents, and eigenpairs.}
$X_{IJ}$ denotes the submatrix with row blocks $I$ and column blocks $J$.
$G(z) = (X - zI)^{-1}$ has scalar entries $G(x,y)$ and blocks $G_{ij}(z)$.
For each simple eigenvalue $\lambda_j$, $R_j$ and $L_j$ are unit right and
left eigenvectors ($X R_j = \lambda_j R_j$, $L_j^* X = \lambda_j L_j^*$), and
$P_j = R_j L_j^* / (L_j^* R_j)$ is the rank-one spectral projector (the
residue of $-G$ at $\lambda_j$, with $\|P_j\| = 1/|L_j^* R_j| \ge 1$).

\emph{Neighborhood masses and asymptotics.}
For squared block norms $\mu_j$, set $\mu(J_k) = \sum_{j\in J_k}\mu_j$ and
$p_{kj} = \mu_j/\mu(J_k)$ for $j\in J_k$. We reserve $z$ for a deterministic spectral
parameter, $\lambda$ for a marked eigenvalue (an eigenvalue singled out in a
sum over eigenvalues, or the eigenvalue on which a Kac--Rice formula
conditions), $\|\cdot\|$ for Euclidean or
operator norm, and $s_{\min}$ for the least singular value. We write
$u_N \ll v_N$ for $u_N/v_N \to 0$. We write $\ones$ for the all-ones
vector, $\ones_I$ for the indicator vector of a set $I$ of indices, and
$\mathbf 1_A$ for the indicator of an event $A$. Constants $c, C, A > 0$ may depend on
$\delta$ and indicated subscripts and may change from line to line.
Table~\ref{tab:notation} collects frequently used notation for
Parts~\ref{part:foundations}--\ref{part:poisson}.

\emph{Letters with several meanings.}
$P_j$ is a spectral projector, whereas $P$ without index is the
three-block averaging matrix of Parts~\ref{part:ginibre}--\ref{part:critical}.
In Definition~\ref{def:crit}, $\mathsf Y$ is the positive bridge and
$\mathsf P,\mathsf Q$ are tensor products of the normalized fields.
The Brownian time is $\mathsf T$. In Part~\ref{part:ginibre},
$T$ is the strictly upper triangular part of a Schur form and
$T_i$ are the block Gram matrices of a frame. The letter $m$
denotes a box size in Parts~\ref{part:foundations}--\ref{part:poisson}
and a winding number in Definition~\ref{def:crit}. The sans-serif
$\mathsf m$ is $N-k$.

\begin{table}[!htbp]
\centering
\caption{Frequently used notation in Parts~\ref{part:foundations}--\ref{part:poisson}.}\label{tab:notation}
\small
\renewcommand{\arraystretch}{1.12}
\begin{tabular}{@{}>{\raggedright\arraybackslash}p{0.23\textwidth}>{\raggedright\arraybackslash}p{0.53\textwidth}>{\raggedright\arraybackslash}p{0.18\textwidth}@{}}
\toprule
Symbol & Meaning & Introduced \\
\midrule
$N$, $m=W\ell$, $n$ & ring size, box size, number of blocks in a path & \S\ref{subsec:model}, \S\ref{subsec:notation} \\
$B_k$, $J_k$, $k(i)$, $d_\ell$ & block $k$, neighborhood of $k$, block of site $i$, cyclic distance & \S\ref{subsec:notation} \\
$K_\delta$, $X^{\rm op}$ & bulk disk $\{|z|^2\le 1-\delta\}$, ordinary open chain & \S\ref{subsec:model} \\
$q=|z|^2$ & squared modulus of the spectral parameter ($q=|a|^2$ in Parts~\ref{part:ginibre}--\ref{part:critical}) & \S\ref{subsec:model} \\
$\mu_k$, $\pi_k$, $x_k$, $y_k$ & block masses and normalized profile, pinned log-masses and increments & \S\ref{sec:mass}, \S\ref{subsec:gibbs} \\
$\mu(J_k)=S_k$, $p_{kj}$ & neighborhood mass, variance shares & \S\ref{subsec:notation} \\
$V_z$, $D_k$ & energy of the increments, relative neighborhood mass & \eqref{eq:intro-energy} \\
$\mathsf{Q}_z^{\rm R}$, $\mathsf{Q}_z^{\rm L}$, $\mathsf{Q}_z^{\rm RL}$ & normalized eigenpair intensities (right, left, joint) & Def.~\ref{def:intensity}, Lem.~\ref{lem:area} \\
$\rho_z$, $\Psi_z$ & pinned log-mass density and prefactor & Lem.~\ref{lem:jac} \\
$\nu_{W,m}$, $\nu_W$ & mean per-site eigenvalue density, infinite-volume limit & Def.~\ref{def:density} \\
$G$, $G_{ij}$, $G(x,y)$ & resolvent, $(i,j)$ block, scalar entry & \S\ref{subsec:notation} \\
$G^{[J]}$, $G^{(i)}$ & principal block-submatrix resolvent, single-site minor resolvent & Prop.~\ref{prop:green}, \S\ref{subsec:avg} \\
$s$, $W_0(\delta)$ & fractional-moment exponent, width threshold & Prop.~\ref{prop:green} \\
$R_j$, $L_j$, $P_j$ & unit right/left eigenvectors, spectral projector & \S\ref{subsec:notation} \\
$\mathcal S$ & log ratio of kernel-line masses & \S\ref{u:aux} \\
$\widehat R$, $\widehat L$, $\mathbf{h}_i$, $v_i$ & eigenvectors normalized at the distinguished row, scaled kernel vector, conditional variance & \S\ref{subsec:avg} \\
$\omega_i$, $\Gamma$, $\sigma_z$ & row weight, total weight, $\Gamma$-weighted intensity & Lem.~\ref{lem:area} \\
$t_k$, $u_k$, $\mathcal{O}$ & block masses of $R$ and $L$, normalized overlap & \eqref{eq:totalmark} \\
$Z_{i,p}$ & pinned weight $e^{-q/v_i}\Gamma^{-p}$ & \S\ref{subsec:pin} \\
$Y$, $Q$ & direct sum of decoupled paths, one path & \S\ref{u:end} \\
$\mathsf{Q}_z^{\rm op}$, $\nu_{W,m}^{\rm op}$ & joint intensity and density on an ordinary path & \S\ref{subsec:overlap} \\
$H$ & ratio of determinants before and after row resampling & \S\ref{u:multi} \\
\bottomrule
\end{tabular}
\end{table}

\part{Eigenvectors and spatial decay}\label{part:foundations}
\emph{Guide to Part~\ref{part:foundations}.}
Section~\ref{sec:kacrice-general} computes the law of the block masses
of an eigenvector and bounds the curvature of its logarithm; this
gives Theorem~\ref{mass}. Section~\ref{sec:spatial} integrates out a
single Gaussian row, which turns statements about eigenpairs into
statements about the resolvent and yields the decay of the Green
function and of eigenvector correlations on the scale $W^2$.
Section~\ref{sec:gibbsproofs} studies the energy more closely: small
scores force small increments, and the mass at a deleted row
dominates the mass at distance $d$ by a factor $e^{cd/W}$. The last
estimate relies on the allocation table of
Appendix~\ref{app:kernel}.

\section{The eigenline Jacobian}\label{sec:kacrice-general}\label{sec:mass}
\label{subsec:intensity}\label{subsec:kacrice}
In this section we compute the law of the block masses of an eigenline
(Lemma~\ref{lem:jac}) and deduce Theorem~\ref{mass}. Throughout, a
\emph{box} is a ring or an ordinary path of $\ell$ blocks, with $m=\ell W$
sites; on the path the neighborhoods $J_i$ are truncated at the two ends.
Two blocks $i\sim j$ are joined by a bond if they are consecutive (cyclically
on the ring).

For a nonzero vector $v\in\C^m$ write $\mu_i=\|v_{B_i}\|^2$ and
$\pi_i=\mu_i/\|v\|^2$ for its block masses and normalized block masses.
For a set $I$ of blocks, $\mu(I)$ and $\pi(I)$ denote the sums over
$i\in I$. We also set
\[
 S_i=\mu(J_i),\qquad D_i=S_i/\mu_i,\qquad p_{ij}=\mu_j/S_i\quad(j\in J_i),
\]
so that $D_i\ge1$ and $p_{i\cdot}$ is a probability vector on $J_i$.
\begin{definition}[Eigenpair intensity]\label{def:intensity}
For nonnegative Borel $f$ define the projective law
$\mathsf Q_z=\mathsf Q_z^{\rm R}$ by
\[
 \E\sum_j f(\lambda_j,[R_j])
 =m\int_\C\nu_{W,m}(z)\mathsf Q_z[f(z,\cdot)]\,d^2z.
\]
The left law $\mathsf Q_z^{\rm L}$ is defined in the same way with
$[L_j]$ in place of $[R_j]$.
\end{definition}
\emph{The version at a prescribed $z$.} The definition determines
$\nu_{W,m}(z)\mathsf Q_z$ only for almost every $z$. We fix a version as
follows. The scalar $\gamma_X=m^{-1}\tr X$ is a centered circular complex
Gaussian of variance $1/(3Wm)$, independent of $X_0=X-\gamma_XI$, because
the diagonal entries of $X$ are independent with a common variance. The
eigenvalues of $X$ are those of $X_0$ translated by $\gamma_X$, and both
eigenlines are the same. Integrating over $\gamma_X$ first gives
\[
 m\,\nu_{W,m}(z)\mathsf Q_z[f(z,\cdot)]
 =\E\sum_j\varphi(z-\lambda_j(X_0))f(z,[R_j(X_0)]),
\]
where $\varphi$ is the density of $\gamma_X$. The right side is defined
for every $z$, and this is the version we use.

\emph{The left law.} Since $L_j$ is a right eigenvector of $X^*$ at
$\bar\lambda_j$, and $X^*$ has the same law as $X$, the law
$\mathsf Q_z^{\rm L}$ is $\mathsf Q_{\bar z}^{\rm R}$. All statements below
depend on $z$ only through $q=|z|^2$, so they hold for both laws.

\emph{Regularity and invariance.} Almost surely the spectrum is simple and
no eigenvector has a zero coordinate (Appendix~\ref{app:nonvanishing}); in
particular all block masses are positive. The law of $X$ is invariant under
$X\mapsto\mathcal UX\mathcal U^*$ for every block-diagonal unitary
$\mathcal U=\diag(U_1,\ldots,U_\ell)$. Hence $\mathsf Q_z$ is invariant
under $[v]\mapsto[\mathcal Uv]$: given the normalized masses $\pi$, the
unit vectors $v_{B_i}/\|v_{B_i}\|$ are independent and uniform on the
spheres, modulo a common phase.

\emph{One change of variables for the Kac--Rice formulas.}
We use the following elementary version of the weighted formula
(cf.~\cite{aw,at}). Let $F(s,X)$ have as many real components as
parameters $s$, be smooth in $s$ and affine of full rank in the
random entries $X$. Locally split the latter as $(u,w)$ so
$F=A(s)u+b(s,w)$ with $A$ invertible. At fixed $w$ count the
preimages of $u$ under $s\mapsto u_*(s,w)=-A^{-1}b$. Its Jacobian is
$|\det_{\mathbb R}\partial_s F|/|\det_{\mathbb R} A|$ at the zero,
by differentiating $F(s,u_*,w)=0$. The area formula
with the joint density of $(u,w)$ and any nonnegative Borel test,
followed by integration in $w$, gives the density of $F$ at zero
times the conditional Jacobian with the test inside. A partition
of unity and exhaustion suffice for all charts. Multiplying $F$
by a smooth invertible matrix depending on $s$ changes nothing:
its determinant cancels and its derivative multiplies zero.

Apply this with $s=(z,\theta)$, $v(\theta)$ a holomorphic projective
chart and $F=\sqrt{3W}(X-zI)v(\theta)$. The components are independent
with variances $S_{k(i)}>0$ on the positive-mass chart, which contains
all eigenlines almost surely by Appendix~\ref{app:nonvanishing}.
At a simple zero the $\theta$ columns span $\operatorname{ran}(X-zI)$,
transverse to $v$. The real Jacobian is the squared modulus of the
complex one. Thus with $p_{z,\theta}$ the density of $F$,
\begin{equation}\label{eq:kacrice}
 \E\sum_j f(\lambda_j,[R_j])
 =\int f(z,[v(\theta)])p_{z,\theta}(0)
 \E[|\det\partial F|^2\mid F=0]\,d^2z\,d\theta .
\end{equation}

\emph{The same fiber at every $z$.}
In the variable $Y=X-zI$ the scalar-shift law at $z$ is the
law at any $z_0$ multiplied by $p_X(Y+zI)/p_X(Y+z_0I)$, with
$p_X$ the Gaussian density on the support. This follows by
evaluating $X$ at $X_0+(z-\lambda_j(X_0))I$ in the shift formula.
The very same rule holds on the right of~\eqref{eq:kacrice}, since
the constraint on $Y$,
the eliminated coordinates and both Jacobians are independent
of $z$. Hence equality as measures at one generic $z_0$
(use a countable determining class) gives equality for every $z$
with arbitrary Borel marks, including the left line.
We use this argument below whenever the constraint and weight
are functions of $Y$ and the directions alone.

\subsection{The law of the block masses}\label{prf:lem:jac}\label{subsec:gibbs}
By homogeneity we may pin $\mu_\ell=1$. We use
$x_i=\log\mu_i$, $i<\ell$, with $x_\ell=0$, and the increments
$y_i=x_{i+1}-x_i$. On the path, $(y_1,\ldots,y_{\ell-1})$ is a linear
image of $(x_1,\ldots,x_{\ell-1})$ with determinant $\pm1$. On the ring
there is one more increment, $y_\ell=x_1-x_\ell$, and $\sum_iy_i=0$; any
$\ell-1$ of the increments are again coordinates of determinant $\pm1$.
So densities with respect to $dx$ and $dy$ agree.
\begin{lemma}[Block-mass density and curvature]\label{lem:jac}
On either box, under $\mathsf Q_z$ the pinned log masses
$x=(x_1,\ldots,x_{\ell-1})$ have a density with respect to Lebesgue
measure of the form
$\rho_z\propto e^{-WV_z}\Psi_z$, with $\Psi_z$ given by
\eqref{eq:Psiformula} below and
\begin{equation}\label{eq:energy}
  V_z = \sum_k \bigl[\log(D_k/3) + q(3/D_k - 1)\bigr],\qquad q=|z|^2 .
\end{equation}
Let $U = -\log\rho_z$. For $h \in \mathbb{R}^\ell$ let $\partial_h$
denote the derivative in the pinned direction $h - h_\ell\ones$, that is,
the derivative at $t=0$ along $\mu_i\mapsto\mu_ie^{t(h_i-h_\ell)}$. Then
\begin{equation}\label{eq:uppercurv}
  \partial_h^2 U \le C(W + 1)\sum_{i\sim j} (h_i - h_j)^2,
\end{equation}
where the sum runs over the bonds of the box and $C$ is absolute.
\end{lemma}
\begin{proof}
\emph{Step 1. Removing the angles.}
Use local branches of the logarithm in the chart $v_{B_i}=c_i(1,w_i)$ with $c_\ell=1$,
coordinates $\theta=((\log c_i)_{i<\ell},(w_i)_{i\le\ell})$ and
$w_i\in\C^{W-1}$. For the density $\varrho$ in~\eqref{eq:kacrice}
at fixed $z$ we claim
\begin{equation}\label{eq:chartreduction}
 \rho_z(x)\propto\varrho(\theta_x),\qquad
 \theta_x:\quad w_i=0,\quad c_i=\sqrt{\mu_i}=e^{x_i/2}.
\end{equation}
Indeed $x_i=2\Re\log c_i+\log(1+|w_i|^2)-\log(1+|w_\ell|^2)$.
Changing real log amplitudes to $x$ thus has constant Jacobian.
Given $x$, the phases are uniform and the $w_i$ are independent
with densities proportional to $(1+|w_i|^2)^{-W}$ by block
invariance (divide a standard Gaussian vector by its first entry).
Thus after division by this positive angular density, $\varrho$
is independent of the angles almost everywhere, hence everywhere
by continuity. This justifies evaluation at $\theta_x$.

\emph{Step 2. The constraint.}
At $\theta_x$, row $a\in B_i$ of $F=0$ reads
$\sum_{j\in J_i}Y_j=\sqrt{3W}zc_i\ind{a=(i,1)}$,
where $Y_j=\sqrt{3W}c_jX_{a,(j,1)}$ are independent centered
complex Gaussians of variances $\mu_j$. Thus
$p_{z,\theta_x}(0)=\prod_i[(\pi S_i)^{-W}e^{-3Wq/D_i}]$.

\emph{Step 3. Transverse columns.}
Differentiating in $w_{j,b}$ gives
$c_j\sqrt{3W}(X-zI)_{\cdot,(j,b)}$, $b\ge2$, independent of
the constraint. Extracting the $c_j$ in the squared determinant
leaves standard complex Gaussians on allowed entries with shift
$-\sqrt{3W}z$ on the diagonal, and contributes with the density
\begin{equation}\label{eq:constraintfactor}
 p_{z,\theta_x}(0)\prod_j\mu_j^{W-1}
 =(3\pi e^q)^{-m}e^{-WV_z}\prod_j\mu_j^{-1}.
\end{equation}

\emph{Step 4. Amplitude columns.}
For $\alpha_j=d\log c_j$, $\alpha_\ell=0$, $\xi=dz$, subtract
$\alpha_i F_a$ from the differential to obtain
\begin{equation}\label{eq:amplitudetangent}
 \tau_a(\alpha,\xi)=\sum_{j\in J_i}Y_j(\alpha_j-\alpha_i)
 -\sqrt{3W}c_i\,\xi\,\ind{a=(i,1)} .
\end{equation}
Write $\bar\alpha_i=\sum_jp_{ij}\alpha_j$ and
$\Sigma_i=\sum_j p_{ij}|\alpha_j-\bar\alpha_i|^2
=\tfrac12\sum_{j,l}p_{ij}p_{il}|\alpha_j-\alpha_l|^2$.
The residuals $Y_j-p_{ij}\sum_lY_l$ are independent of the sum
and have covariance $S_i(\diag p_{i\cdot}-p_{i\cdot}p_{i\cdot}^*)$.
Hence conditionally
\begin{equation}\label{eq:amplitudemoments}
 \Var\tau_a=S_i\Sigma_i,\qquad
 \E\tau_a=\sqrt{3W\mu_i}\,[z(\bar\alpha_i-\alpha_i)-\xi]\ind{a=(i,1)}.
\end{equation}
The rows remain independent, as do the two sets of columns.
Denote this conditional tangent matrix, with the transverse
factors extracted, by $\mathcal C$.

\emph{Step 5. Expanding once by rows.}
For independent rows $M_a$ with $G_a=\E M_a^*M_a$, expanding the
determinants gives
\[
 \E|\det M|^2=\mathcal D(G_1,\ldots,G_m)
 :=[t_1\cdots t_m]\det\Big(\sum_a t_aG_a\Big).
\]
Indeed the coefficient is multilinear and on rank-one inputs
$u_au_a^*$ equals $|\det(u_1,\ldots,u_m)|^2$. Thus it is positive
on semidefinite inputs exactly when their ranges admit independent
representatives, and is monotone in each slot.

Every row of block $i$ has centered second moment
$I_{{\rm tr}(J_i)}\oplus S_i\Sigma_i$, where the first term projects
onto the allowed transverse columns. Each row has at most one extra
rank-one term from its mean. Choosing it at a transverse row forces
the matching diagonal, deleting that row and column at price $3Wq$.
If $l_i$ such choices are made, $n_i=W-l_i$ rows remain.
The extra term of row $(i,1)$ can be spread equally over these
rows by symmetry and multilinearity, since choosing it twice gives
zero. Thus all remaining rows have common form
$I_{{\rm tr}(J_i)}\oplus S_i H_i$ on the surviving columns, with
\begin{equation}\label{eq:groupedrow}
 H_i=\Sigma_i+\beta_i^{\rm spec}|z(\bar\alpha_i-\alpha_i)-\xi|^2,
 \qquad \beta_i^{\rm spec}=3Wp_{ii}/n_i .
\end{equation}
Choose $r_i$ rows per block for the $\ell$ amplitude slots.
The others must match the remaining transverse columns bijectively
within the band. Combining with~\eqref{eq:constraintfactor} gives
the density $e^{-WV_z}\Psi_z$ up to normalization, with
\begin{equation}\label{eq:Psiformula}
 \Psi_z=\sum_{l,\mathbf r}c_{l,\mathbf r}
 \prod_i\frac{S_i^{r_i}}{\mu_i}\,
 \mathcal D(H_{k(1)},\ldots,H_{k(\ell)}).
\end{equation}
Each $i$ occurs $r_i$ times. The coefficient counts the matchings
times $\prod_i\binom{W-1}{l_i}(3Wq)^{l_i}\binom{n_i}{r_i}$,
as detailed in~\eqref{eq:tablecommon}. The kernel of $H_i$ consists
of $\alpha$ constant on $J_i$ with $\xi=0$. Thus the ranges are
fixed and each term is identically zero or everywhere positive.
Since the density integrates to one, $\Psi_z>0$ everywhere.

\emph{Step 6. Differentiating a local form.}
Along $h$ put $b_i=\sum_{j\sim i}|h_i-h_j|$ and
$\bar h_i=\sum_jp_{ij}h_j$. Since
$p_{ij}'=p_{ij}(h_j-\bar h_i)$ and
$p_{ij}''=p_{ij}[(h_j-\bar h_i)^2-\Var_{p_{i\cdot}}h]$,
$|p_{ij}^{(a)}|\le b_i^a p_{ij}$ for $a=1,2$. Thus the pair
formula and Cauchy--Schwarz give
\begin{equation}\label{eq:Sigmaderiv}
 \pm\Sigma_i^{(a)}\le(2b_i)^a\Sigma_i,
\end{equation}
\begin{equation}\label{eq:meanderiv}
 |\lambda_i^{(a)}|=\Big|\sum_jp_{ij}^{(a)}(\alpha_j-\bar\alpha_i)\Big|
 \le b_i^a\sqrt{\Sigma_i},\qquad \lambda_i=\bar\alpha_i-\alpha_i .
\end{equation}
For $L=z\lambda_i-\xi$, $\beta=\beta_i^{\rm spec}\le3W/n_i$,
we have $\sqrt\beta |L|\le\sqrt{H_i}$,
$\sqrt\beta |L^{(a)}|\le b_i^a\sqrt{\beta H_i}$ and
$|\beta^{(a)}|\le b_i^a\beta$. The product rule in
$\Sigma_i+\beta|L|^2$ therefore gives
\begin{equation}\label{core:rows}
 \pm H_i^{(a)}\le C b_i^a(W/n_i)^{a/2}H_i,\qquad a=1,2 .
\end{equation}

\emph{Step 7. Curvature by positive expansion.}
At the point of differentiation replace each form along $h$ by
$H_i^{1/2}e^{tA_i}H_i^{1/2}$ on its fixed range, where
$A_i=H_i^{-1/2}H_i'H_i^{-1/2}$. The resulting sum in
\eqref{eq:Psiformula} is log-convex. Indeed spectral resolution
and multilinearity give a positive sum of exponentials times the
log-convex mass factors. Values and first derivatives are unchanged.
By~\eqref{core:rows} the second derivative of each form changes by
at most $Cb_i^2(W/n_i)H_i$ in either order. Only one slot at a
time contributes to the change, so monotonicity and $r_i\le n_i$
give $(\log\Psi_z)''\ge-CW\sum_i b_i^2$.
Finally $|D_i'|\le b_iD_i$ and $0\le D_i''\le b_i^2D_i$ give
$V_z''\le7\sum_i b_i^2$. Since $\sum_i b_i^2\le
4\sum_{i\sim j}(h_i-h_j)^2$, this proves~\eqref{eq:uppercurv}.
\end{proof}

\subsection{Two consequences for the local forms}
We record two properties of the forms \eqref{eq:groupedrow}. The first is
used for the density lower bound in Lemma~\ref{lem:density}, the second
in Appendix~\ref{app:kernel}.

\emph{A lower bound in the spectral direction.} Keeping in the pair
formula for $\Sigma_k$ only the pairs that contain $k$, and applying the
Cauchy--Schwarz inequality,
\[
 \Sigma_k\ge p_{kk}\sum_{j\ne k}p_{kj}|\alpha_j-\alpha_k|^2
 \ge p_{kk}\,|\bar\alpha_k-\alpha_k|^2 .
\]
With $\lambda=\bar\alpha_k-\alpha_k$ and $\beta_k^{\rm spec}=(3W/n_k)p_{kk}$,
minimizing over $\lambda\in\C$ gives
\begin{equation}\label{eq:spectralrowbound}
 H_k\ge p_{kk}\Big(|\lambda|^2+\frac{3W}{n_k}|z\lambda-\xi|^2\Big)
 \ge p_{kk}\frac{3W/n_k}{1+3Wq/n_k}|\xi|^2\ge\tfrac34p_{kk}|\xi|^2 .
\end{equation}
The last step uses $3W/n_k\ge3$ and $q\le1$.

\emph{Edge minors.} Put $\xi=0$ and use the outward differences
$a_j=\alpha_j-\alpha_k$, $j\in J_k\setminus\{k\}$, as coordinates. With
$p=(p_{kj})_{j\ne k}$,
\[
 H_k=\diag(p)+(\beta_kq_k-1)pp^*,
\]
where $\beta_k=\beta_k^{\rm spec}$ and $q_k$ is the squared shift at block
$k$ (equal to $q$ here; Appendix~\ref{app:kernel} allows other values).
For a set $E\subset J_k\setminus\{k\}$ the matrix determinant lemma gives
$\det H_k[E,E]=\prod_{j\in E}p_{kj}\,[1+(\beta_kq_k-1)\sum_{j\in E}p_{kj}]$.
Since $\sum_{j\in J_k}p_{kj}=1$ and $p_{kj}S_k=\mu_j$,
\begin{equation}\label{eq:residual}
 T_k(E):=\det H_k[E,E]\prod_{j\in E}\frac{S_k}{\sqrt{\mu_k\mu_j}}
 =\left(\prod_{j\in E}\sqrt{\frac{\mu_j}{\mu_k}}\right)
 \left(\sum_{j\in J_k\setminus E}p_{kj}+\beta_kq_k\sum_{j\in E}p_{kj}\right).
\end{equation}
\subsection{Mass localization from directional curvature}\label{subsec:masslocal}

\begin{proof}[Proof of Theorem~\ref{mass}]
Let $A,B$ be disjoint nonempty subsets of a set $\Lambda$ of
blocks on the ring. Let $0\le h\le1$ equal one on $B$ and vanish
on $A\cup\Lambda^c$. Put $\kappa=C(W+1)\sum_{i\sim j}(h_i-h_j)^2$
as in~\eqref{eq:uppercurv}. For $0<u<1$,
\begin{equation}\label{eq:onedirection}
 \E_{\mathsf Q_z}[\pi(A)\ind{\pi(B)\ge u}]
 \le\sqrt{\kappa/(2\pi)}\log(1/u)\,\E_{\mathsf Q_z}\pi(\Lambda).
\end{equation}
Indeed on lines in direction $h-h_\ell\ones$ the conditional density
$g=e^{-U}$ satisfies $\sup g\le\sqrt{\kappa/(2\pi)}$ by integrating
$g(t+s)\ge g(t)e^{-sU'(t)-\kappa s^2/2}$ in $s$. Set
$a=\mu(A)+\mu(\Lambda^c)$ and $v=e^t\mu(B)/(a+e^t\mu(B))$.
Since normalization uses at least $a+e^t\mu(B)$,
\[
 \pi_t(B)\le v,\qquad
 \pi_t(A)\,dt\le\frac{\mu(A)}a(1-v)\,dt
 =\frac{\mu(A)}a\,d\log v,\qquad
 \pi_t(\Lambda)\ge\frac{\mu(A)}a .
\]
Integrate over $v\ge u$ with the density bound and average over
lines to obtain~\eqref{eq:onedirection}.

Sample a block $i$ with probabilities $\pi_i$. At scale $d=2^jr$
for integers $j\ge0$, $r\ge2$, partition the ring into intervals
$A$ of length $\lfloor d/2\rfloor$, allowing a shorter last one.
For $i\in A$ its shell of cyclic distances $[d,2d)$ lies in
$B_A=\{d/2\le\dist(\cdot,A)\le2d\}$. Omit empty $B_A$. Take
$\Lambda_A=\{\dist(\cdot,A)\le3d\}$ and interpolate $h$ linearly
in the distance from $A$ between the prescribed values. Then
$\kappa\le C(W+1)/d$ by the slopes, and the $\Lambda_A$ have
bounded overlap since $\lfloor d/2\rfloor\ge d/3$.
If the mass at distance at least $r$ from $i$ exceeds $\varepsilon$,
some shell has mass at least $u_j=\varepsilon 2^{-j-1}$. Thus its
probability under the joint sampling is at most
\[
 \sum_{j,A}\E[\pi(A)\ind{\pi(B_A)\ge u_j}]
 \le C\sum_{j\ge0}\sqrt{\frac{W+1}{2^jr}}\log(1/u_j)
 \le C'\sqrt{(W+1)/r}\log(2/\varepsilon).
\]
Choose $r=\lceil C_0(W+1)\varepsilon^{-2}\log^2(2/\varepsilon)\rceil$
to make this at most $\varepsilon$. Failure for every center implies
failure for the sampled center, and its ball has at most $(2r-1)W$
sites. Adjoint symmetry covers the left law.
\end{proof}

\section{Transmission, spatial decay and spectral averaging}\label{sec:spatial}
\subsection{Spectral averaging at a scalar site}\label{subsec:avg}

\emph{Kernel vectors at a distinguished row.} Let $X$ be the matrix of
either box, with $m$ sites, and set $s_{ij}=\E|X_{ij}|^2$. Fix a site
$i$, the \emph{distinguished row}. We write ${\rm ext}$ for the rows of
$X$ other than row $i$, $X^{(i)}$ for $X$ with row and column $i$
removed, $G^{(i)}(z)=(X^{(i)}-zI)^{-1}$, and $c_i$, $r_i$ for column and
row $i$ of $X$ without the entry $X_{ii}$. For every $z$ that is not an
eigenvalue of $X^{(i)}$ we order the site $i$ first and set
\begin{equation}\label{eq:kernelvectors}
 \widehat R(z)=\bigl(1;\,-G^{(i)}(z)c_i\bigr),\qquad
 \widehat L(z)^*=\bigl(1,\,-r_iG^{(i)}(z)\bigr).
\end{equation}
Thus $\widehat R(z)$ spans the kernel of the rows of $X-zI$ other than
row $i$, $\widehat L(z)^*$ spans the left kernel of the columns other
than column $i$, and both equal $1$ at $i$. We also set
\begin{equation}\label{eq:videf}
 f_i(z)=X_{i,:}\widehat R(z)-z,\qquad
 \mathbf h_i(z)_j=\sqrt{s_{ij}}\,\widehat R(j;z),\qquad
 v_i(z)=\|\mathbf h_i(z)\|^2=\sum_js_{ij}|\widehat R(j;z)|^2 ,
\end{equation}
where $\mathbf h_i(z)$ is indexed by the sites $j$ with $s_{ij}>0$. The
vector $\widehat R(z)$ and the number $v_i(z)$ depend only on ${\rm ext}$
and $z$, and $v_i(z)\ge s_{ii}=1/(3W)$ because $\widehat R(i;z)=1$. By
the Schur complement formula, with $G=(X-zI)^{-1}$,
\begin{equation}\label{eq:schurratios}
  G(i,i)=1/f_i(z),\qquad
  \widehat R = G(\cdot, i)/G(i,i), \qquad
  \widehat L^* = G(i, \cdot)/G(i,i),
\end{equation}
and $\det(X-zI)=\det(X^{(i)}-zI)f_i(z)$. Hence $z$ is an eigenvalue of
$X$ exactly when $f_i(z)=0$, provided it is not an eigenvalue of
$X^{(i)}$. Almost surely the spectrum is simple and no eigenvalue of $X$
is an eigenvalue of $X^{(i)}$ (Appendix~\ref{app:nonvanishing}). At an
eigenvalue $\lambda$ with eigenvectors $R,L$, all rows of $X-\lambda I$
annihilate $R$, so
\begin{equation}\label{eq:kernelateigen}
 \widehat R(\lambda)=R/R(i),\qquad \widehat L(\lambda)=L/L(i),\qquad
 v_i(\lambda)=\sum_js_{ij}|R(j)|^2/|R(i)|^2 .
\end{equation}
We omit the argument $z$ when the spectral parameter is fixed.

\begin{lemma}[Averaging a Gaussian row]\label{lem:area}
For an eigenpair $(\lambda,R,L)$ with spectral projector
$P=RL^*/(L^*R)$, set
\[
 \omega_i=v_i(\lambda)|P(i,i)|^2,\qquad \Gamma=\sum_i\omega_i .
\]
Let $\mathsf Q_z^{\rm RL}$ be the normalized joint intensity of both
eigenlines and the matrix, defined as in Definition~\ref{def:intensity} by
$\E\sum_jf(\lambda_j,[R_j],[L_j],X)
 =m\int\nu(z)\int f(z,\cdot)\,d\mathsf Q_z^{\rm RL}\,d^2z$, and set
$d\sigma_z=\nu(z)\Gamma\,d\mathsf Q_z^{\rm RL}$. For every measurable
$H\ge0$ of an eigenvalue, its two eigenlines and the matrix,
\begin{equation}\label{eq:rowmark}
  \int H\,d\sigma_z
  = \frac{1}{\pi m}\sum_i \E_{\rm ext}\!\left[
      e^{-q/v_i(z)}\,\E\bigl(H \mid {\rm ext},\, X_{i,:}\widehat R(z) = z\bigr)
    \right],
\end{equation}
where ${\rm ext}$, $\widehat R(z)$ and $v_i(z)$ refer to the
distinguished row $i$ of the summand. Moreover
\begin{equation}\label{eq:radialmark}
  \sigma_z(1) = \frac{1}{\pi m}\sum_{i=1}^m\E\,e^{-q/v_i(z)}
  = \frac{1}{\pi m}\,\E\#\{j : |\lambda_j| > |z|\}.
\end{equation}
\end{lemma}

We call $\omega_i$ the \emph{row weight} and $\Gamma$ the \emph{total
weight} of the eigenpair. Taking $H/\Gamma$ in place of $H$
in~\eqref{eq:rowmark} gives unweighted intensities; in particular
$\nu(z)=\int\Gamma^{-1}d\sigma_z$.

\begin{proof}
On the support of row $i$, $a_j=X_{ij}/\sqrt{s_{ij}}$ form a
standard Gaussian row independent of $\ext$. Thus
$f_i(z)=a\mathbf h_i(z)-z$ has conditional law $\CN(-z,v_i)$.
For $Z\sim\CN(b,u)$ integrate
$\PP(|Z|<t)\le\min(1,t^2/u)$ against $pt^{-p-1}dt$.
Using~\eqref{eq:schurratios} gives, for $0<p<2$ and any set of sites $B$,
\begin{equation}\label{eq:scalargaussian}
 \E|Z|^{-p}\le C_p u^{-p/2},\qquad
 \E(\|G(B,i)\|^p\mid\ext)\le C_p(\|\widehat R_B\|^2/v_i)^{p/2}.
\end{equation}
These bounds are uniform in deterministic shifts, since the
conditional estimate is uniform in the Gaussian mean.

\emph{Cancellation at the zero.}
The residue of $G(i,i)=1/f_i$ at $\lambda$ is $-P(i,i)$, so
$\omega_i|f_i'(\lambda)|^2=v_i(\lambda)$. Apply the change of
variables of Section~\ref{sec:kacrice-general} to $f_i$ off
the minor spectrum. All eigenvalues are included by
Appendix~\ref{app:nonvanishing}. The Jacobian $|f_i'|^2$
times $\omega_i$ cancels the $1/v_i$ in the density
$e^{-q/v_i}/(\pi v_i)$. The conditional row is realized by
\[
 a=a_0+(z-a_0\mathbf h_i)\mathbf h_i^*/v_i
\]
for an independent standard row $a_0$. Here $f_i'=a\mathbf h_i'-1$
is almost surely nonzero. If it is constant under the constraint,
$\mathbf h_i'$ is proportional to $\mathbf h_i$, hence zero
by the fixed nonzero $i$th entry of $\mathbf h_i$.

This proves~\eqref{eq:rowmark} separately for each row.
For the fixed-$z$ argument after~\eqref{eq:kacrice}, eliminate
$Y_{ii}$ in $Y=X-zI$ by $f_i(z)=0$ with coefficient one.
The resulting density in the remaining entries is
$v_i p_X(Y+zI)/m$, and $v_i$ and the eigenlines depend only on $Y$.

\emph{Radial identity.}
Averaging over the phase of a circular variable $\xi$ with bounded
density gives
\begin{equation}\label{eq:radialidentity}
 1+z\E(\xi-z)^{-1}=\E\frac{\xi}{\xi-z}=\PP(|\xi|>|z|)
\end{equation}
by the circle integral of $(w-z)^{-1}$. Apply this to
$m+z\E\tr G$ first conditionally with $\xi=a\mathbf h_i$ in each
diagonal entry, then spectrally using the rotation-invariant
mean eigenvalue law with bounded density from the scalar shift.
This gives $\sum_i\E e^{-q/v_i}=\E\#\{j:|\lambda_j|>|z|\}$,
proving~\eqref{eq:radialmark}.
\end{proof}

\subsection{Green function decay}\label{subsec:sourceschur}
\begin{proposition}[Spatial decay of the Green function]\label{prop:green}
For $J \subset \{1,\ldots,\ell\}$, let $G^{[J]}(z) = (X_{JJ} - zI)^{-1}$.
There exists $W_0(\delta)$ such that for all $W \ge W_0(\delta)$ and
deterministic $z \in K_\delta$,
\begin{align}
  \E\|G_{ij}(z)\|^{3/2} &\le C W^A e^{-c d_\ell(i,j)/W}, \label{eq:green}\\
  \E\|G_{ij}^{\rm op}(z)\|^{3/2} &\le C W^A e^{-c |i-j|/W}. \label{eq:openall}
\end{align}
For all $W \ge 1$, the same bounds hold at a common smaller exponent
$s = s(\delta) \in (0,1]$ (also for single-site minors), and for scalar sites
$a, x$,
\begin{equation}\label{eq:localschur}
  \E\frac{|G(x,a)|^s + |G(a,x)|^s}{|G(a,a)|^s}
  \le C W^A e^{-c d_m(a,x)/W^2}.
\end{equation}
\end{proposition}

\begin{proof}
Let $F_p(n)=\E\|G^{\rm op}_{1n}\|^p$ on an ordinary path of $n$
blocks, $F_p(0)=1$. Throughout, $B=CW^A$ can absorb a fixed
number of Gaussian bond norms in $L^{3/2}$.

\emph{Reduction to independent gaps.}
Every diagonal inverse block, conditional on all entries outside
the corresponding diagonal block, is $(Y+M)^{-1}$ by Schur
complement, with $Y$ an independent Gaussian block of size $W$
or $W-1$. Column $a$ is $\widehat R/f_a$ as in~\eqref{eq:videf},
with $3Wv_a=\|\widehat R\|^2$. Thus~\eqref{eq:scalargaussian}
bounds each column in $L^{3/2}$ by $C\sqrt W$, hence the block
by $B$, uniformly in the shift $M$. This covers $i=j$.

Keep $i,j$ and any further cuts, including a partly deleted block.
Eliminating the intervening gaps gives a Schur complement $S$ on
the kept blocks. Each directed edge $a\to b$ contributes a bond
$X_{ab}$ or, across a gap $g=(g_1,\ldots,g_r)$, the product
$-X_{a,g_1}G^{[g]}_{1r}X_{g_r,b}$ to $S_{ab}$. Count parallel
arcs separately. Iterating
\[
 (S^{-1})_{ab}=-(S^{-1})_{aa}\sum_{c\ne a}S_{ac}
                ((S^{(a)})^{-1})_{cb}
\]
with block $a$ removed in $S^{(a)}$ gives at most two simple paths,
with a diagonal inverse factor at each visited vertex.
Integrate the kept diagonal blocks in path order. At each step
the current block occurs only in its diagonal inverse factor,
since subsequent factors omit that vertex. The remaining edge
products are independent along the path. Thus for $0<p\le3/2$,
enlarging $B$ once and writing $r_e$ for the gap lengths,
\begin{equation}\label{eq:seam}
 \E\|G_{ij}\|^p\le2B^p\sum_{\gamma:i\to j}\prod_{e\in\gamma}B^p F_p(r_e).
\end{equation}
For $W=1$ a deleted site simply breaks the graph, with zero
entries between components.

\emph{Large widths.}
For $a\in B_n$, write $G(B_1,a)=\widehat R_{B_1}/f_a$ and
let $t_i$ be the kernel masses after deleting row $a$.
Since $3Wv_a\ge\|\widehat R_{B_n}\|^2$, the conditional $3/2$
moment is at most $C(3Wt_1/t_n)^{3/4}$. Sum over columns and
apply~\eqref{u:tilts} with $r=n,j=1,p=3/4$ to get
\begin{equation}\label{eq:endcompare}
 F_{3/2}(n)\le CW^A\max_{a\in B_n}\E(t_1/t_n)^{3/4}\le CW^Ae^{-cn/W}
 \qquad(2\le n\le W^2).
\end{equation}
Choose $k=\lceil C_\delta W\log(2W)\rceil\le W^2$ so that
$B^{3/2}F_{3/2}(k)\le e^{-ck/(2W)}$. Space cuts $k+1$ apart
on each arc, restarting at a partly deleted block. On an arc
of length $D$ at least $D/(k+1)-2$ gaps are full. The at most
two shorter gaps and the rounding loss cost only powers of $W$.
This proves~\eqref{eq:green} and~\eqref{eq:openall} by~\eqref{eq:seam}.

\emph{Bounded widths.}
For each remaining $W$ the same argument only needs some $n$ and
$p\in(0,1]$ with
\begin{equation}\label{eq:smallp}
 \sup_{z\in K_\delta} B^p F_p(n)<1 .
\end{equation}
Condition on the larger norm $b_j$ of the two bonds across each
cut $j$ of an ordinary path. This preserves transpose symmetry,
block-unitary invariance and the independent Gaussian diagonal
entries. Positive logarithmic parts are integrable at fixed size
by~\eqref{eq:seam} with all blocks kept, so expectations of logs
may include $-\infty$. For sites $a,x$ in different blocks, scalar
Schur deletion and transpose symmetry give
\begin{equation}\label{eq:scalardelete}
 2\E_b\log|G(a,x)|
 =\E_b\log|G(a,a)(G(x,x)-G^{(a)}(x,x))|\le C_W .
\end{equation}
Indeed each diagonal entry has bounded expected positive log
by averaging its diagonal Gaussian last in the Schur denominator.
For independent Haar unit vectors $u,v$,
$\E\log|u^*Mv|\ge\log\|M\|+2\E\log|u_1|$ by averaging over $v$
and projecting $u$ onto a leading left singular vector.
Thus invariance gives $\E_b\log\|G_{ij}\|\le C'_W$ for $i\ne j$,
also on subpaths.

Choose $2\le j\le n-2$ minimizing $b_j$. Since
$G_{1n}=-G^{[1,j]}_{1j}X_{j,j+1}G_{j+1,n}$, we get
\[
 \sup_{z\in K_\delta}\E\log(B\|G_{1n}\|)
 \le\log B+2C'_W+\E\log\min_{2\le j\le n-2}b_j\longrightarrow-\infty
\]
by independence and support down to zero. Fix $n$ making this
negative. For $Y=B\|G_{1n}\|$, $\E[(Y^p-1)/p]\downarrow\E\log Y$
as $p\downarrow0$ by monotone convergence from the integrable
upper bound $Y$. For each $0<p\le1$ this expectation is continuous
in $z$ by almost sure continuity at fixed $z$ and the uniform
$3/2$ moment from~\eqref{eq:seam}. The nested open sets where
it is negative therefore cover $K_\delta$, proving~\eqref{eq:smallp}
by compactness. Take the smallest exponent over the finitely
many widths and use Jensen to obtain a common $s\le1$.

Finally for $x\ne a$, \eqref{eq:schurratios} gives
$G(x,a)/G(a,a)=-\sum_yG^{(a)}(x,y)X_{y,a}$. The column is independent
of the minor and has at most $3W$ terms at block distance at least
$d_m(a,x)/W-2$ from $x$. Subadditivity at exponent $s$, the minor
estimate and transposition give~\eqref{eq:localschur}. At $x=a$
both ratios equal one.
\end{proof}

\begin{corollary}[Least singular value]\label{cor:lsv}
For $W \ge W_0(\delta)$, $z \in K_\delta$, and $t \ge 0$,
\begin{equation}\label{eq:lsv}
  \PP\bigl\{s_{\min}(X - zI) \le t\bigr\} \le C\ell W^A \min(\ell, 1 + W)\, t^{3/2}.
\end{equation}
\end{corollary}

\begin{proof}
Since $\|G\|^{3/2}\le\sum_{i,j}\|G_{ij}\|^{3/2}$, \eqref{eq:green} gives
$\E\|G\|^{3/2}\le CW^A\ell\min(\ell,1+W)$, and
$s_{\min}(X-zI)=\|G\|^{-1}$. Apply Markov's inequality.
\end{proof}

\subsection{Locality under a row constraint}\label{subsec:pin}
For an eigenpair with unit vectors $R,L$ write $t_k=\|R_{B_k}\|^2$,
$u_k=\|L_{B_k}\|^2$ and $t(J_k)=\sum_{j\in J_k}t_j$. Since
$s_{ij}=1/(3W)$ on the support,
$\omega_i=|L(i)|^2t(J_{k(i)})/(3W|L^*R|^2)$ for $i\in B_{k(i)}$, and
summing over $i$,
\begin{equation}\label{eq:totalmark}
  \Gamma = \frac{\sum_k u_k t(J_k)}{3W|L^*R|^2}, \qquad
  \mathcal{O} = \frac{W|L^*R|^2}{\sum_k t_k u_k} \in (0, m].
\end{equation}
The product
\begin{equation}\label{eq:GammaO}
 \Gamma\mathcal O=\sum_k\frac{u_kt_k}{\sum_ju_jt_j}\cdot\frac{t(J_k)}{3t_k}\ge\frac13
\end{equation}
is a weighted average of the numbers $t(J_k)/(3t_k)\ge1/3$. Under the
conditional law in~\eqref{eq:rowmark}, under which $z$ is an eigenvalue,
let $\Gamma$ be the total weight of the eigenpair at $z$ and put
$Z_{i,p}=e^{-q/v_i(z)}\Gamma^{-p}$ for $p=1,2$. Then~\eqref{eq:rowmark}
with $H=\Gamma^{-p}$ reads
\begin{equation}\label{eq:pinnedmass}
  \frac{1}{\pi m}\sum_i \E Z_{i,p} = \int \Gamma^{-p}\,d\sigma_z,
\end{equation}
which equals $\nu(z)$ for $p = 1$.

\begin{lemma}[Locality]\label{lem:pinlocal}
Couple two boxes on a common arc using identical entries on the arc and
the same standard Gaussian vector $a_0$ for the conditioned row $i$,
where $i$ is at least $h$ sites from each cut. Uniformly for
$z\in K_\delta$ and $p=1,2$,
\begin{equation}\label{eq:pinlocal}
 \E|Z_{i,p}-Z'_{i,p}|\le CW^A e^{-ch/W^2}.
\end{equation}
\end{lemma}
\begin{proof}
Compare with the restriction to the common arc $J$, padded by
zeros and denoted by primes. Write $B=CW^A$, allowing the constants
to change. By Proposition~\ref{prop:green} the inverse and single-site
minor inverse have row and column $\ell^1$ norms bounded by $B$ in
$L^s$, by summing the entrywise $s$-moments. Under the constraint,
\begin{equation*}
 \E(|\widehat R(x)|^s+|\widehat L(x)|^s)
 \le B e^{-cd_m(i,x)/W^2}.
\end{equation*}
Indeed use~\eqref{eq:kernelvectors} and bound the conditioned row
$a=a_0+(z-a_0\mathbf h_i)\mathbf h_i^*/v_i$ by
$\|a_0\|+\sqrt{3W}|z|$ before averaging the minor. Both this
majorant and $c_i$ are independent of the minor.

Assume $h>6W$. Both vector differences are bounded in $\ell^1$
by $Be^{-ch/W^2}$ in some fixed fractional moment. Outside $J$
sum the preceding tails. Inside, subtracting the kernel equations gives
\[
 (\widehat R-\widehat R')_{J\setminus\{i\}}
 =-G'^{(i)}X_{J\setminus\{i\},J^c}\widehat R_{J^c}.
\]
Only $O(W^2)$ cut entries occur, so use the column bound and
H\"older. The same identity for the left line uses row sums
and has the extra term $-(r_i-r_i')G'^{(i)}$ on the common sites.
This has the same bound since the displayed conditioning map is
$B(1+\|a_0\|)$-Lipschitz in $\mathbf h_i$ for
$\|\mathbf h_i\|\ge(3W)^{-1/2}$.
The cut identity also applies to unconditioned inverse columns,
using the full restricted inverse.

Let $D$ be the Hilbert--Schmidt norm of $\widehat R\widehat L^*$
on the support of $X^*$. Then $D\ge1$ by entry $(i,i)$ and
\[
 \Gamma^{-1}=3W|T|^2,\qquad
 T=\widehat L^*\widehat R/D,\qquad
 |T|\le\sum_x\min(1,|\widehat R(x)\widehat L(x)|).
\]
The last sum has every fixed moment bounded by $B$, by the
entrywise decay and Cauchy--Schwarz. The vector comparison gives
the same exponential error for $T-T'$ in a fractional moment
by the product rule for differences and $|D^{-1}-D'^{-1}|\le
|D-D'|$. Interpolation gives it in every fixed moment. Likewise
for $e^{-q/v_i}$ by boundedness and $v_i\ge1/(3W)$. Multiplication
proves~\eqref{eq:pinlocal}, with $h\le6W$ covered by the moment
bounds alone.
\end{proof}

\begin{proposition}[Eigenvector correlations]\label{prop:corr}
Let $s \in (0,1]$ be as in Proposition~\ref{prop:green}, $\Omega \subset K_\delta$
a Borel set, $x, y$ sites on a ring of $m$ sites, and
$\phi_j, \psi_j \in \{R_j, L_j\}$ unit eigenvectors. Then
\begin{align}
  \E\sum_{\lambda_j \in \Omega} |\phi_j(x)\psi_j(y)| &\le CW^A |\Omega|\, e^{-cd_m(x,y)/W^2}, \label{eq:corr}\\
  \E\sum_{\lambda_j \in \Omega} |P_j(x,y)|^{s/3} &\le CW^A |\Omega|\, e^{-cd_m(x,y)/W^2}. \label{eq:project}
\end{align}
\end{proposition}

\begin{proof}
Put $p=s/3$. By~\eqref{eq:rowmark} with $H/\Gamma$ in place of $H$, it
suffices to bound $\E[Z_{i,1}H]$ under the conditional law for each
distinguished row $i$, to sum over $i$ and to integrate over
$z\in\Omega$. For~\eqref{eq:corr} let $u,v$ be the two unit vectors and
$\widehat u=u/u(i)$, $\widehat v=v/v(i)$. Since $|u(x)|\le1$ and
$|u(i)|\le1$, we have $|u(x)|\le\min(1,|\widehat u(x)|)\le|\widehat u(x)|^p$,
and likewise for $v$. The proof of Lemma~\ref{lem:pinlocal} shows that
$\E Z_{i,1}^3\le CW^A$ and that $\widehat u(x)$, $\widehat v(y)$ have
decaying moments of order $s$. H\"older's inequality with exponents
$(3,3,3)$ gives the bound $CW^Ae^{-c(d_m(x,i)+d_m(i,y))/W^2}$ per row.
For~\eqref{eq:project}, $P(x,y)=\widehat R(x)\overline{\widehat L(y)}
/(\widehat L^*\widehat R)$ and
$\Gamma\ge(3W|\widehat L^*\widehat R|^2)^{-1}$, so
$\Gamma^{-1}|P(x,y)|^p\le(3W)^{p/2}\Gamma^{-(1-p/2)}
|\widehat R(x)\widehat L(y)|^p$, which is treated in the same way. The
sum over $i$ converges by the triangle inequality for $d_m$.
\end{proof}

\begin{corollary}[Simultaneous envelopes]\label{cor:envelope}
For every $D > 0$ there is $C_D > 0$ such that with probability
$1 - O_D(m^{-D})$, every normalized bulk left and right eigenvector $v$ on a
ring of $m$ sites satisfies
\[
  |v(y)| \le m^{C_D} e^{-c d_m(x_v, y)/W^2} \qquad (y \in \{1,\ldots,m\}),
\]
where $x_v$ is any site in a block maximizing $\|v_{B_k}\|_2$ (and $R_j, L_j$
may share $x_v$ from a maximizing block of $R_j$). On a ring of size
$m \le N$, the same holds with failure probability $O_D(N^{-D})$ and
prefactor $N^{C_D}$.
\end{corollary}

\begin{proof}
Take $M=m$ for the first assertion and $M=N$ for the second. Sum
\eqref{eq:corr} with $\Omega=K_\delta$ and weight $e^{c'd_m(x,y)/W^2}$,
$c'<c$, over all $x,y$ and all four choices of $(\phi,\psi)$; the
expectation is $O(m^2W^A)$. By Markov's inequality, outside an event of
probability $O(M^{-D})$ every term is at most $CM^Dm^2W^A$. Some
coordinate $x$ in the maximizing block has $|v(x)|\ge m^{-1/2}$; divide
by it. Moving $x$ within its block costs at most $e^{c'/W}$.
\end{proof}

\begin{theorem}[Localization on the ordinary path]\label{thm:openloc}
For $X^{\rm op}$, Theorem~\ref{mass} holds with an ordinary subinterval, and
\eqref{eq:green}, \eqref{eq:lsv}, \eqref{eq:corr}--\eqref{eq:project}, and
Corollary~\ref{cor:envelope} hold with path distances in place of cyclic
distances.
\end{theorem}

\begin{proof}
Lemma~\ref{lem:jac}, Lemma~\ref{lem:area}, \eqref{eq:openall}
and~\eqref{eq:localschur} hold on the ordinary path, and the proofs in
Sections~\ref{subsec:masslocal}
and~\ref{subsec:sourceschur}--\ref{subsec:pin} use nothing else.
\end{proof}

\section{Energy scores and transmission}\label{sec:gibbsproofs}

This section works with the increments $y_i=\log(\mu_{i+1}/\mu_i)$ of the
log masses along the bonds; on a ring they satisfy $\sum_iy_i=0$. The
energy is taken in the slightly more general form
\[
 V=\sum_i\bigl[\log D_i+3q_i/D_i\bigr],
\]
which differs from~\eqref{eq:energy} by a constant when all $q_i=q$. We
allow $q_i\in[0,q]$ at a block with a deleted row and at a physical end,
and call such a block, and a physical end, \emph{exceptional}; all other
blocks have $q_i=q$. This generality is needed for the kernel laws of
Appendix~\ref{app:kernel}.

\emph{The scores.} Put $\phi_i=1-3q_i/D_i$, so that
$\partial V/\partial D_i=\phi_i/D_i$. Since
$\partial\log D_i/\partial x_k=p_{ik}-\ind{i=k}$ and
$\sum_jp_{kj}=1$,
\[
 \frac{\partial V}{\partial x_k}=\sum_{i\sim k}g_{ik},\qquad
 g_{ij}=p_{ij}\phi_i-p_{ji}\phi_j=-g_{ji}.
\]
We call $g_e=g_{e,e+1}$ the \emph{score} of the bond $e=\{e,e+1\}$. A
variation $\delta x$ with increments $\delta y_e=\delta x_{e+1}-\delta x_e$
gives $\delta V=\sum_eg_e\,\delta y_e$. Hence $\nabla_yV=\Pi g$, where
$\Pi$ is the identity on a path and the orthogonal projection onto
$\{\sum_ey_e=0\}$ on a ring.

\begin{lemma}[Energy scores]\label{lem:edgescore}
There are $g_\delta>0$, $C_\delta$ and $\tau_\delta<1$ such that the
following holds for $z\in K_\delta$. If $\bar g=\|g\|_\infty\le g_\delta$,
then all ratios of adjacent masses lie in $[1/20,20]$ and
\[
 |y_e|\le C_\delta(\bar g+\tau_\delta^{d_e})\qquad\text{for every bond }e,
\]
where $d_e$ is the distance from $e$ to the nearest bond meeting an
exceptional block (infinite if there is none). If the graph is
sufficiently long and has boundedly many exceptional blocks, then also
$\min_i\phi_i\ge c_\delta$.
\end{lemma}
\begin{proof}
Orient a bond of largest mass ratio uphill, $\varrho=\mu_j/\mu_i$.
If $\varrho\ge20$, then $1+\varrho\le D_i\le1+2\varrho$, so
\[
 g_{ij}\ge\frac{\varrho}{1+2\varrho}
 \left(1-\frac3{1+\varrho}\right)-\frac1\varrho>\tfrac14 .
\]
Thus for $g_\delta\le1/4$ the ratios are bounded as claimed and
every available share is at least $p_*=1/1200$.

On any nonexceptional bond orient uphill again. Put
$a=\log\varrho=|y_e|$ and let $b$ be the larger neighboring
modulus. If $b\le a$, then $D_i\ge1+\varrho+\varrho^{-1}\ge D_j$,
so $\phi_i\ge\max(\delta,\phi_j)$ and
\[
 g_{ij}\ge\delta\left(\frac{\varrho}{1+2\varrho}
                 -\frac1{\varrho+2}\right)\ge\gamma_\delta a
\]
on $1\le\varrho\le20$. Clipping the two neighboring increments
to $[-a,a]$ changes the score by at most $C(b-a)_+$ by smoothness
on this compact set. Hence $\gamma_\delta a\le\bar g+C(b-a)_+$,
or
\begin{equation}\label{eq:clipping}
 a\le\max(2\bar g/\gamma_\delta,\tau_\delta b),\qquad
 \tau_\delta=(1+\gamma_\delta/(2C))^{-1}.
\end{equation}
Above the first threshold follow strictly increasing moduli.
They must reach an exceptional bond after at least $d_e$ steps,
so $a\le\tau_\delta^{d_e}\log20$ in this case.

Consequently $\phi_i\ge\delta/2$ outside fixed layers at exceptions
for small $g_\delta$, since there $D_i$ is close to three.
On a sufficiently long graph with boundedly many exceptions
each vertex is within bounded distance of this region. Iterate
$p_{ji}\phi_j\ge p_{ij}\phi_i-\bar g$ with $p_{ij}\ge p_*$
and decrease $g_\delta$ to preserve a positive lower bound.
\end{proof}

\begin{lemma}\label{lem:direct}
For every direction $w$ in increment coordinates on a path or a ring,
\begin{equation}\label{eq:rough}
 |\partial_w\log\Psi_z|\le C\sqrt W\|w\|_1.
\end{equation}
The same estimate holds for each nonzero Jacobian branch of a deleted
row in Appendix~\ref{app:kernel}.
\end{lemma}
\begin{proof}
Consider a nonzero term of~\eqref{eq:Psiformula}.
Expanding independent representatives in the incident edge
differences and $\xi$ gives an independent choice of one such
coordinate per slot. Thus one slot supplies $\xi$ at some root
$s$, and the edges form a spanning tree. After a deletion only
the tree remains, with root the deleted block $s$ and one extra
factor $S_s$.

Assign each tree edge to its endpoint farther from $s$ and the
spectral slot (or extra factor) to $s$. Each block owns one slot.
If $i$ supplies a slot owned by $j$, its mass factor is
$S_i/\mu_j=1/p_{ij}$. This accounts for every denominator in
\eqref{eq:Psiformula}. Its log derivative is bounded by
$b_i=\sum_{e\ni i}|w_e|$, since $j\in J_i$.
Each block supplies at most three slots, and by~\eqref{core:rows}
and monotonicity each differentiated form costs at most
$Cb_i\sqrt{W/n_i}$ relative to the original, with $n_i$ the
remaining row count. The same bound holds with $\xi=0$ or the
mean omitted, and empty blocks supply no forms. Now sum using
$\sum_i b_i\le2\|w\|_1$ and positivity.
\end{proof}

\emph{Concentration of the scores.} Let $\PP_\Phi$ be a probability
density proportional to $e^{-WV}\Phi$ in the increment coordinates,
where $|\partial_w\log\Phi|\le B(w)$ along the direction $w$. By the
computation at the end of the proof of Lemma~\ref{lem:jac},
$\partial_w^2V\le C\|w\|_2^2$, so for real $t$
\[
 V(y-tw/W)\le V(y)-\frac tW\langle g,w\rangle+\frac{Ct^2}{W^2}\|w\|_2^2,
 \qquad \Phi(y-tw/W)\ge\Phi(y)e^{-|t|B(w)/W}.
\]
Inserting this into $\int e^{-WV(y)}\Phi(y)\,dy
=\int e^{-WV(y-tw/W)}\Phi(y-tw/W)\,dy$ gives
$\log\E_\Phi e^{t\langle g,w\rangle}\le(|t|B(w)+Ct^2\|w\|_2^2)/W$, and
by Chebyshev's inequality with $t=\pm\sqrt{uW/C}/\|w\|_2$,
\begin{equation}\label{eq:scoretail}
 \PP_\Phi\{|\langle g,w\rangle|> B(w)/W+C\|w\|_2\sqrt{u/W}\}\le 2e^{-u}.
\end{equation}
On a path, coordinate directions $w$ bound $\|g\|_\infty$ directly. On a
ring they bound $\|\Pi g\|_\infty$, and
\[
 \sum_e\frac{g_e}{\mu_e\mu_{e+1}}
 =\sum_e\Bigl[\frac{\phi_e}{\mu_eS_e}-\frac{\phi_{e+1}}{\mu_{e+1}S_{e+1}}\Bigr]=0 ,
\]
so $g$ takes both signs. Since $\Pi g$ is $g$ minus its mean, this gives
$\|g\|_\infty\le\max g-\min g\le2\|\Pi g\|_\infty$.

\subsection{Ratios along a path}\label{app:trans}\label{u:aux}
Consider an ordinary path of $2\le n\le W^2$ blocks from which one row,
in block $r$, has been deleted, and let $t_i$ be the block masses of the
kernel line of the remaining rows. For a block $j$ put
$\mathcal S=\log(t_r/t_j)$ and $d=|r-j|$. For $W\ge W_0(\delta)$ and
$z\in K_\delta$,
\begin{equation}\label{u:tilts}
 \E e^{-p\mathcal S}\le C e^{-cd/W}\quad(p=1/2),\qquad
 \E e^{\mathcal S/2}\le C e^{Cd/W}.
\end{equation}
For $r=n$, $j=1$ the first estimate also holds at $p=3/4$. Thus the mass
at the deleted row dominates the mass at distance $d$ by a factor
$e^{cd/W}$, in the sense of these moments.
\begin{proof}
Condition in~\eqref{eq:openlaw} on the branch and omitted share.
Write $f=e^{-WV}\Phi$ for the unnormalized density.
The argument allows the deletion coefficient $(1-u)q_r$ to be
restored to $q_r$ by the weight $e^{-Wtu}$, $t=3q_r/D_r$,
and either end shift to be zero as in~\eqref{u:auxest}.
Reflect so $j<r$, the case $j=r$ being trivial, and put
$w=\one_{[j,r)}$, $\partial=\partial_w$.

We complete the square by translation. For $|p|\le1$ both $f$
and $e^{-p\mathcal S}f$ are integrable since
$\sum_i\log D_i\ge\|y\|_1/2$ and~\eqref{eq:rough} bounds
$|\log(\Phi(y)/\Phi(0))|$ by $C\sqrt W\|y\|_1$.
Under either normalized law,~\eqref{eq:scoretail} in coordinate
directions (the tilt costs at most one in the score bound) and
Lemma~\ref{lem:edgescore} give, except with probability $O(W^{-12})$,
\begin{equation}\label{eq:seedcube}
 |y_e|\le C_\delta(\eta_W+\tau_\delta^{d_e}),\qquad
 \eta_W=\sqrt{\log(2W)/W},
\end{equation}
where $d_e$ is distance to bonds meeting an end or $r$.
Here we used $n\le W^2$.

On this box with doubled constant,~\eqref{eq:drift} gives
$\partial\log\Phi=d/2+O(1+d\eta_W)$, and
$\partial V=\alpha_q\mathcal S+O(1+d\eta_W^3)$,
$\alpha_q=2(1-q)/3$. Indeed for $j<i<r$ the local energy
$g(a,b)=\log D+3q/D$ with $D=1+e^{-a}+e^b$,
$(a,b)=(y_{i-1},y_i)$, satisfies $g(a,b)=g(-b,-a)$ and
$g(a,a)=g(0,0)+\alpha_q a^2/2+O(a^4)$. Thus its derivative
along $(1,1)$ is $\alpha_q(a+b)/2+c_q(b^2-a^2)+O((|a|+|b|)^3)$.
The quadratic telescopes and the two endpoints cost $O(1)$.

Set $h=p/(W\alpha_q)$. Integrate these two derivatives along
$y-sw$ from $s=0$ to $h$, using $\mathcal S(y-sw)=\mathcal S(y)-sd$. This gives
\[
 \log\frac{e^{-p\mathcal S(y-hw)}f(y-hw)}{f(y)}
 =-\frac{p(1-p)d}{2W\alpha_q}+O\bigl(|p|(1+d\eta_W^3)\bigr).
\]
Integrate the ratio against $f$ over the box with constant
$3C_\delta/2$. Both it and its translate contain the original box,
so the log ratio of the two full integrals has only an additional
$O(W^{-12})$ error. Since $W\eta_W^3=o(1)$, take
$p=1/2,3/4,-1/2$ and mix the conditional bounds.
\end{proof}

\emph{Columns of the inverse.} Let $R$ be a unit kernel vector of the
remaining rows and $a$ the deleted row, in block $r$. The corresponding
column of the inverse is $R/(aR)$, and given the other rows $aR$ is a
complex Gaussian of variance $\sum_{k\in J_r}t_k/(3W)$. So the
conditional mean of $1/|aR|$ is at most
$C\sqrt{W/\sum_{k\in J_r}t_k}$ by~\eqref{eq:scalargaussian}, and the
restriction of the column to a block $j$ has conditional mean norm at
most $C\sqrt{W}\,(t_j/t_r)^{1/2}$. With~\eqref{u:tilts} this gives
\eqref{u:auxest} and the analogous column estimate on the ordinary path
used below.

\part{Poisson statistics in the localized regime}\label{part:poisson}
\emph{Guide to Part~\ref{part:poisson}.}
Section~\ref{sec:stats} shows that the mean density on rings has a
positive continuous limit. Section~\ref{sec:bulkpoisson} states the
two inputs on a single path, a second moment bound for overlaps and
the absence of multiple eigenvalues in small disks, and proves a
comparison of resolvent columns of a ring and of a subpath with an
error that carries no power of $W$. Section~\ref{u:multi} marks each
eigenvalue by a row, proves the statement on multiple eigenvalues,
and then compares the ring with a union of independent paths: an
eigenvalue of a path that is not matched by an eigenvalue of the ring
would produce a pole of the difference of resolvents, which is too
large. Section~\ref{app:bulk} proves the overlap bound by showing
that the phases of the block overlaps are nearly independent along
the path.

\section{Mean density}\label{sec:stats}
\begin{lemma}[Local variation]\label{lem:variation}
For a box of $m$ sites and $|u|\le1/(2\sqrt m)$,
\[
 |\nu(z+u)-\nu(z)|\le C\sqrt m\,|u|\operatorname{Avg}_{B(z,1/\sqrt m)}\nu ,
 \qquad \nu(z)\le C\operatorname{Avg}_{B(z,1/\sqrt m)}\nu ,
\]
where $\operatorname{Avg}_D\nu=|D|^{-1}\int_D\nu$.
\end{lemma}
\begin{proof}
Condition on the right line $v$ in~\eqref{eq:kacrice}.
Regression at $z+u$ writes the matrix as centered noise plus
$(z+u)P$, with $P_{i,J_k}=v(i)v_{J_k}^*/S_k$ for $i\in B_k$.
The constraint contributes $e^{-c_P|z+u|^2}$ with
$c_P=3W\sum_k\mu_k/S_k\le3m$. Absorb
$e^{-c_P\bar z u}$ into the holomorphic Jacobian. For a fixed
positive measure on lines and noise we get
\begin{equation}\label{eq:variationrep}
 \nu(z+u)=\int e^{-c_P|u|^2}|\mathcal E(u)|^2\,d\mu ,
 \qquad \mathcal E\ \text{entire}.
\end{equation}
On $|u|\le r=m^{-1/2}$ the weight is at least $e^{-3}$.
Orthogonality of the Taylor terms on $B(u,r/2)$ for $|u|\le r/2$
thus bounds $\|\mathcal E(u)\|_2^2+r^2\|\mathcal E'(u)\|_2^2$
by $C\operatorname{Avg}_{B(z,r)}\nu$. The claims follow by
Cauchy--Schwarz on differentiating the integral, since $c_P r\le3/r$.
\end{proof}

\begin{lemma}[Mean density]\label{lem:density}
On rings, for each $W\ge1$ the limit $\nu_W=\lim_{m\to\infty}\nu_{W,m}$
exists uniformly on $K_\delta$ and is continuous and positive there,
with $|\nu_{W,m}-\nu_W|\le CW^A e^{-cm/W^2}$.
\end{lemma}
\begin{proof}
\emph{Existence and continuity.} By the rotation symmetry of the ring
and~\eqref{eq:pinnedmass} with $p=1$, $\pi\nu_{W,m}(z)=\E Z_{i,1}$ for
every site $i$. Couple two rings of $M\ge m$ sites on a common arc of
$m/2$ sites with $i$ at its midpoint. By~\eqref{eq:pinlocal},
$|\nu_{W,M}-\nu_{W,m}|\le CW^Ae^{-cm/W^2}$ uniformly on $K_\delta$. So
the limit exists with the stated rate. Each $\nu_{W,m}$ is locally integrable, hence continuous by
Lemma~\ref{lem:variation}, and the uniform limit is continuous.

\emph{Replacing the spectral column.}
On the right-line fiber of~\eqref{eq:kacrice} write $v$ for
the representative with block masses $\mu_k$. The cofactors of
the spectral column form a multiple of $L^*$ since the other
columns span the range of $X-zI$. The zero is simple almost surely
on this fiber. Indeed after block rotations take $X-zI$ on the
first coordinates to be the path Laplacian conjugated by
$\diag(\sqrt{\mu_k})$, with identity elsewhere. Thus the exceptional
set is proper algebraic.

Inserting $b$ in place of $-\sqrt{3W}v$ multiplies the squared
Jacobian by $|L^*b|^2/(3W|L^*v|^2)$.
For independent centered entries of variance $S_k$ in block $k$
and zero elsewhere, the averaged multiplier is
$\Omega_k=\sum_{i\in B_k}\omega_i$ by~\eqref{eq:totalmark}.
With variances $3\mu_k$ in every block it is
$\mathcal O^{-1}=\sum_k3p_{kk}\Omega_k$.

The latter integral is at most four times the original one.
Indeed subtract $\tfrac34 p_{kk}|\xi|^2$ from each grouped
form~\eqref{eq:groupedrow}. The discriminant stays nonnegative
by~\eqref{eq:spectralrowbound} and decreases by exactly one
quarter of the replacement integral. Only one slot can supply
$|\xi|^2$, and once supplied all other slots restrict to $\xi=0$.
This proves
\begin{equation}\label{eq:meaninverseoverlap}
 \E\bigl[\mathcal O^{-1}\bigm|[v]\bigr]\le4\qquad\text{under }\mathsf Q_z^{\rm RL}.
\end{equation}
At $z=0$ one can subtract $3p_{kk}|\xi|^2$ instead, leaving no
spectral column since $n_k=W$. Thus the conditional mean is one.

\emph{Positivity.} By~\eqref{eq:totalmark},
$\mathcal O^{-1}=3\sum_ip_{k(i)k(i)}\omega_i$, and
$p_{k(i)k(i)}=t_k/t(J_k)\ge|R(i)|^2/t(J_k)=(3Wv_i)^{-1}$. By
\eqref{eq:meaninverseoverlap} and the row-$i$ summand
of~\eqref{eq:rowmark} with $H=(Wv_i)^{-1}$, which depends only on
${\rm ext}$,
\[
 4\nu_{W,m}(z)\ge\nu_{W,m}(z)\int\mathcal O^{-1}d\mathsf Q_z^{\rm RL}
 \ge\frac1{\pi m}\sum_i\E_{\rm ext}\frac{e^{-q/v_i}}{Wv_i}
 \ge\frac{e^{-3W}}{\pi W}\,\E_{\rm ext}v_i^{-1},
\]
using $v_i\ge1/(3W)$ and $q\le1$. Finally
$v_i=\sum_js_{ij}|\widehat R(j)|^2$ has a moment of order $s/2$ bounded
by $C_W$ by~\eqref{eq:localschur}, so $\E v_i^{-1}\ge c_W>0$ by Jensen's
inequality, uniformly in $m$ and $z\in K_\delta$. This gives
$\nu_W\ge c_W$. For growing $W$ a bound uniform in $W$ is given by
Proposition~\ref{prop:growing-density}.
\end{proof}

\section{Poisson statistics throughout the bulk}\label{sec:bulkpoisson}

The proof of Theorem~\ref{thm:bulkppp} cuts the ring into independent
ordinary paths and compares the two eigenvalue processes. This section
states the two inputs on a single path
(Section~\ref{subsec:overlap}) and proves a comparison of resolvent
columns whose error carries no power of $W$ (\eqref{u:local} below). The
comparison of the processes is in Section~\ref{u:end}. Throughout we
write $\mathsf h=N/W^2$.

\subsection{Overlaps and multiple hits on the ordinary path}\label{subsec:overlap}
Write $\mathsf{Q}_z^{\rm op}$ and $\nu_{W,m}^{\rm op}$ for the joint
intensity and per-site density on an ordinary path of $m = W\ell$ sites,
and $\Gamma$ and $\sigma_z$ for the total weight and the $\Gamma$-weighted
intensity of Lemma~\ref{lem:area} on this path.

\begin{proposition}[Second moment of $\Gamma^{-1}$ on the ordinary path]\label{prop:overlap}
There exist $C_\delta, R_\delta$ such that for every $W \ge 1$ and
$m \ge R_\delta W$, uniformly for $z \in K_{\delta/2}$,
\begin{equation}\label{eq:overlapmoments}
  \int \Gamma^{-2}\,d\sigma_z \le C_\delta, \qquad
  \nu_{W,m}^{\rm op}(z) \le C_\delta.
\end{equation}
The density bound also holds on rings of at least $C_\delta W^2\log(2W)$ sites.
\end{proposition}

\begin{lemma}[Multiple hits on an ordinary path]\label{lem:unmark}
Let $K_U$ be the number of eigenvalues of an ordinary path of $m=nW$
sites in a disk $U\subset K_\delta$ of radius $r$. Uniformly over these
disks,
\begin{equation}\label{u:A}
 \E[K_U\one_{\{K_U\ge2\}}]=o(m|U|)
\end{equation}
in either of the following ranges:
\[
 \begin{array}{ll}
 {\rm (i)}&W\to\infty,\quad W\le n\le W^2,\quad r\sqrt m\to0,\\
 {\rm (ii)}&n\to\infty,\quad rm(\log m)^A\to0\ \text{ for every fixed }A.
 \end{array}
\]
\end{lemma}
The proofs are in Sections~\ref{prf:prop:overlap}
and~\ref{prf:lem:unmark}, respectively. Since
$\nu=\int\Gamma^{-1}d\sigma_z$ and $\sigma_z(1)\le1/\pi$, the second
bound of~\eqref{eq:overlapmoments} follows from the first by the
Cauchy--Schwarz inequality.

\subsection{A local comparison without powers of the bandwidth}
The remaining difficulty occurs in the regime
\begin{equation}\label{u:strip}
 W\to\infty,\qquad \mathsf h\to\infty,\qquad \mathsf h\le N^{1/4}
 \quad(\text{equivalently }\mathsf h\le W^{2/3}),
\end{equation}
where the errors $CW^Ae^{-c\,\cdot}$ of Section~\ref{sec:spatial} are
too large. Let $X$ be a ring or an ordinary path of $W\le n\le W^2$
blocks, let $Q$ be a subpath, obtained by deleting the bonds at its two
ends, and let $i\in B_k$ be a site at least $3d_\circ$ blocks from both
ends of $Q$, where $d_\circ\ge CW$. For every $z\in K_\delta$ and every
fixed $K$ we claim
\begin{equation}\label{u:local}
 W^{-1/2}\E\|(G_X-G_Q)(J_k,i)\|\le Ce^{-cd_\circ/W}+O_K(W^{-K}).
\end{equation}
The proof has three steps.

\emph{Step 1: the direction of a column.} Let $R=G(\cdot,i)$, on either
graph, and put $D_e=\|R_{J_e}\|^2/\|R_{B_e}\|^2$, as
in~\eqref{eq:energy}. Since $R$ spans the kernel of the rows other than
row $i$, Section~\ref{u:scores} gives a constant $c_0>0$ with
\begin{equation}\label{u:reg}
 \PP\{\max_e3q/D_e>1-c_0\}=O_K(W^{-K}).
\end{equation}
Fix a block $e$ and a matrix $\mathsf A$ acting on $\C^{J_e}$ that is
determined by the rows outside block $e$. We show
\begin{equation}\label{eq:columndirection}
 \E\left[\left.\frac{\|\mathsf A R_{J_e}\|^2}{\|R_{J_e}\|^2}
 \one_{\{3q/D_e\le1-c_0\}}\right|\text{rows outside }B_e\right]
 \le C\|\mathsf A\|_{\HS}^2/W .
\end{equation}

\emph{(a) Reduction to a null vector.} Consider the homogeneous
equations given by the rows outside block $e$, omitting row $i$. Their
solution space has dimension $d=W+\ind{i\notin B_e}$. The restriction of
a solution to $J_e$ is injective: a solution vanishing on $J_e$
satisfies also the rows of block $e$, so it is a multiple of $R$,
whereas $R_{J_e}\ne0$ almost surely. Let $\mathsf V:\C^d\to\C^{J_e}$ be
an isometry onto the restricted solution space. Then
$R_{J_e}/\|R_{J_e}\|=\mathsf V\theta$ for a unit vector $\theta$
determined by the $d-1$ rows of block $e$ other than row $i$. After
multiplication by $\sqrt{3W}$ these rows act on $\theta$ as $Z+M$,
where $Z$ is a standard Gaussian $(d-1)\times d$ array and
$M=-\sqrt{3W}\,z\,\mathsf V_{B_e\setminus\{i\}}$ consists of the
corresponding rows of $\mathsf V$. Thus $\theta$ spans the kernel of
$Z+M$.

\emph{(b) Shrinking one coordinate.}
In a right singular basis let $s_j=|\theta_j|^2$ and
$\mathsf E=\|M\theta\|^2/W=\sum_j\lambda_j s_j\le3q/D_e$,
$0\le\lambda_j\le3q$. The line density relative to Haar is
proportional to $e^{-W\mathsf E}\sum b_j s_j$, $b_j\ge0$.
Indeed the constraint gives the exponential, while the restriction
to $\theta^\perp$ is independent of $Z\theta$. Its determinant modulus
is $|c^*\theta|$ for the cofactor vector of a fresh copy of $Z+M$.
Opposite row and column phases make $\E cc^*$ diagonal.

Fix the proportions of the other squared coordinates. By the
Haar beta law the density of $t=s_j$ is a nonnegative affine factor
times $g(t)=(1-t)^{d-2}e^{-W\mathsf E(t)}$. Now
\[
 (1-t)(\log g)'=W(\mathsf E(t)-\lambda_j)-(d-2).
\]
If $\mathsf E(t)\le1-c_0$, then $(\log g)'\le-c_0W/2$ throughout
$[(1-\epsilon)t,t]$ for small fixed $\epsilon$ and large $W$,
since $|\mathsf E'|\le3$. Shrinking $t$ by $1-\epsilon$ therefore
gains $e^{cWt}$ in $g$, losing at most a constant in the affine
factor and Jacobian. Integration gives
$\E[e^{cWs_j}\one_{\{\mathsf E\le1-c_0\}}]\le C$.
The enlarged event preserves phase invariance, so the restricted
second moment matrix is bounded by $CI/W$. Test with $\mathsf A\mathsf V$
to obtain~\eqref{eq:columndirection}.

\emph{Step 2: evaluation inside an interval.} Let $[a,b]$ be an interval
of blocks with $b-a\ge4$, and let $\mathcal H$ be the space of vectors
on these blocks that satisfy the homogeneous equations of the rows of
the blocks $a+1,\ldots,b-1$. It has dimension $2W$, and we give it the
norm
\[
 \|v\|_{\mathcal H}^2=\|v_{\{a,a+1\}}\|^2+\|v_{\{b-1,b\}}\|^2 .
\]
Let $V_1,V_2$ be the restrictions to the block pairs $\{a,a+1\}$ and
$\{b-1,b\}$. Each is bijective, because two consecutive blocks determine
a solution through the block recurrence. So $A_j=V_j^*V_j>0$ and
$A_1+A_2=I$ on $\mathcal H$. Let $\mathsf P:\mathcal H\to\C^{J_j}$ be
the restriction to three consecutive blocks $J_j$ at distance at least
$l$ from $a$ and $b$. We claim
\begin{equation}\label{eq:interiorevaluation}
 \E\|\mathsf P\|_{\HS}\le C\sqrt W e^{-cl/W}.
\end{equation}

\emph{(a) Completion.} Add at each end $W$ independent Gaussian rows of
variance $1/(3W)$ on the two end blocks, without shift. The completed
matrix on $[a,b]$ is square; let $\widetilde G$ be its inverse. For a
source $u$ in an end block, Section~\ref{u:aux} gives
\begin{equation}\label{u:auxest}
 \E\|\mathsf P\widetilde G(\cdot,u)\|\le C\sqrt W e^{-cl/W}.
\end{equation}
Given the interior rows, the end rows act on $\mathcal H$ through the
matrices $Z_jA_j^{1/2}/\sqrt{3W}$, $j=1,2$, where $Z_1,Z_2$ are
independent standard Gaussian $W\times2W$ arrays.

\emph{(b) Coupling the two ends.} For a first-end source let
$y=A_1^{1/2}\widetilde G(\cdot,u)$, $\mathsf L=A_2^{1/2}A_1^{-1/2}$.
Then $Z_1y=\sqrt{3W}e_u$ on the plane $\mathsf L^{-1}\mathcal U$,
where $\mathcal U=\ker Z_2$ is Haar. Let $\Pi$ project orthogonally onto $\mathsf L^{-1}\mathcal U$. On that plane $Z_1$ is square standard
Gaussian, so $y=\sqrt{3W}\theta/g$ for a uniform direction there and
an independent standard complex Gaussian $g$ (condition on all rows
except $u$). The second and fourth moments of a uniform direction
give $\E\|\mathsf B\theta\|\ge c\|\mathsf B\Pi\|_{\HS}/\sqrt W$.
Thus~\eqref{u:auxest} bounds $\E\|\mathsf PA_1^{-1/2}\Pi\|_{\HS}$
by $C\sqrt W e^{-cl/W}$.

For the opposite source use $\mathcal U^\perp$ in place of $\mathcal U$.
Its transformed plane $\mathsf L\mathcal U^\perp$ has projection
$I-\Pi$ since $A_1+A_2=I$ makes $\mathsf L$ Hermitian. The mean
$\bar\Pi$ conditional on the interior commutes with $A_1,A_2$ by
phase invariance in their common eigenbasis. Jensen therefore
bounds the sum of the two conditional norms from below by
$\|\mathsf P\bar\Pi\|_{\HS}+\|\mathsf P(I-\bar\Pi)\|_{\HS}
\ge\|\mathsf P\|_{\HS}$, using $A_j^{-1/2}\ge I$.
This proves~\eqref{eq:interiorevaluation}.

\emph{Step 3: propagation.} Put $\mathsf A_e=\mathsf P V_h^*$
for $(e,h)=(a,1),(b,2)$. For every $v\in\mathcal H$,
$v_{J_j}=\mathsf A_aV_1v+\mathsf A_bV_2v$ since $A_1+A_2=I$.
Pad $\mathsf A_e$ by zeros on $J_e$. It depends only on interior
rows and $\|\mathsf A_e\|_{\HS}\le\|\mathsf P\|_{\HS}$.
By conditional Cauchy--Schwarz in~\eqref{eq:columndirection},
\[
 \E\left[\frac{\|\mathsf A_eR_{J_e}\|}{\|R_{J_e}\|}
             \one_{\{3q/D_e\le1-c_0\}}\right]
 \le\frac C{\sqrt W}\E\|\mathsf P\|_{\HS}\le Ce^{-cl/W}.
\]
Markov at half the exponential rate and~\eqref{u:reg} give, for
$m_j=\|R_{J_j}\|/\sqrt W$ and source outside the interior,
\begin{equation}\label{eq:threeblock}
 m_j\le Ce^{-cl/W}(m_a+m_b)
 \quad\text{except with probability }Ce^{-cl/W}+O_K(W^{-K}).
\end{equation}
Here and below we take a union bound on the separate end terms,
so no independence of the columns or endpoints is required.

Now let $i\in B_k$ and $a=k-d_\circ$, $b=k+d_\circ$. On a ring
apply~\eqref{eq:threeblock} to the arc from $k$ to $b$ that passes
through $a$, with target $a$, and to the arc from $k$ to $a$ through
$b$, with target $b$. Adding the two bounds and absorbing the cross
terms gives $m_a+m_b\le Ce^{-cd_\circ/W}m_k$ outside the same
exceptional probability. On an ordinary path the column estimate at
the end of Section~\ref{u:aux} gives instead
$\E(m_a+m_b)\le Ce^{-cd_\circ/W}$. On both graphs
$\E m_k^{3/2}\le C$ by~\eqref{eq:scalargaussian}, because
$3Wv_i=\|\widehat R_{J_k}\|^2$.

Finally $\Delta=(G_X-G_Q)(\cdot,i)$ belongs on $[a,b]$ to
$\mathcal H$ since the interior rows agree. Apply the same end
estimates separately to the four contributions to $\Delta_{J_k}$
with $l=d_\circ-1$. Outside a set of probability
$p\le Ce^{-cd_\circ/W}+O_K(W^{-3K})$, including the preceding ring
exception, this gives
\[
 W^{-1/2}\|\Delta_{J_k}\|\le Ce^{-cd_\circ/W}
 \sum_{Y=X,Q}(m_a^Y+m_b^Y).
\]
The right side integrates there to $O(e^{-cd_\circ/W})$ by the
path first moments and the ring bound by $m_k^X$. On the exception
use $m_k^X+m_k^Q$ and H\"older to pay $Cp^{1/3}$.
This proves~\eqref{u:local} with a smaller exponent.

\section{A marked row and the Poisson limit}\label{u:multi}\label{prf:lem:unmark}

\subsection{Marked measures on a path}
On an ordinary path of $m=nW$ sites we mark each eigenvalue by a row.
Write
\[
 d\lambda=\pi\nu\,d\mathsf Q_z^{\rm RL},\qquad
 d\M_i=\omega_i\,d\lambda,\qquad d\U_i=d\M_i/\Gamma ,
\]
and $\M=\sum_i\M_i$, $\U=\sum_i\U_i$, regarded as measures on triples
(eigenpair, matrix, marked row $i$). Thus $\M=\pi\sigma_z$ after
forgetting the mark, $\U$ projects to $\lambda$, and under $\U$ the
mark has conditional probabilities $\omega_i/\Gamma$. Put
\[
 \Omega_k=\sum_{i\in B_k}\omega_i,\qquad \M^{[k]}=\sum_{i\in B_k}\M_i,\qquad
 B_i^{\rm der}=\omega_i^{-1/2}.
\]
By~\eqref{eq:radialmark}, the Cauchy--Schwarz inequality
with~\eqref{eq:overlapmoments}, and $\Gamma^{-1}\le A^{-1}$ on
$\{\Gamma>A\}$, for every event $E$,
\begin{equation}
 \M(1)\le1,\qquad \U(E)=\int_E\Gamma^{-1}d\M\le C\M(E)^{1/2},\qquad
 \U(\Gamma>A)\le A^{-1}.\label{u:B}
\end{equation}
In the notation~\eqref{eq:videf} put $s_i=q/v_i(z)$. The summand $i$
of~\eqref{eq:rowmark} and the identity $\omega_i|f_i'|^2=v_i$ read
\begin{equation}
 \M_i(F)=m^{-1}\E_{\ext}\big[e^{-s_i}\E_a(F\mid a\mathbf h_i(z)=z)\big],
 \qquad B_i^{\rm der}=|f_i'(z)|/\sqrt{v_i},\label{u:C}
\end{equation}
where $a$ is the standardized row $i$. In particular
$\M_i(1)\le1/m$ and $\M^{[k]}(1)\le1/n$.

\emph{The mass profile under $\M_i$.} For $i\in B_k$ let $t_j$ be the
block masses of the kernel line of ${\rm ext}$ and
$u=|\widehat R(i)|^2/t_k$ the omitted share. Then
$s_i=3Wq\,|\widehat R(i)|^2/t(J_k)=Wtu$ with $t=3q/D_k$. So under
$\M_i$ the weight $e^{-s_i}$ cancels the factor $e^{Wtu}$
of~\eqref{eq:openlaw}: the profile is that of a deleted row at block
$k$ with the coefficient $q$ at $k$ restored. The
bounds~\eqref{u:tilts} are uniform in this coefficient, so they hold
for $\M^{[k]}$ normalized. We also use $\E_{\ext}e^{c_\delta s_i}\le C$ in range~(i),
from Section~\ref{u:scores}.

\begin{lemma}\label{lem:derivativemark}
In range {\rm(i)} of Lemma~\ref{lem:unmark}, uniformly in
$z\in K_\delta$,
\begin{equation}
 \int B_i^{\rm der}\,\dd\M\le CW,\qquad
 \lim_{b\downarrow0}\limsup_{W\to\infty}\U\{B_i^{\rm der}\le bW\}=0 .\label{u:G}
\end{equation}
\end{lemma}
\begin{proof}
Since $\M^{[k]}$ projects to $\Omega_k\lambda$, Cauchy--Schwarz
and~\eqref{u:tilts} give
\[
 \int\sqrt{\Omega_j\Omega_k}\,d\lambda\le
 \left(\int\sqrt{t_j/t_k}\,d\M^{[k]}
       \int\sqrt{t_k/t_j}\,d\M^{[j]}\right)^{1/2}
 \le Cn^{-1}e^{-c|j-k|/W}.
\]
Summing gives $\|\sum_k\sqrt{\Omega_k}\|_{L^2(\lambda)}^2\le CW$.
Thus $\int B_i^{\rm der}d\M=\int\sum_i\sqrt{\omega_i}\,d\lambda
\le\sqrt W\int\sum_k\sqrt{\Omega_k}\,d\lambda\le CW$ since
$\lambda(1)\le C$ by~\eqref{eq:overlapmoments}.

For the reverse estimate fix $W$ consecutive blocks $I$ containing
$k$. On $E_k=\{t(J_k)\le41t_k\}$, Jensen for $x^{-1/4}$ gives
\[
 \left(\frac{W\Omega_k}{\Gamma}\right)^{1/4}
 \le\frac{41^{1/4}}W\sum_{j\in I}
       \left(\frac{t_ku_k}{t_ju_j}\right)^{1/4}
\]
since $\sum_{j\in I}\Omega_j\ge\sum_{j\in I}u_jt_j/(3W|L^*R|^2)$.
Each summand integrates on $E_k$ to $O(1/n)$ under $\M^{[k]}$.
Indeed use Cauchy--Schwarz and~\eqref{u:tilts} at $p=-1/2$ for
$t_k/t_j$. For $u_k/u_j$ apply the same bound to $X^t$ since
$\Omega_k\le41t_ku(J_k)/(3W|L^*R|^2)$ there. Off $E_k$ the
left side is at most $W^{1/4}$ and $\M^{[k]}(E_k^c)\le CW^{-2}/n$
by~\eqref{eq:scoretail}, \eqref{eq:rough} and
Lemma~\ref{lem:edgescore} for the restored law.

Conditionally on the profiles and $\Gamma$ under $\Omega_k\lambda$,
the direction of $L_{B_k}$ is uniform by block invariance.
The marked share $\omega_i/\Omega_k=|L(i)|^2/u_k$ is sampled
proportionally to itself, so its conditional mean is
$W\cdot2/[W(W+1)]=2/(W+1)$. Thus by Jensen and summation,
\[
 Z=W^2\omega_i/\Gamma,\qquad
 \int Z^{1/4}d\M\le C,\qquad
 \int(W/B_i^{\rm der})^{1/4}d\U
 =\int Z^{1/8}\Gamma^{-7/8}d\M\le C
\]
by Cauchy--Schwarz and~\eqref{eq:overlapmoments}. This proves~\eqref{u:G}.
\end{proof}

\subsection{Proof of Lemma~\ref{lem:unmark}}
In fact, with $\eta=r\sqrt m$ in (i) and $\eta=rm$ in (ii), we get
$O_\delta(\eta^{c_\delta}m|U|)$ for small $\eta$. In particular
$rm\to0$ suffices in (ii). Fix the mark $i$ at $z$, adjoin an
independent standard row $b$, and set
\[
 V(w)=\binom{\mathbf h_i(w)}{-w},\quad \ell_c=(c,1),\qquad
 H(w)=\frac{\ell_a V(w)}{\ell_b V(w)}
     =\frac{\det(X-wI)}{\det(X^b-wI)},
\]
where $X^b$ has standardized row $i$ replaced by $b$. The equality
follows by Schur complements. For $\rho=\epsilon/\sqrt m$,
$0<\epsilon<1$, a denominator zero in $B(z,\rho)$ costs at most
$Cm\rho^2$ under $\M$ by~\eqref{u:C} and~\eqref{eq:overlapmoments},
since $X^b$ has the original law before weighting. This costs
$O(\epsilon)$ under $\U$ by~\eqref{u:B}. Otherwise $H$ is analytic
there and $H(z)=0$.

\emph{The marked derivative.}
Write $L=W$ in (i), $L=1$ in (ii). By~\eqref{u:C},
\begin{equation}\label{eq:scoresize}
 \M\{s_i(z)>t\}\le e^{-t},\qquad
 \frac L{|H'(z)|}=\frac L{B_i^{\rm der}}\,
       \frac{|b\mathbf h_i(z)-z|}{\sqrt{v_i(z)}} .
\end{equation}
The last factor has bounded second moment under $\M$, hence bounded
first moment under $\U$ by Cauchy--Schwarz and~\eqref{eq:overlapmoments}.
The preceding proof bounds the $1/4$ moment of $L/B_i^{\rm der}$
under $\U$ in (i), and in (ii) use
$1/B_i^{\rm der}\le\sqrt\Gamma$ and~\eqref{u:B}. Thus
$\int (L/|H'(z)|)^{1/8}\,d\U\le C$.

\emph{A positive moment on the disk.}
Put $T=H'/W$ in (i) and $T=H$ in (ii). We show
$\int|T(w)|^p\,d\M\le C$ for some $0<p\le1/4$ and each deterministic
$w\in B(z,\rho)$, working in a slightly larger bulk disk.
For any exterior-measurable unit vector $v$,
$\E_a|\ell_a v|^2\le C(1+s_i(z))$ under the constraint at $z$, and
$\E_b|\ell_b v|^2=1$, $\E_b|\ell_b v|^{-1}\le C$. Indeed when the
variance is below $1/2$ the mean has modulus at least $1/\sqrt2$,
so the density near zero is still uniformly bounded (with the
deterministic case immediate). Taking $v=V/\|V\|$ proves (ii)
using $e^{-s_i(z)}$ in~\eqref{u:C}.

For (i), at $w$ subtract a multiple of $V$ from $V'$ to obtain
$U_0=\binom{u_0}{c}$ with $u_0\perp\mathbf h_i(w)$, and put $D=\|U_0\|/\|V\|$.
Under the constraint at \emph{$w$}, $\ell_a U_0=f_i'(w)$ has law
$\CN(c,\|u_0\|^2)$, hence mean modulus at least $c'\|U_0\|$.
Since $\|V\|\ge\sqrt{v_i(w)}$, averaging~\eqref{u:C} at $w$ gives
\[
 \frac1m\sum_i\E_\ext[e^{-s_i(w)}D/W]
 \le \frac CW\int B_i^{\rm der}\,d\M_w\le C
\]
by~\eqref{u:G}, where $\M_w$ denotes the measure marked at $w$.
Section~\ref{u:scores} gives $\E_\ext e^{c_\delta s_i(w)}\le C$
since $s_i(w)\le3Wu$ for the omitted share $u$. Thus H\"older applied to
$(D/W)^p=(e^{-s_i(w)}D/W)^p e^{p s_i(w)}$ bounds its exterior
average over rows for $p/(1-p)\le c_\delta$.
Return to the mark at $z$. In
$H'=(\ell_a U_0\,\ell_b V-\ell_a V\,\ell_b U_0)/(\ell_b V)^2$
factor out $D$. For the remaining unit-vector evaluations apply
Cauchy--Schwarz to numerator and inverse denominator using $4p\le1$.
The conditional $p$th moment of $T$ is at most
$C(D/W)^p(1+s_i(z))^{p/2}$. The weight $e^{-s_i(z)}$ absorbs
the last factor, proving the claim.

\emph{Excluding a second zero.}
On the pole-free event $E$, put $S=\sup_{B(z,\rho/2)}|T|$.
Subharmonicity bounds $S^p$ by four times the disk average of
$|T|^p$ on $B(z,\rho)$. Fubini and~\eqref{eq:overlapmoments}
give $\int_E S^{p/2}d\U\le C$ by Cauchy--Schwarz. A second zero
within $2r<\rho/4$ forces by Taylor and Cauchy's estimates
\[
 \frac{|H'(z)|}{L}\le CS
 \begin{cases}r/\rho&\text{in (i)},\\ r/\rho^2&\text{in (ii)}.\end{cases}
\]
Take $\epsilon=\eta^{1/4}$. Then $2r<\rho/4$ for small $\eta$ and both ratios are at most $\sqrt\eta$.
Thus either $S$ or $L/|H'(z)|$ exceeds $c\eta^{-1/4}$.
Markov's inequality and the pole bound give $\U$-mass
$O(\eta^{p/8})$. Forgetting the mark gives $\lambda$, so integration
over $U$ against $(m/\pi)d^2z$ proves the assertion, since every
point counted in~\eqref{u:A} has such a neighbor.\hfill$\square$

\subsection{One partition and a residue test}\label{u:end}
We prove Theorem~\ref{thm:bulkppp} along subsequences with $W$ fixed
and $z_N\to z$, or $W\to\infty$. In coordinates $u=\sqrt N(w-z_N)$
the target intensity $\lambda_*$ is respectively $\nu_W(z)$ or $1/\pi$.
Fix a disk $D_0$ containing the test rectangles and enlarge its radius
by one to get $D_+$. Use $K_{\delta/2}$ for estimates on this window.

\emph{The cuts.}
Put $\mathsf b=\min(\sqrt{\mathsf h},N^{1/8})$,
$d_\circ=\lceil W\sqrt{\mathsf b}\rceil$ and cut $X$ into independent
paths $Q$ of $\lfloor W\mathsf b\rfloor$ to $2\lfloor W\mathsf b\rfloor$
blocks, with direct sum $Y$. A path has $m_Q\asymp W^2\mathsf b=o(N)$
sites. Its core omits a rim of $3d_\circ$ blocks at each end,
of relative size $O(\mathsf b^{-1/2})$.

Uniformly on $D_+$ the per-site densities of $X$ and the paths
tend to $\lambda_*$. Moreover, for each core site $i\in B_k$,
\begin{equation}\label{eq:residueinput}
 \Delta_i=W^{-1/2}(G_X-G_Q)(J_k,i;w),\qquad
 \E\|\Delta_i\|=o(\mathsf s/\sqrt N),\qquad
 \mathsf s=\begin{cases}W&\text{in~\eqref{u:strip}},\\1&\text{otherwise}.\end{cases}
\end{equation}
Indeed in~\eqref{u:strip}, $\mathsf b=\sqrt{\mathsf h}$ and the
ring and paths have at most $W^{5/3}$ blocks for large $W$.
Use Proposition~\ref{u:onemean} and~\eqref{u:local}, whose error
divided by $W/\sqrt N$ is
$O(\sqrt{\mathsf h}(e^{-c\mathsf h^{1/4}}+W^{-2}))=o(1)$.
Otherwise $d_\circ/W\ge N^{1/16}$. The cut resolvent identity in
Lemma~\ref{lem:pinlocal} bounds a fractional moment of $\Delta_i$
by $CW^Ae^{-cd_\circ/W}$. Interpolate with the bounded $3/2$
moment from~\eqref{eq:scalargaussian}. For the densities apply
\eqref{eq:pinlocal} to compare core $\E Z_{i,1}$ with its ring
value $\pi\nu_{W,N}$ at the same cost. The rim contributes
$O(\mathsf b^{-1/4})$ to~\eqref{eq:pinnedmass} by Cauchy--Schwarz,
$Z_{i,1}^2\le Z_{i,2}$ and~\eqref{eq:overlapmoments}.
Now use Lemma~\ref{lem:density} and Theorem~\ref{thm:intro-density}.

\emph{Independent paths.}
In $D_+$ the expected number of points sharing a path with another
point is $\sum_Q o(m_Q/N)=o(1)$ by Lemma~\ref{lem:unmark}.
Indeed if $Q$ has at most $W^2$ blocks then $W\gtrsim\mathsf b\to\infty$
and (i) applies since $r\sqrt{m_Q}=O(\sqrt{\mathsf b/\mathsf h})$. Otherwise $W\le2N^{1/8}$ and $m_Q=O(N^{3/8})$,
so (ii) applies. Discard these points. Each remaining path count
vector on the rectangles is zero or a unit vector, with nonzero
probability $p_Q=O(m_Q/N)$. Couple it to independent Poisson counts
of the same means at expected $\ell^1$ cost $2(p_Q-1+e^{-p_Q})$.
Indeed for a positive Poisson total retain one uniformly chosen
point. Given zero, add one with probability
$(p_Q-1+e^{-p_Q})e^{p_Q}$ and the same type distribution.
Both the expected excess and the expected deficit are then
$p_Q-1+e^{-p_Q}$. The sum of costs
is $O(\max_Q p_Q\sum_Q p_Q)=o(1)$. The means converge by the density
estimate, so the counts of $Y$ converge in $W_1$ to the required
Poisson counts (couple different means by independent increments).

\emph{Matching by residues.}
Fix $c>0$. A mark is good if it lies in the core, $\Gamma\ge c$
and $B_i^{\rm der}\ge c\mathsf s$. The bad $\U$-mass tends to zero
uniformly as $N\to\infty$ and then $c\downarrow0$. Indeed the rim
costs $O(\mathsf b^{-1/4})$ by~\eqref{u:B}, $\Gamma<c$ costs
$O(c)$ by~\eqref{eq:overlapmoments}, and the derivative uses
\eqref{u:G} in~\eqref{u:strip} and $B_i^{\rm der}\ge\Gamma^{-1/2}$
with~\eqref{u:B} elsewhere. Integrating against
$(m_Q/\pi N)d^2u$ and summing bounds the expected total bad
mark probability in $D_0$.

Suppose a point $u_0\in D_0$ alone on its path in $D_+$ has no
point of $X$ within $\rho<1$. For each core site the residue of
$\Delta_i$ at $u_0$ has norm $\sqrt{N/W}\|P(J_k,i)\|
=\sqrt{3N\omega_i}$ by~\eqref{eq:kernelateigen}. It is the only
possible pole in that disk. The arc-length integral of
$\|\Delta_i\|$ on each concentric circle is at least $2\pi$
times this norm. Integrating in radius and using
$\sqrt{\omega_i} B_i^{\rm der}=1$ gives
\[
 \sum_{i\ {\rm good}}\frac{\omega_i}{\Gamma}
 \le\frac1{c^2\mathsf s}\sum_{i\ {\rm core}}\sqrt{\omega_i}
 \le\frac{C}{c^2\rho\mathsf s\sqrt N}
       \sum_{i\ {\rm core}}\int_{D_+}\|\Delta_i\|\,d^2u .
\]
Each path contributes at most once, so~\eqref{eq:residueinput}
makes the expected sum $o(1)$ for fixed $c,\rho$. Adding the bad
probabilities and letting $c\downarrow0$ bounds the expected number
of points with no neighbor in $X$ by $o(1)$.

Discard also points of $Y$ within $\rho$ of rectangle boundaries
and pairs from different paths within $2\rho$, at expected cost
$O(\rho+\rho^2)$ by bounded densities and independence. The remaining
points match injectively inside their rectangles. Thus for each
rectangle $\E(\mathcal N_Y-\mathcal N_X)_+\to0$ on letting $\rho\downarrow0$,
and the reverse follows from convergence of the two means to the
same limit. This proves the $W_1$ assertion. Approximation by step
functions, the bounded expected counts and $\nu_W(z_N)\to\lambda_*>0$
give the stated Laplace limits after rescaling.

\section{Overlaps on the ordinary path}\label{app:bulk}\label{prf:prop:overlap}

This section proves Proposition~\ref{prop:overlap}. The quantity to
bound is the normalized overlap $\mathcal O$ of~\eqref{eq:totalmark},
which is $W$ times the squared modulus of a sum of $n$ block overlaps.
The sum is small because the phases of its terms are nearly independent
along the path. Lemma~\ref{lem:multiplier} is the corresponding
estimate for weakly tilted independent phases.

\begin{lemma}\label{lem:multiplier}
Let $x_e$, $1\le e<n$, be independent random phases with densities
proportional to $e^{\Re(\xi_e x_e)}$ on the unit circle, and put
$\xi_0=0$. Let $F=\sum_{j=1}^n v_j\prod_{e<j}x_e$ with $v_j\in\C$, and
let $P$ be a polynomial of degree at most $d$ in each variable $x_e$.
Then, in $L^2$ of the product measure,
\[
 \|F^2P\|_2\le C_d\sum_j(1+|\xi_{j-1}|)^{d+2}|v_j|^2\,\|P\|_2 .
\]
\end{lemma}
\begin{proof}
Let $M_e$ multiply by $x_e$. For $j>1$ deform the prefix multiplier to
$T_j=M_1\cdots M_{j-1}S_{j-1}$, where $S_e p(x)=t p(tx)$ on
Laurent powers $-1,\ldots,d$ in $x_e$, and $S_e=0$ on their
orthogonal complement. Put $A=\sum_{j>1}v_jT_j$, $D=d+1$.
For $-2\le t\le-1$,
$\|S_e\|\le C_D(1+|\xi_e|)^{D/2}$.
Indeed the density is at least $c/\eta$ within
$\eta=(1+|\xi_e|)^{-1/2}$ of its mode by $1-\cos u\asymp u^2$
for $|u|\le\pi$. Choose $D+1$ subarcs of lengths and separations
at least $c_D\eta$. On each, $|xp(x)|\le C_D\|p\|_2$ somewhere,
so Lagrange interpolation of $xp(x)$ to $|x|\le2$ costs $C_D\eta^{-D}$.

For $1<i<j$, cancel the common prefix and put
$e=i-1$, $N=M_i\cdots M_{j-1}S_{j-1}$. Then
\[
 tT_iT_j^*P=tM_e S_e M_e^*N^*P=S_eN^*P=T_j^*T_iP
\]
since $N^*$ leaves the degrees in $x_e$ in $[0,d]$.
Thus all cross terms cancel by conjugacy in
\[
 \|AP\|_2^2-t\|A^*P\|_2^2
 =\sum_{j>1}|v_j|^2(\|T_jP\|_2^2-t\|T_j^*P\|_2^2).
\]
This controls $\|AP\|_2^2$ since $t<0$. On $P$ the deformation is
polynomial of degree at most $D$, so interpolating $v_1P+AP$
from $[-2,-1]$ to $1$ gives
\begin{equation}\label{eq:onemultiplication}
 \|FP\|_2^2\le C_D\sum_j(1+|\xi_{j-1}|)^D|v_j|^2\,\|P\|_2^2 .
\end{equation}
Apply this once more to $FP$, of separate degree at most $d+1$.
\end{proof}

\begin{proof}[Proof of Proposition~\ref{prop:overlap}]
Let $R,L$ be unit eigenvectors with block masses $t_i,u_i$, and put
\[
 w_i=\frac{L_{B_i}^*R_{B_i}}{\sqrt{t_i u_i}},\qquad
 a_i=\sqrt{\frac{t_i u_i}{\sum_j t_j u_j}},\qquad\text{so that}\qquad
 \mathcal O=W\Bigl|\sum_i a_i w_i\Bigr|^2,\quad\sum_ia_i^2=1 .
\]
By~\eqref{eq:GammaO}, $\Gamma^{-1}\le3\mathcal O$. The main step is the
conditional bound
\begin{equation}\label{eq:conditionaloverlap}
 \E_{\sigma_z}[\mathcal O^2\mid t,u]\le C_\delta
\end{equation}
for $W\ge W_0(\delta)$, on the set of profiles such that the right
masses have adjacent ratios in $[1/20,20]$ and
$3qt_i/t(J_i)\le1-c_\delta$ for all $i$. No condition on the left
masses is needed.

\emph{Step 1. The constrained matrix.}
Put $Y=X^{\rm op}-zI$ and $\mathsf B=Z_L^*YZ_R$ for orthonormal
frames $Z_L,Z_R$ of $L^\perp,R^\perp$, respectively. In the coordinates
$((R,z),L)$ the constraints $(YR,Z_R^*Y^*L)=0$ have triangular
derivative with diagonal blocks $[Z_L\mathsf B,-R]$ and
$\mathsf B^*$. The Jacobian $|L^*R|^2|\det\mathsf B|^4$ loses
its first factor against $\Gamma$ in~\eqref{eq:totalmark}.
Here Appendix~\ref{app:nonvanishing} gives full rank in the matrix
variables. The translation argument after~\eqref{eq:kacrice}
again gives the formula at each $z$, since $Y$, the constraints
and the Jacobian are unchanged when $(X,z)$ moves to $(X+hI,z+h)$.
On the constrained side $\det\mathsf B=0$ contributes nothing
and $L^*R=0$ has projective volume zero.

Rotate rows and columns separately within blocks so $L,R$ become
$l,r$ with blocks $\sqrt{u_i}e_1,\sqrt{t_i}e_1$. These isometries
preserve the support and the constraint volume, so the coarea
factor depends only on $t,u$. By choosing the transverse
frames, the identity becomes $\mathsf U$ with corners
$\left(\begin{smallmatrix}w_i&\rho_i\\\rho_i&-\bar w_i\end{smallmatrix}\right)$,
$\rho_i=\sqrt{1-|w_i|^2}$, and identity elsewhere. Under product
projective volume with uniform overall phases, the $w_i$ are independent
with densities proportional to $(1-|w_i|^2)^{W-2}$ on the disk,
by the first coordinate law on the complex sphere. Thus on the
supported subspace $Yr=0,l^*Y=0$ the joint weight is
\[
 |\det\mathsf B(Y)|^4 e^{-3W\|Y+z\mathsf U\|_{\HS}^2}
 \,dY\prod_i(1-|w_i|^2)^{W-2}\,d^2w_i ,
\]
with $\mathsf B$ now compressing from $r^\perp$ to $l^\perp$.

\emph{Step 2. Edge coordinates.}
Scale the first-coordinate array $Y_{i1,j1}$ by $\sqrt{u_it_j}$.
The resulting tridiagonal matrix has zero row and column sums,
so the two entries across each cut agree by summing over the prefix.
Undoing the scaling, the array is $Ty=\sum_e y_eT_e$ with
\[
 T_e=d_e^{-1}q_e(u)q_e(t)^*,\qquad
 q_e(t)=\frac{\mathbf e_i}{\sqrt{t_i}}-\frac{\mathbf e_{i+1}}{\sqrt{t_{i+1}}},
 \qquad d_e^2=\frac1{u_it_{i+1}}+\frac1{u_{i+1}t_i}
 \quad(e=(i,i+1)).
\]
The off-diagonal parts are orthonormal. The diagonal entries
are bounded by $\sqrt{t_{i+1}/t_i}$ and its reciprocal, respectively,
with at most two per site. Hence $\|y\|\le\|Ty\|_{\HS}\le C\|y\|$.

\emph{Step 3. Completing the squares.}
Let $P_\perp$ project onto the constrained entries outside that
array and $\mathsf N$ be the centered Gaussian there of covariance
$I/(3W)$. In a transverse row of block $i$ the first columns are orthogonal
to $(\sqrt{t_j})_{j\in J_i}$. In a transverse column the first rows
are similarly orthogonal to the local left line. The transverse
square is free, so these three Gaussian families are independent.
Thus the squared shift lost in projection is
$q\sum_i\rho_i^2[t_i/t(J_i)+u_i/u(J_i)]$ from the two off-diagonal
corner entries. In $\|Ty+z\diag(w)\|_{\HS}^2$ the component along
the local left lines costs $q\sum_i|w_i|^2u_i/u(J_i)$, since
$Ty$ is orthogonal to them. Their sum has constant left contribution since $\rho_i^2+|w_i|^2=1$.
Writing $P_L$ for the columnwise projection off these lines and
$\kappa=1-2/W$, the density of $(y,w)$ is therefore proportional
to $\Phi e^{-WV}$ with
\[
 \begin{aligned}
 \Phi&=\E_{\mathsf N}|\det\mathsf B(Ty-zP_\perp\mathsf U+\mathsf N)|^4,\\
 V&=3\|Ty+zP_L\diag(w)\|_{\HS}^2
   -3q\sum_i\frac{t_i|w_i|^2}{t(J_i)}
   -\kappa\sum_i\log(1-|w_i|^2).
 \end{aligned}
\]
In the order $g=(w_1,y_1,w_2,\ldots,y_{n-1},w_n)$ its quadratic
part $g^*\mathcal A g$ is banded and $cI\le\mathcal A\le CI$
since $\kappa-3qt_i/t(J_i)\ge c_\delta/2$ controls $\|w\|^2$
and $\|y\|\le\|Ty+zP_L\diag(w)\|_{\HS}+|z|\|w\|$ by Step~2.
The remainder increases in each modulus.

\emph{Step 4. Local moments.}
Replace $g_i$ by $sg_i$, obtaining $g^{(s)}$. Then $\Phi(g^{(s)})$
is a nonnegative polynomial in $s\in[0,1]$ of bounded degree.
An edge changes a rank-one term, a vertex only its second row
and column, and flipping both second basis vectors preserves the
noise law and cancels odd powers of $\rho_i$.
For $s\in[1-2\epsilon,1-\epsilon]$, expansion gives
\[
 V(g)-V(g^{(s)})\ge(1-s)R_i,\qquad
 R_i=2\Re(\bar g_i(\mathcal A g)_i)-2\epsilon\mathcal A_{ii}|g_i|^2 .
\]
On $R_i>0$ bound $\Phi(g)$ by $C_\epsilon$ times the integral of
$\Phi(g^{(s)})$ on this interval by polynomial norm equivalence.
Multiplying by $e^{-WV(g)+\epsilon W R_i}\le e^{-WV(g^{(s)})}$
and changing variables (Jacobian $s^2$) gives
$\E e^{\epsilon W(R_i)_+}\le C$. For $\varpi_i=e^{-\alpha|i-j|}$
conjugation of $\mathcal A$ by $\diag(\sqrt{\varpi_i})$ changes
it by $O(\alpha)$ in operator norm by bandedness. Thus for small
$\alpha,\epsilon$,
$\sum_i\varpi_iR_i\ge c\sum_i\varpi_i|g_i|^2\ge c|g_j|^2$.
Jensen with the normalized summable weights gives
$\E e^{c'W|g_j|^2}\le C$ uniformly.

\emph{Step 5. The phases.}
Average the integral over independent uniform rotations
$(w_j,y_j)\mapsto\epsilon_j(w_j,y_j)$ with $y_n=0$.
The relative phases $x_e=\epsilon_{e+1}/\epsilon_e$ are independent
Haar, and $\mathcal O^2=W^2|F|^4$ with $v_j=a_jw_j$ in
Lemma~\ref{lem:multiplier}. In the squared norm in $V$, column $j$
becomes
\[
 \epsilon_{j-1}y_{j-1}(T_{j-1})_{\cdot j}
 +\epsilon_j[y_j(T_j)_{\cdot j}+zP_L(w_j\mathbf e_j)]
\]
with absent terms zero. Writing the column as
$\epsilon_{j-1}A+\epsilon_j B$ gives the tilt
$\Re(\xi_{j-1}x_{j-1})$ in the exponent with
$\xi_{j-1}=-6W A^*B$. Thus
$|\xi_e|\le CW(|y_e|^2+|y_{e+1}|^2+|w_{e+1}|^2)$.

To see the degree of the determinant use the edge basis $q_e(u)$
on the first coordinates of $l^\perp$ and the dual of $q_e(t)$
on those of $r^\perp$, keeping the transverse coordinates.
This changes the determinant by a factor depending only on the
profiles. The edge block is $\diag(\epsilon_ey_e/d_e)$. A transverse column $(j,b)$
meets only edge rows $j-1,j$, since its first coordinates are
supported on $J_j$ and orthogonal to the local left line.

Multiply transverse columns at $j$ by $\epsilon_j$, transverse
rows $(j,a)$ with $a\ge3$ by $\bar\epsilon_j$, and edge rows $e$
by $\bar\epsilon_e$. This removes the phases from the edge block
and the transverse diagonal means $z\bar\epsilon_j\bar w_j,-z,\ldots,-z$.
The transverse rows against edge columns have means only at $a=2$,
which was left unchanged. Absorb these row rotations and the
entrywise rotations of the transverse square into their independent
circular noises. This leaves the independent noise in the edge
rows against transverse columns untouched, with multipliers
$\epsilon_j\bar\epsilon_e=1$ for $e=j$ and
$\epsilon_j\bar\epsilon_e=x_{j-1}$ for $e=j-1$ in column $(j,b)$.
The two edge coefficients of a given column may be correlated.
Keeping that column's noise fixed avoids any separate rotation
of those coefficients. Since each $x_e$ now occurs linearly in
just one row, the determinant is affine in each variable.
Its square $P$ has degree at most two per variable.

At fixed unrotated coordinates and adjusted noise the phase weight
is $|P|^2$ times the product tilt. Thus $\E[\mathcal O^2\mid
w,y,\text{adjusted noise}]=W^2\|F^2P\|_2^2/\|P\|_2^2$ almost surely
in the enlarged integral. Lemma~\ref{lem:multiplier} bounds this by
\[
 C\Big(\sum_j a_j^2 W|w_j|^2(1+|\xi_{j-1}|)^4\Big)^2 .
\]
Use the modulus bound for $\xi$, then Jensen with $\sum a_j^2=1$.
The moduli in the enlarged integral have their original law by
inverse rotation and the noise symmetries. Their moments from
Step~4 now give~\eqref{eq:conditionaloverlap}.

\emph{Step 6. Removing the restrictions.} Let
$M=W\lceil C_\delta W\log(2W)\rceil$, and consider first a path of at
least $R_\delta$ blocks and at most $4M$ sites, with
$W\ge W_0(\delta)$. By Lemma~\ref{lem:edgescore},
\eqref{eq:scoretail} and~\eqref{eq:rough}, the two conditions on the
right profile fail with $\mathsf Q_z$-probability at most
$m^Ce^{-cW}$. On this set we use $\Gamma^{-1}\le3\mathcal O\le3m$ and
$\nu\le3m\,\sigma_z(1)\le3m/\pi$; on its complement we
use~\eqref{eq:conditionaloverlap} and $\Gamma^{-2}\le9\mathcal O^2$.
This gives $\int\Gamma^{-2}d\sigma_z\le C_\delta$. For
$W<W_0(\delta)$ the moment bounds in the proof of
Lemma~\ref{lem:pinlocal} give $\E Z_{i,2}\le C_\delta$ directly, and
we use~\eqref{eq:pinnedmass}.

For a longer path, or a ring, partition the sites into cores of $M$ to
$2M$ sites and extend each core by $M$ sites on both sides, up to the
physical ends. By~\eqref{eq:pinlocal}, replacing $\E Z_{i,2}$ for a
core site $i$ by its value on the extended path costs
$CW^Ae^{-cM/W^2}$, which is bounded for $C_\delta$ large. The extended
paths have total length at most $3m$, and~\eqref{eq:pinnedmass} on each
of them bounds the sum of $\E Z_{i,2}$ over its sites by
$\pi C_\delta$ times its length. With~\eqref{eq:pinnedmass} on the
original graph this proves the first bound
of~\eqref{eq:overlapmoments}, and the second follows as noted after
Lemma~\ref{lem:unmark}.
\end{proof}

\part{Ginibre statistics and quantum unique ergodicity}\label{part:ginibre}
\emph{Guide to Part~\ref{part:ginibre}.}
Section~\ref{sec:ginibre} writes the $k$-point density as an integral
over orthonormal $k$-frames and rewrites the conditional moment of
the $2k$ characteristic polynomials through $k\times k$ Gaussian
matrices, one per block. This separates the integrand into a product
over the ordinary coordinates and one special determinant.
Section~\ref{sec:ginibre-fields} treats the block Gram matrices of
the frame, a field of positive matrices, and compares it, together
with the unitary field of Section~\ref{gin-sec:kbr-ordinary}, with
Brownian bridges. Section~\ref{gin-sec:kbulk-special} evaluates the
special determinant by one forward sum. Section~\ref{sec:nb-rank-defects}
controls that sum on both regular and defective fields, and
Section~\ref{sec:ginibre-limits} takes the limit $\mathsf h\to0$.

\section*{A first calculation with one eigenvalue (\texorpdfstring{$k=1$}{k = 1})}
\label{read:scalar}
For $k=1$ there are no strictly upper triangular variables and
both matrix fields are scalar. We follow the eigenline through
the finite identities of Section~\ref{sec:ginibre} and see why
two bridges enter the law of a single mass profile.

\paragraph{1. Conditioning on an eigenline.}%
\leavevmode\pdfbookmark[2]{1. Conditioning on an eigenline}{scalar-step-1}%
Write $n=N/W$, $q=|a|^2$, $r=1-q$ and let $P$ average a function
over a block and its two neighbors. For a unit vector $v$ let
\[
 F_i=n\|v_{B_i}\|^2,\qquad S_i=(PF)_i,\qquad
 \frac1n\sum_i F_i=1 .
\]
In this part $S_i$ is an average of the rescaled masses. In
particular the $D_i$ of Section~\ref{sec:kacrice-general} is
$3S_i/F_i$. Each component of $Xv$ in block $i$ is a complex
Gaussian of variance $S_i/(nW)$. Evaluating the density of its
$W$ components at $av_{B_i}$ gives
\[
 \left(\frac{nW}{\pi S_i}\right)^W
                \exp\{-Wq F_i/S_i\}.
\]
The masses $F_i/n$ of a Haar line have the Dirichlet law with
parameters $(W,\ldots,W)$. Combining the powers of $F_i$ from
that law with $S_i^{-W}$ leaves the invariant factor $dF_i/F_i$
and the exponential of a relative mass cost. More precisely, put
\[
 G_q(F)=\sum_i\left\{\log(S_i/F_i)+q(F_i/S_i-1)\right\},\qquad
 J(F,a)=\E\left[|\det(X_\perp-aI)|^2\,\middle|\,Xv=av\right],
\]
where $X_\perp$ is the compression to $v^\perp$. The conditional
expectation depends on $v$ only through $F$ by block rotations.
To see the determinant, vary the eigenvalue by $b$ and the line by
$w\in v^\perp$. At a zero the derivative of
$(X-(a+b)I)(v+w)$ in these variables, in the splitting
$\C v\oplus v^\perp$, is
\[
 (b,w)\longmapsto
 \big(-b+v^*Xw,\,(X_\perp-aI)w\big).
\]
Its real Jacobian is the squared modulus of the complex determinant
of this triangular map. Thus \eqref{gin-eq:flag} becomes
\begin{equation}\tag{R1}\label{read:scalar-int}
 \rho_N^{(1)}(a)=
 \frac{W^N e^{-Nq}}{\pi\,[(W-1)!]^n}
 \int_{\substack{F_i>0\\\sum_iF_i=n}}
 e^{-W G_q(F)} J(F,a)\,
 \frac{n\,dF_1\cdots dF_{n-1}}{\prod_i F_i}.
\end{equation}
Indeed $c_{N,1}=\pi^{N-1}/(N-1)!$ cancels the numerator factorial
of the Dirichlet density, and scaling the $n-1$ free masses gives
the remaining $n$ in the measure. Inserting a test of $F$ on the
right and dividing by $\rho_N^{(1)}(a)$ gives its Palm expectation.
Here $G_q$ is exactly the energy in \eqref{eq:energy}. The
complementary determinant is another way of retaining the Jacobian
that was expanded in rows in Section~\ref{prf:lem:jac}.

\paragraph{2. Why a phase appears.}%
\leavevmode\pdfbookmark[2]{2. Why a phase appears}{scalar-step-2}%
First consider an $m\times m$ matrix $H$ with independent circular
Gaussian entries of variance $1/W$. For one circular Gaussian $Q$
of the same variance,
\[
 \E|\det(aI-H)|^2
 =\sum_{j=0}^m\binom mj q^{m-j}j!\,W^{-j}
 =\E(q+|Q|^2)^m .
\]
Indeed, expand in principal minors. Two monomials pair only if
they select the same subset and the same permutation. The $j!$
choices on a given subset are encoded by $\E |Q|^{2j}=j!/W^j$.
One scalar thus accounts for all the contractions.

On the ring, rotate $v$ to the first coordinate in each block.
There are $W-1$ unused coordinates per block and $n-1$ further
coordinates in $v^\perp$, corresponding to variations of the
relative block amplitudes. The identity \eqref{gin-eq:higher-dual}
introduces one independent complex Gaussian $Q_i$ of variance
$1/W$ per block. Each unused coordinate in block $i$ contributes
the same determinant
\[
 \det\begin{pmatrix}a&-Q_i\\ (P\bar Q)_i&\bar a\end{pmatrix}
       =q+Q_i(P\bar Q)_i .
\]
Thus $J(F,a)$ is the expectation of the product of the $n$ factors
$(q+Q_i(P\bar Q)_i)^{W-1}$ times a determinant $B_{\rm sp}$ of
size $2(n-1)$. The latter retains the dependence on $F$.

Write $Q_i=\sqrt{R_i}U_i$ with $U_i$ uniform on the unit circle
and $R_i$ exponential of rate $W$, independently. In a polynomial
average we may replace $(Q_i,\bar Q_i)$ by $(R_iU_i,\bar U_i)$.
Indeed integration over $U_i$ kills every monomial except the ones
with equal numbers of the two variables. A surviving pair gives
$R_i$ in either convention. With $\Gamma_i=U_i(P\bar U)_i$ the
ordinary factor is now $(q+\Gamma_i R_i)^{W-1}$. This is exactly
the scalar case of \eqref{gin-eq:kbr-site}.

\paragraph{3. Doing the radial integral.}%
\leavevmode\pdfbookmark[2]{3. Doing the radial integral}{scalar-step-3}%
First take all phases equal, so $\Gamma_i=1$. Translation by $q$
gives
\[
 \int_0^\infty (q+R)^{W-1}W e^{-WR}\,dR
 =m_{W-1}e^{Wq}\,\PP(\Sigma\ge q),\qquad
 m_{W-1}=\frac{(W-1)!}{W^{W-1}},
\]
where $\Sigma$ has the gamma law of shape $W$ and rate $W$.
Its mean is one and its variance is $1/W$. The lower tail at
$q\le q_*<1$ is exponentially small. The translated variable
$\Sigma-q$ is therefore close to $r$.

For $\Gamma=\Gamma_i$ close to one put $b_0=q/\Gamma$.
For a polynomial $p$ of fixed degree with bounded coefficients,
\begin{align*}
 &\frac{\int_0^\infty p(R)(q+\Gamma R)^{W-1}W e^{-WR}\,dR}
 {m_{W-1}\Gamma^{W-1}e^{Wb_0}}\\
 &\qquad=\E p(\Sigma-b_0)
  -\frac{W^W}{(W-1)!}\int_0^{b_0}
                p(u-b_0)u^{W-1}e^{-Wu}\,du .
\end{align*}
After translation, move the horizontal ray back to the positive
real axis. The vertical segment at infinity contributes zero.
The displayed segment has size $O(e^{-cW})$ including its prefactor.
Indeed on $u=t b_0$, $0\le t\le1$, the maximum of
$|u|e^{1-\Re u}$ is attained at $t=1$ and is uniformly below one
for $\Gamma$ sufficiently close to one. Apply Stirling's formula
with $W-1$ powers of this quantity. The case $q=0$ is exact.

The product of the factors $e^{Wq}$ cancels the $e^{-Nq}$ in
\eqref{read:scalar-int}. What remains from the radial normalizations,
besides $m_{W-1}^n$, is
\[
 \prod_i\Gamma_i^{-1}\,
 \exp\left\{W\sum_i\left[\log\Gamma_i+
                      q(\Gamma_i^{-1}-1)\right]\right\}.
\]
This is the second field. The polynomial $p$ represents dependence
of $B_{\rm sp}$ on one radius at a time. Its coefficients may
depend on all the other variables. The uniform estimate needed to
sum the errors in this calculation is proved in
Section~\ref{sec:nb-rank-defects}.

\paragraph{4. The same quadratic form twice.}%
\leavevmode\pdfbookmark[2]{4. The same quadratic form twice}{scalar-step-4}%
Set $F_j=e^{x_j}$ and $U_j=e^{\mathrm i\theta_j}$. For neighboring
angles use local lifts. Then
\[
 \frac{S_i}{F_i}=\frac13\sum_{j\in J_i}e^{x_j-x_i},\qquad
 \Gamma_i=\frac13\sum_{j\in J_i}e^{-\mathrm i(\theta_j-\theta_i)}.
\]
The substitution $x\mapsto-\mathrm i\theta$ reverses the sign of the
quadratic term. The two exponents have opposite signs in front of
$W$, so they give the same Gaussian precision. For instance, on a
Fourier mode of frequency $\omega$ put $p=(1+2\cos\omega)/3$.
Expanding $G_q$ to second order gives half the squared mode
amplitude times
\[
 d_q(p)=1-p^2+2q(p^2-p)=(1-p)[1+(1-2q)p].
\]
The constant mode is fixed by the mass normalization on the
positive side and integrated as a uniform phase on the compact
side. At nonzero frequencies the two Gaussian integrals therefore
contribute $d_q(p)^{-1/2}$ each, relative to unit precision.

Where is the compensating factor? At the flat configuration
$F_i=U_i=1$, $R_i=r$, the conditional mean on the amplitude
space is $aP$ and the summed conditional covariance there, in
units of $1/W$, is $I-P^2$. Indeed the projection in the
regression subtracts the outer product of the $i$th row of $P$
with itself, summed over $i$. The amplitude determinant on this
mode is consequently
\[
 \det\begin{pmatrix}a(1-p)&-r\\1-p^2&\bar a(1-p)\end{pmatrix}
       =q(1-p)^2+r(1-p^2)=d_q(p).
\]
The product of the three factors on each mode is one. This
calculation also checks the constants. The two reference
volumes in Lemma~\ref{gin-lem:quadratic} have product
$n/W^{n-1}$ at rank one. The resulting flat approximation is
\[
 \frac{W^N m_{W-1}^n}{\pi\,[(W-1)!]^n}\,
               \frac{n}{W^{n-1}}=\frac N\pi .
\]
At short time \eqref{gin-eq:assembled} controls the error in this
approximation. At positive time the paths can move an order-one
distance even when every step tends to zero.

\paragraph{5. What survives at positive time.}%
\leavevmode\pdfbookmark[2]{5. What survives at positive time}{scalar-step-5}%
For the scalar field, passing to the logarithm straightens the
positive half line. The other field lives on a circle. Their
common time is $\mathsf T_0=3\tau/(2r)$ as in \eqref{read:profile}.
Theorem~\ref{thm:critical-hierarchy} gives a precise passage to
the limit. We can evaluate the resulting weight now. At a single
point $M_1=0$, the evolution matrix of Definition~\ref{def:crit}
is the identity and $\mathcal S=0$. Write $y=\sqrt{\mathsf T_0}B$
and lift the angle to
$\theta(x)=\theta_0+\sqrt{\mathsf T_0}\widetilde B(x)+2\pi m x$,
with $\widetilde B$ an independent standard bridge. The two
diagonal entries in the determinant give
\[
 \mathcal B=\left(\int_0^1 e^{y-i\theta}\right)
             \left(\int_0^1 e^{-y+i\theta}\right).
\]
The normalizer of the positive profile has canceled in this product.
Choose integration points $s,t$ in the two factors. For
$v=\mathsf T_0|s-t|(1-|s-t|)$ the two increments have Gaussian
parts of variance $v$. The real exponential has mean $e^{v/2}$
and tilts $y$ by the covariance with $y(s)-y(t)$. The centered angle
increment contributes $e^{-v/2}$. The constants cancel,
but the shift of the real bridge remains when we test its profile.
The winding term $e^{2\pi i m(t-s)}$ is multiplied by the sign
$(-1)^m$ computed in Section~\ref{revf:compact}. Their product
is $e^{2\pi i m(t-s+1/2)}$. Summing the windings with their heat
weights gives precisely the half-turn in the sampling rule of
\eqref{read:profile}. Section~\ref{sec:nb-scalar} carries out the
normalization including the return density.

\paragraph{The first effect of a second point.}%
\leavevmode\pdfbookmark[2]{The first effect of a second point}{scalar-step-6}%
At $k=1$ the uniform phase drops out. For two nearby points, the
exponent in \eqref{gin-eq:assembled} is unchanged when we add a
scalar matrix to $D$, so use $D=\diag(u_1,u_2)$. For a Haar matrix
$U\in\mathrm U(2)$ the variable $v=|U_{12}|^2$ is uniform on
$[0,1]$ by the law of a uniform complex unit vector. The two
off-diagonal squared moduli are both $v$, and hence
\[
 -\tr D^*D+\tr(U^*DUD^*)=-v|u_1-u_2|^2 .
\]
Writing $d=|u_1-u_2|^2$, the squared Vandermonde restores the
factor $d$, and the limiting two-point density is
\[
 \frac{d}{\pi^2}\int_0^1 e^{-vd}\,dv
       =\frac{1-e^{-d}}{\pi^2}.
\]
This is the two-point repulsion in the introduction. We now derive
the identities used above for general $k$.

\section{Ordered Schur flags and Gaussian identities}\label{sec:ginibre}
Fix $k$, and write $\mathsf L=N/W$ for the number of blocks,
$\mathsf h=\mathsf L/W$,
$P_{ij}=\tfrac13\ind{d_{\mathsf L}(i,j)\le1}$ for the variance profile
on blocks, and $q=|a|^2\le q_*<1$ for the base point $a$. Put
\[
 \Delta_q=\det{}'\bigl[(I-P)(I+(1-2q)P)\bigr],
\]
the determinant on the nonconstant Fourier modes. It is positive,
because the eigenvalues $(1+2\cos(2\pi j/\mathsf L))/3$ of $P$ on these
modes lie in $[-1/3,1)$.

Let $V$ be a Haar distributed orthonormal $N\times k$ frame, $V_\perp$
an isometry onto its orthogonal complement, $\mathsf m=N-k$, and
$\Pi_i$ the orthogonal projection onto the coordinates of block $i$. We
write $X_\perp=V_\perp^*XV_\perp$. For $Z=\diag(z_1,\ldots,z_k)$ and a
strictly upper triangular matrix $T$, with $b=k(k-1)/2$ complex entries,
put
\[
 A=Z+T,\quad \Lambda_i=\sum_j P_{ij}\Pi_j,\quad
 T_i=V^*\Pi_i V,\quad C_i=V^*\Lambda_i V,\quad
 \alpha(A)=\sum_i\tr(A^*T_i A C_i^{-1}).
\]
Here $T_i$ is the Gram matrix of the frame in block $i$, so
$\sum_iT_i=I_k$, while $T$ without index denotes the strict upper part
of $A$. A row $x$ of block $i$ has covariance $\Lambda_i/W$, so the $k$
values $xV$ have covariance $C_i/W$. Summing the row exponents for $XV=VA$ gives $W\alpha(A)$,
with $\alpha(A)\ge\|A\|_{\HS}^2$ since $C_i\le I$. At $k=1$ this
is $3Wq\sum_i\mu_i/\mu(J_i)$. We take $W\ge k$.

\begin{proposition}[Finite flag formula]\label{gin-prop:flag}
For distinct $z_i$, the density of ordered $k$-tuples of eigenvalues is
$\rho_N^{(k)}(z)=|\mathcal V(z)|^2J_{N,k}(z)$, with $\mathcal V$ the
Vandermonde determinant and
\begin{align}
 J_{N,k}(z)
  &=c_{N,k}(W/\pi)^{kN}
    \int_{\mathbb C^b}
    \E_V\!\left[\frac{e^{-W\alpha(A)}}{\prod_i(\det C_i)^W}
    \E\!\left(\prod_{\ell=1}^k|\det(X_\perp-z_\ell)|^2\mid XV=VA\right)
             \right]\,d^{2b}T,                                      \label{gin-eq:flag}\\
 c_{N,k}&=\prod_{j=1}^k\frac{\pi^{N-j}}{(N-j)!}.                  \nonumber
\end{align}
For fixed $k$ and large $W$, $J_{N,k}$ is finite and continuous, also
at coinciding arguments.
\end{proposition}
\begin{proof}
Each ordered simple tuple specifies its nested invariant flag. By
Appendix~\ref{app:nonvanishing} its block projections have full rank
almost surely. Apply the change of variables of Section~\ref{sec:kacrice-general}
to $XV'-V'A$ with local holomorphic representatives
$V'=V(I+B)+V_\perp Y$, $B$ strictly lower triangular. Returning to
orthonormal representatives multiplies the constraint by an invertible
triangular factor and conjugates $A$. The multiplier cancels and the
fiber change has identity derivative in $A$ at the base point.
At a zero there the derivative splits into
\[
 X_\perp Y-YA,\qquad [A,B]-dA+V^*XV_\perp Y .
\]
Order the first group by increasing column, the lower entries of
the second by decreasing distance below the diagonal, and eliminate
the upper entries by $dA$. The diagonal blocks are $X_\perp-z_j$,
$z_i-z_j$ for $i>j$, and $-I$. Squaring the determinant modulus
and inserting the row densities gives the integrand. Successive
uniform lines in dimensions $N-j+1$ have affine densities
$(N-j)!/\pi^{N-j}$ at the origin by Gaussian ratios, with identity
tangent map to $(B,Y)$. This gives $c_{N,k}$, and phases preserve
Lebesgue measure in $T$.

Whitening a standard Gaussian frame by its total Gram matrix $S$
gives $V$. Changing the block Grams to $S^{1/2}T_iS^{1/2}$ at fixed
$S$ has constant Jacobian, hence their normalized density on the
simplex is proportional to $\prod_i(\det T_i)^{W-k}$. On compact
$z$-sets the regression below gives a continuous conditional moment
bounded by $C_{N,k}(1+\alpha(A))^{k\mathsf m}$, using the continuous
positive square root. Half the exponential absorbs this bound and
the other half integrates in $T$ since $\alpha(A)\ge\|A\|_{\HS}^2$.
The remaining simplex integral is the source-free frame integral
at $q=0$, finite for large $W$ by the estimate following
\eqref{gin-eq:k-positive-moments}. Dominated convergence includes collisions.
\end{proof}

\subsection{Finite Gaussian identities}\label{gin-sec:higher-dual}
For a row in block $i$ the conditional mean given $xV=y$ is
$yC_i^{-1}V^*\Lambda_i$ and the covariance is
$(\Lambda_i-\Lambda_iVC_i^{-1}V^*\Lambda_i)/W$. Put

\begin{align*}
 E_i&=V_\perp^*\Pi_iV_\perp,\qquad
 B_i=V_\perp^*(\Lambda_i-\Lambda_iVC_i^{-1}V^*\Lambda_i)V_\perp,\\
 \mathcal L(A)&=V_\perp^*\left(\sum_i\Pi_i V A C_i^{-1}V^*\Lambda_i\right)V_\perp.
\end{align*}
Since the rows are independent, on the constraint $XV=VA$
\[
 X_\perp\ \text{has the law of}\ \mathcal L(A)+\sum_i E_i^{1/2}G_i B_i^{1/2},
\]
with independent $\mathsf m\times\mathsf m$ complex Gaussian matrices
$G_i$ of entry variance $1/W$. Here $\sum_iE_i=I$, and $B_i\ge0$,
$\sum_iB_i\le I$ because $B_i$ is a compressed conditional covariance.
Moreover $V^*\Lambda_i^2V\le C_i$ gives
$\|\mathcal L(A)\|_{\HS}^2\le\alpha(A)$.

\emph{The dual formula.} Let $Q_1,\ldots,Q_{\mathsf L}$ be independent
$k\times k$ complex Gaussian matrices of entry variance $1/W$, acting
with $Z$ on the space $\C^k$ of the $k$ points. Then the conditional
moment in~\eqref{gin-eq:flag} equals
\begin{equation}
 \E_Q\det\begin{pmatrix}
 I\otimes Z-\mathcal L(A)\otimes I_k &-\sum_i E_i\otimes Q_i\\
 \sum_i B_i\otimes Q_i^*& I\otimes Z^*-\mathcal L(A)^*\otimes I_k
 \end{pmatrix}.                                                   \label{gin-eq:higher-dual}
\end{equation}
For a direct proof (cf.\ the exterior variables in~\cite{efetov})
let $\partial_S$ differentiate the full matrix in direction $S$.
Averaging a polynomial at $M+gS+\bar g T$ for a circular Gaussian
of variance $1/W$ acts by $\exp(\partial_S\partial_T/W)$, by
$\E g^a\bar g^b=\one_{a=b}a!/W^a$. Write $E_i=\sum uu^*$, $B_i=\sum vv^*$ and
$u_\alpha^\pm=u\otimes e_\alpha$ in the upper or lower copy.
Each independent $g uv^*$ in the centered regression pairs the
two diagonal blocks. Its contribution, apart from $1/W$, is
\[
 \sum_{\alpha,\beta}
 \partial_{u_\alpha^+(v_\alpha^+)^*}
 \partial_{v_\beta^-(u_\beta^-)^*}\det
 =-\sum_{\alpha,\beta}
 \partial_{u_\alpha^+(u_\beta^-)^*}
 \partial_{v_\beta^-(v_\alpha^+)^*}\det .
\]
Indeed $\partial_{ab^*}\partial_{cd^*}\det
=-\partial_{ad^*}\partial_{cb^*}\det$ by column alternation,
testing $b,d$ on coordinate vectors. Summing over $u,v$ on the
right gives the contractions of $(Q_i)_{\alpha\beta}$. All
derivatives commute, so the identity persists to every power,
and the initial diagonal blocks agree. For one unconditioned
block with $k=1$ this reads
$\E|\det(G-z)|^2=\E(|z|^2+|Q|^2)^{\mathsf m}$.

\emph{Amplitude and ordinary coordinates.} By block-unitary invariance
we may take the block rows of the frame to be
$\Pi_iV=(T_i^{1/2},0)^{\mathsf T}$, so that in each block the frame
occupies the first $k$ coordinates. The other $W-k$ coordinates of a
block are called \emph{ordinary}. The first $k$ coordinates of all
blocks span a space of dimension $k\mathsf L$ containing the frame; its
part orthogonal to $V$, of dimension $k(\mathsf L-1)$, consists of the
\emph{amplitude coordinates}. All matrices $E_i$, $B_i$,
$\mathcal L(A)$ preserve these two spaces. On an ordinary coordinate of
block $i$ the regression mean vanishes, and the two off-diagonal blocks
reduce to $Q_i$ and $(PQ)_i^*$ with $(PQ)_i=\sum_jP_{ij}Q_j$. So,
before the expectation, the determinant
in~\eqref{gin-eq:higher-dual} factors as
\begin{equation}\label{gin-eq:sp-def}
 B_{\rm sp}\prod_i
 \det\begin{pmatrix}Z&-Q_i\\(PQ)_i^*&Z^*\end{pmatrix}^{W-k},
\end{equation}
where the \emph{special determinant} $B_{\rm sp}$ is the determinant
in~\eqref{gin-eq:higher-dual} with $I$, $E_i$, $B_i$, $\mathcal L(A)$
compressed to the amplitude coordinates, of size $2k^2(\mathsf L-1)$.
The factors of the product are the \emph{ordinary site determinants};
they do not depend on the frame. In these representatives the $(i,j)$
block of $\sum_i\Pi_iVAC_i^{-1}V^*\Lambda_i$ on the first $k$
coordinates is $P_{ij}T_i^{1/2}AC_i^{-1}T_j^{1/2}$, and $\mathcal L(A)$
is its compression to the amplitude coordinates.

\section{Matrix fields and the positive frame integral}\label{sec:ginibre-fields}
\subsection{The frame measure}\label{gin-sec:kpos-coord}
Write $n=\mathsf L$, $d=k^2$, $F_i=nT_i$ and $S_i=(PF)_i=nC_i$. At
$A=aI$ the weight in~\eqref{gin-eq:flag}, times the density
$\prod_i(\det T_i)^{W-k}$ of the block Gram matrices, equals
$e^{-kNq}\prod_i(\det T_i)^{-k}e^{-WG_q}$ up to the Dirichlet
normalizer, where
\[
 G_q=\sum_i\bigl[\log\det(S_i F_i^{-1})+q\tr(F_i S_i^{-1}-I)\bigr] .
\]
We call
\[
 Z_q=\int_{\sum T_i=I}e^{-WG_q}\prod_i(\det T_i)^{-k}\prod_{i<n}dT_i
\]
the \emph{frame integral}. Here $dT$ is Lebesgue measure in the
real diagonal and complex lower entries. For $k=1$ we recover
\eqref{eq:energy}. Both $G_q$ and $\prod_i d\mu(F_i)$ are invariant
under common congruence, since $d\mu(X)=(\det X)^{-k}dX$ and
$X\mapsto MXM^*$ has Jacobian $|\det M|^{2k}$.

\begin{lemma}[Pinning]\label{gin-lem:gauge}
Let $S'_1=I$, and give $S'_2,\ldots,S'_n>0$ the measure
\[
 e^{-WG_q(S')}\prod_{i\ge2}d\mu(S'_i).
\]
Put $K=n^{-1}\sum_iS'_i$ and
$F_i=K^{-1/2}S'_iK^{-1/2}$. Then $(F_i)$ has the normalized law of the
frame integral.
\end{lemma}
\begin{proof}
Average tests over unitary conjugation, which preserves both laws.
Their lifts by mean normalization are congruence invariant, since
$(MKM^*)^{-1/2}MK^{1/2}$ is unitary. Integrate the lift against
$e^{-WG_q}\prod_i d\mu(X_i)$ with a spectral probability density
in $d\mu(L)$ evaluated at $L=\sum_i X_i$. Fixing $L$ and writing
$X_i=L^{1/2}T_i L^{1/2}$ gives exactly the frame integral.
Indeed the $n-1$ free Jacobians leave $(\det L)^{-k}dL$.
Fixing $X_1=M$ instead gives the pinned integral, since
$L=M^{1/2}(nK)M^{1/2}$ has the spectrum of $(nK)^{1/2}M(nK)^{1/2}$
and the density therefore integrates to one in $d\mu(M)$.
\end{proof}

\emph{Triangular coordinates.} Write $S'_i=H'_iH_i'^*$ in
Cholesky form and $H_i=K^{-1/2}H'_i$, so $F_i=H_iH_i^*$.
The lower triangular $g_i=H_i^{-1}H_{i+1}=H_i'^{-1}H'_{i+1}$
have positive diagonal and cyclic product $I$. Let $x_i\in\mathbb R^d$
record their log diagonals and strictly lower entries, and $Y_i$
be the linear part of $g_i g_i^*-I$. Set
$\theta_4^2=\sum|x_i|^4$ and $H_*=\max_{s,t}\|H_s^{-1}H_t\|$.
A \emph{regular chart} requires small increments. A \emph{tube}
also bounds heights and their inverses. Only at short times do
we expect a small tube with every $H_i$ close to $I$.

\begin{lemma}[Tangent volumes]\label{gin-lem:quadratic}
Write $P_f=\mathbf1\mathbf1^*/n$ for the flat profile and
$D_q=(I-P)[I+(1-2q)P]$. The Gaussian (tangent) integrals at precision
$W$ of the positive field and of the compact field of
Section~\ref{gin-sec:kbr-ordinary} are $\Delta_q^{-d/2}$ times,
respectively,
\[
 Z_{B,0}=Z_{\rm tan}(P_f,0)=n^{d/2}\bigl[(2\pi)^{k/2}\pi^{k(k-1)/2}W^{-d/2}\bigr]^{n-1},
 \quad Z_{U,0}(W)=n^{d/2}\bigl[c_k(2\pi/W)^{d/2}\bigr]^{n-1},
\]
where $c_k$ is the density of Haar probability measure on
$\mathrm U(k)$ with respect to the Riemannian volume of the Frobenius
metric.
\end{lemma}
\begin{proof}
At $F=I+h$ the quadratic terms from the log determinant and
the inverse are respectively $\langle h,(I-P^2)h\rangle/2$
and $q\langle h,(P^2-P)h\rangle$, by expanding $S=I+Ph$.
The compact substitution $h\mapsto-ih$ and reversal of the
action sign give the same Hessian $D_q$. Pinning deletes one
row and column, so the scalar determinant is $\Delta_q/n$
by the adjugate formula, since the unit null vector is $\ones/\sqrt n$.
Thus in Frobenius volume both integrals are
$(n/\Delta_q)^{d/2}(2\pi/W)^{d(n-1)/2}$.
Each free site contributes a further $2^{-k(k-1)/2}$ on the cone
(each complex lower entry occurs twice in the squared norm)
or $c_k$ on the group. Indeed the successive quotients
$\mathrm U(j)/\mathrm U(j-1)$ have volume
$2^{j-1}\operatorname{vol}(S^{2j-1})$, since the $2(j-1)$
off-diagonal directions have squared length two. Finally the
flat Hessian is the identity off constants. This also recovers
the frozen simplex factor $n^d$, since mean-zero to pinned
differences has matrix $I+\ones\ones^t$ of determinant $n$
per component.
\end{proof}

\subsection{One change of variables for the two fields}
\label{gin-sec:kpos-closure}\label{app:nb-bridges}
\label{iv:frame-compact}\label{iv:frame-plus}
The positive frame field and the unitary field obtained by
duality in Sections~\ref{gin-sec:higher-dual} and~\ref{gin-sec:kbr-ordinary}
share one local action and one change of sites. Throughout
$0<n/W\le\mathsf h_{\max}$ and $q\le q_*<1$.
The symbol of $D_q$ is $2(1-\cos\omega)h_q(\omega)$, where
\begin{equation}\label{eq:nb-hq}
 \begin{gathered}
 h_q(\omega)=\tfrac29[2-q+(1-2q)\cos\omega],\qquad
 t=\frac{1}{Wh_q(0)},\quad \mathsf T=nt,\\
 s=\frac{1-\sqrt{(1+q)/(3(1-q))}}2,\qquad b_1=1-s .
 \end{gathered}
\end{equation}
Since $b_1+s=1$ and $(b_1-s)^2=(1+q)/(3(1-q))$,
$h_q(\omega)=h_q(0)|b_1+se^{-i\omega}|^2$ and $|s|<b_1$.
Thus $(\Phi x)_i=b_1x_i+sx_{i-1}$ whitens the tangent steps
up to the return constraint.

Use the cone metric $\tr[(X^{-1}dX)^2]$ and the Frobenius metric
on $\mathrm U(k)$. Pin $X_1=I$, recovering the original integrals
by mean normalization or Haar rotation. Identify tangents with
Hermitian matrices by congruence or by left translation and
division by $i$. Write $-p,x$ for the neighbor logarithms. Put
\[
 L_q(p,x)=\log\det B+q\tr(B^{-1}-I),\qquad B=(e^{-p}+I+e^x)/3 .
\]
The local exponents are $-W\zeta^{-2} L_q(\zeta p,\zeta x)$ with
$\zeta=1$ on the cone and $\zeta=-i$ on the group, where the
adjoints in $(U_{i-1}^*U_i+I+U_{i+1}^*U_i)/3$ give the minus
sign. Keep the compact factor $\prod(\det B)^{-k}$ separate.
The linear terms telescope.

\begin{lemma}[Paired bridge estimate]\label{lem:nb-bridges}
Consider either integral on a sufficiently small fixed step chart, and
divide it by its Gaussian tangent integral at precision $W$
(Lemma~\ref{gin-lem:quadratic}). The resulting measure, written in the
transformed sites $\mathsf Y_i$ defined below, is the law of a heat
bridge of step $t$ times a density with bounded absolute moments of
each prescribed fixed order (the fixed chart radius may be decreased for that order).
On the compact side this is a complex density. As $\mathsf T\to0$ the density is
$1+O_{L^p}(\sqrt{\mathsf T})$, of mass $1+O(\mathsf T)$. If
$\mathsf T\to\mathsf T_0>0$, the product of the two measures converges,
on bounded continuous path tests, to the law of independent heat
bridges of duration $\mathsf T_0$ multiplied by
\begin{equation}\label{eq:nb-heat-ret}
 e^{-\mathsf T_0|\rho|^2/2}\ c_k(2\pi\mathsf T_0)^{d/2}p^{\mathrm U(k)}_{\mathsf T_0}(I),
 \qquad \rho_j=(k+1-2j)/2 ,
\end{equation}
where $p^{\mathrm U(k)}$ is the heat kernel with respect to Haar
probability measure. The compact factor of exponent $-k$ is excluded.
Moreover, on each fixed subarc the empirical quadratic products of the
$\sqrt W$-scaled steps at fixed lags, in continuously moving isometric
frames, converge in probability under the heat reference to their
Gaussian means, with component spectrum $h_q^{-1}$, along any
converging sequence of $q$ and $n\to\infty$.
\end{lemma}
Here $|\rho|^2=k(k^2-1)/12$. The two factors in
\eqref{eq:nb-heat-ret} are returns relative to the tangent Gaussians.
\begin{proof}
The intrinsic steps $p_i=-\log_{X_i}X_{i-1}$, $x_i=\log_{X_i}X_{i+1}$
differ from triangular coordinates. In the frame $H_i$ the forward
step is $\log(g_i g_i^*)=Y_i+O(|x_i^{\rm tri}|^2)$ with invertible
linear part, so the small step charts are comparable uniformly
in height. First impose an intrinsic step cutoff below the
injectivity radius, extending densities by zero off its image.
We interpolate geodesically at mesh $1/n$, with heat time $t$
per step.

\emph{Step 1. The heat kernel.}
For a Hermitian $z$ the normal volume density is $j(\zeta z)$
by differentiation in a diagonal basis. For eigenvalues $\lambda_a$ of $Z$,
\[
 j(Z)=\prod_{a<b}
 \left(\frac{2\sinh((\lambda_a-\lambda_b)/2)}
 {\lambda_a-\lambda_b}\right)^2
\]
is analytic across collisions. Against Riemannian volume the
heat kernel on a small fixed ball is
\begin{equation}\label{eq:stepkernel}
 (2\pi t)^{-d/2}\exp\{-|z|^2/(2t)-\zeta^2t|\rho|^2/2\}
       j(\zeta z)^{-1/2}(1+O(e^{-c/t})).
\end{equation}
Indeed for the eigenvalue Vandermonde $\delta_0$ put
$\delta=\delta_0 j(\zeta z)^{1/2}$ with square root one at zero.
The alternating exponential formula gives
$\Delta\delta=\zeta^2|\rho|^2\delta$, so the radial Laplacian is
$\delta^{-2}\nabla\cdot\delta^2\nabla
=\delta^{-1}(\Delta-\zeta^2|\rho|^2)\delta$.
Now $\delta_0$ is harmonic of degree $(d-k)/2$, giving the
formula by the Euclidean heat equation and unit initial mass.
On the cone this is exact by Gaussian decay and uniqueness.
On the group cut it off between $2a$ and $3a$ within the
injectivity radius, as in~\cite{maher,hong}.%
\footnote{I thank David G.~Maher for suggesting the wrapping formula on $\mathrm U(k)$.}
The residual is $O(t^{-1-d/2}e^{-2a^2/t})$ in sup norm.
Duhamel and contraction give exponentially small relative error
within $a$ and exponentially small density outside.

Free displacement by bounded time $v$ has tail $Ce^{-cR^2/v}$
at radius $R$ by $\sqrt{j(z)}\le Ce^{C|z|}$ on the cone and the
cutoff on the compact group. This holds for the maximum by
stopping at $R$ and testing the remaining displacement at $R/2$
for $R\ge C\sqrt v$. On $l\le2n/3$ consecutive bonds, nonnegative
invariant bridge tests are bounded by their free expectations
times $p_{(n-l)t}(I,I)/p_{nt}(I,I)=O(1)$ by Cauchy--Schwarz
and the semigroup law. Move the pin by invariance and
Lemma~\ref{gin-lem:gauge}. Two halves give the bridge maximum
bound and probability $O(ne^{-cW})$ of exceeding a fixed step
cutoff. Conversion to Haar probability gives~\eqref{eq:nb-heat-ret}.

\emph{Step 2. Filtering the sites.}
Write $X\#_b X'$ for the point at fraction $b$ along the geodesic
from $X$ to $X'$ and put $b=b_1$ within this proof. Define
\[
 \mathsf Y_i=X_{i-1}\#_b X_i,\qquad
 z_i=\log_{\mathsf Y_i}\mathsf Y_{i+1},\qquad
 X_i=X_{i-1}\#_{1/b}\mathsf Y_i .
\]
The last map has derivative $-s/b$ in its first argument at
coinciding points. By homogeneity it contracts with ratio
$\gamma<1$ on uniform small balls. With $u_i=d(\mathsf Y_i,X_i)$
we have $u_i\le\gamma(u_{i-1}+|z_{i-1}|)$.
For small $\max|z_i|$ the product of the balls is invariant,
giving a unique cyclic inverse and
\begin{equation}\label{eq:sitecontraction}
 u_i+|x_i|\le C\sum_{h\ge0}\gamma^h|z_{i-h}|.
\end{equation}
Conversely small original steps give small transformed steps.
The image thus lies between two fixed step charts.

Substitute before pinning, inserting a spectral probability
density at $X_1$ on the cone. It integrates to one over
$\mathsf Y_1=M$ as in Lemma~\ref{gin-lem:gauge}, since
$X_1=M^{1/2}BM^{1/2}$ at fixed shape $B$. After pinning
$\mathsf Y_1=I$, restore the old pin by congruence with $X_1^{-1/2}$
or left multiplication by $X_1^*$. For noninvariant tests average
common conjugations on the cone or restore the Haar origin on the
group. The change of pin vanishes on bounded heights as the
maximum step tends to zero by~\eqref{eq:sitecontraction}.

Let $A_i$ be the derivative of the inverse recursion in $X_{i-1}$.
Factoring the diagonal blocks from the cyclic bidiagonal derivative
leaves the determinant of the closing equation, hence
\[
 \operatorname{Jac}(X\mapsto\mathsf Y)
 =|\det\Phi|^d e^{e_n}\prod_i\frac{j(\zeta b x_i)}{j(\zeta x_i)},
 \qquad
 e^{e_n}=\frac{\det(I-A_n\cdots A_1)}{(1-(-s/b)^n)^d}.
\]
Indeed radial dilation contributes $b^{nd}$ times the volume ratios,
and $\det\Phi=b^n-(-s)^n$. We have $|e_n|\le C\gamma^n$ and
$\|e_n\|_p=O(\mathsf T)$. For the latter, when the heat path stays
within a small radius $r$ of its pin so does the reconstructed path
within $Cr$. In one normal chart at that pin the inverse recursion
is odd under simultaneous negation, by geodesic symmetry. Thus
$A_i=-(s/b)I+O(r^2)$ in these coordinates. Telescoping the product
gives $O(n\gamma^{n-1}r^2)$ after slightly increasing $\gamma$.
Apply the maximal bound of Step~1 and the uniform estimate outside
the small ball.

\emph{Step 3. A common analytic function.}
Use parallel frames along $\mathsf Y$ and transport to $X_i$ to
record $p_i,x_i$. Set $\mathcal B(P,X)=\log(e^{P/2}e^Xe^{P/2})$,
$\mathcal B_\zeta(P,X)=\zeta^{-1}\mathcal B(\zeta P,\zeta X)$.
Inversion makes $\mathcal B$ odd, so $\mathcal B_{-i}=\mathcal B_i$
and $\mathcal B_\zeta=P+X+O_3$, with $O_j$ of order at least $j$.
Transvection from $\mathsf Y_i$ to $X_i$ multiplies on both sides
by $e^{s p_i/2}$ or $e^{is p_i/2}$, transporting frames
as the product of midpoint and origin symmetries. Thus
\begin{equation}\label{eq:filterexact}
 z_i=\mathcal B_\zeta(sp_i,bx_i),\qquad
 b p_{i+1}=-\mathcal B_\zeta(-z_i,sp_i).
\end{equation}
Indeed $X_i$ lies at $sp_i$ from $\mathsf Y_i$ and at $-bp_{i+1}$
from $\mathsf Y_{i+1}$.

Write $h_0=h_q(0)$ and $a_0=h_0(b^2-s^2)/4$. By cyclicity of trace,
\begin{align}
 Q_2(p,x)=L_{q,2}(p,x)
 &=\frac{(2-q)(|p|^2+|x|^2)+2(1-2q)\tr(px)}{18}
 \nonumber\\
 &=\tfrac12 h_0|sp+bx|^2+a_0(|p|^2-|x|^2),\label{eq:paircost}\\
 L_{q,3}(p,x)&=\frac{1+q}{54}\tr(x^3-p^3)
                   -\frac1{162}\tr((x-p)^3).\label{eq:ip-cubic}
\end{align}
Here $3\tr[(x-p)(x^2+p^2)]=2\tr(x^3-p^3)+\tr((x-p)^3)$.
Discard the trace differences, which telescope since $p_{i+1}$
and $x_i$ represent the same step. With $Z=\mathcal B(P,X)$ put
\[
 \begin{aligned}
 A(P,X)&=L_q(P,X)-L_{q,1}(P,X)-a_0\tr(P^2-X^2)
 -\tfrac{1+q}{54}\tr(X^3-P^3)-\tfrac12h_0\tr Z^2,\\
 \mathcal D(P,X)&=\log j(X)-\log j(bX)+\tfrac12\log j(Z).
 \end{aligned}
\]
Thus $A=A_3+A_4+O_5$, $A_3=-\tr((X-P)^3)/162$ and
$\mathcal D=\mathcal D_2+O_4$ is even, with subscripts denoting
homogeneous parts. By~\eqref{eq:stepkernel} and Step~2 the log
density relative to the heat bridge with its return divided out is
\begin{equation}\label{eq:bridgelikelihood}
 \begin{aligned}
 J_\zeta&=-e_n+\zeta^2\mathsf T|\rho|^2/2
 +\sum_i(\mathcal D-W\zeta^{-2}A)(\zeta p_i,\zeta x_i)+O(ne^{-cW})\\
 &=-e_n-\zeta W\sum_i A_3(p_i,x_i)
 +\zeta^2\left[\mathsf T|\rho|^2/2+
       \sum_i(\mathcal D_2-WA_4)(p_i,x_i)\right]+\mathcal E .
 \end{aligned}
\end{equation}
Indeed $\Phi$ fixes constants so its tangent Jacobian modulo
translations is $|\det\Phi|^d$. The error is bounded by
$C\sum_i(|x_i|^4+W|x_i|^5)+Cne^{-cW}$. The even corrections have
opposite signs before any quartic calculation.

\emph{Step 4. Local sums.}
Use parallel frames separately on each half of the ring. Let
$(Sv)_i=v_{i-1}$ with zero past at the cuts. For $c=-1/162$ put
\begin{equation}\label{eq:ip-filter}
 Z=\sqrt W z,\quad V=(bI+sS)^{-1}Z,\quad D=(I-S)(bI+sS)^{-1},
 \quad F=\frac{c}{\sqrt W}\sum_i\tr (DZ)_i^3 .
\end{equation}
The kernels decay geometrically. By~\eqref{eq:filterexact},
both $b x_i$ and $b p_{i+1}$ equal $z_i-sp_i+O((|z_i|+|p_i|)^3)$.
Thus at distance $j$ from a cut, for every fixed $p$,
\[
 \sqrt W(p_i,x_i)=(V_{i-1},V_i)+O_{L^p}(W^{-1}+\gamma^j)
\]
by iteration, Step~1 and~\eqref{eq:sitecontraction}. All estimates
of the original variables are restricted to the chart.

On a free arc the $Z_i$ are independent and symmetric by isotropy.
Each fixed moment differs from its $N(0,h_0^{-1}I)$ value by $O(1/W)$
by~\eqref{eq:stepkernel} and Step~1. For any fixed polynomial of
geometrically filtered inputs a centered sum over $m$ sites is
$O_{L^p}(\sqrt m)$. At fixed lags each monomial overlaps only boundedly
many others. Partition into a bounded number of independent classes
by greedy coloring, expand an even moment and sum with the geometric
coefficients. This includes extra
independent inputs of bounded moments, such as $\sqrt W(\Sigma_i-I)$
below. If $F_a$ uses steps projected onto $|z|\le a$, then
\begin{equation}\label{eq:ip-rotate}
 \|F_a\|_p\le C_p\sqrt{m/W},\qquad \E e^{p|F_a|}\le 2e^{C_pm/W}.
\end{equation}
Indeed use convexity over the absolute lag coefficients normalized to
sum to one and H\"older over colors. Each signed monomial $X$ including
$W^{-1/2}$ is centered, has fourth moment $O(W^{-2})$ and is bounded
by $Ca\sum |Z_j|^2$ over its inputs. Thus $\E e^{\pm C_pX}\le1+C'_p/W$
by Taylor for small $a$, uniformly in the lags.

Step~1 transfers both bounds to the halves. Also
\begin{equation}\label{eq:cubic-error}
 \Big\|W\sum_i A_3(p_i,x_i)-F\Big\|_p\le C_p(1+n/W)/\sqrt W
\end{equation}
with bounded exponential moments. Indeed iteration bounds the unscaled step error by a geometric convolution of $|z|^3$
plus the geometrically decaying initial step. By Young and
\eqref{eq:sitecontraction} the cubic error is bounded by
$CW\sum_i(|z_i|^5+\gamma^{d_i}|z_i|^3)$ with $d_i$ distance to the
cuts (enlarge $\gamma<1$). The boundary terms use geometric averaging
and $|z|^3\le a|z|^2$. All other errors and even terms apart from $e_n$
cost at most $C[\mathsf T+\sum_i(|z_i|^2+W|z_i|^4)]$, of order
$O_{L^p}(\mathsf T)$ with bounded exponential moments since
$\E[(|z|^2+W|z|^4)e^{Ca^2W|z|^2}]=O(W^{-1})$ per free step on the chart.

Thus $\|J_\zeta\|_p=O(\sqrt{\mathsf T})$ with bounded prescribed
exponential moments. Inversion at the pin commutes with filtering
and negates the exact cubic up to conjugation, so its integral on
the intrinsic chart is zero. Taylor's inequality
$|e^J-1-J|\le |J|^2e^{|J|}/2$ and the returns $1+O(\mathsf T)$
prove both short-time claims. Changing fixed small cutoffs costs
exponentially little by Steps~1--2 and H\"older.

\emph{Step 5. Averages and endpoint conditioning.}
With stationary Gaussian inputs $V$ has spectrum $h_q^{-1}$ by
\eqref{eq:nb-hq}. Restoring the past costs $O_{L^p}(\gamma^j)$ at
distance $j$ from a cut. Thus Step~4 replaces local polynomial sums
divided by $W$ by their Gaussian means up to $O_{L^p}(\sqrt n/W)$,
including $O(n/W^2+1/W)$ for the moment and boundary errors.
In particular the two even brackets of~\eqref{eq:bridgelikelihood}
have equal Gaussian means and opposite signs. More generally for
independent copies $w=(V,-i\widetilde V)$ has the law of $(iw_2,iw_1)$,
so for a homogeneous polynomial of degree $j$ and exchange parity $\sigma$,
\begin{equation}\label{eq:pair-rule}
 \E f_j(w)=i^j\sigma\,\E f_j(w).
\end{equation}
For quadratic averages with geometric lags one may periodize and
remove the constant mode at cost $o(1)$ by covariance decay and the
$O(1/n)$ change per scaled covariance. Thus testing periodic
differences suffices in Section~\ref{iv:center}.

For moving frames run both halves from the pin, reversing the second
by heat symmetry, which reverses lags and negates transported steps.
The bridge bound then needs no invariance. Generate the free steps
in any smooth isometric frame by isotropy. On compact sets transport
over fixed lags tends uniformly to the identity in this frame as
the maximal step vanishes. Truncate the geometric tails first.
For continuous frame changes or coefficients with tight moduli of
continuity, freeze on a mesh and refine. The error is bounded by
the modulus times a tight absolute empirical moment and the covariance
is scalar. Remove the height cutoff by Step~1.

\emph{Why the cubics cancel.}
Suppose $\mathsf T\to\mathsf T_0>0$. Divide each half into blocks
of $M$ to $2M$ steps. In $F$ make the shift cyclic within each
block in parallel frames, giving $F^{(M)}$. Each block trace is
independent of earlier frame choices since transport acts by
conjugation in the matrix frames. We have
\begin{equation}\label{eq:ip-gauss}
 \|F-F^{(M)}\|_2\le C\sqrt{n/(MW)} .
\end{equation}
Indeed at maximal lag $l$ only $O((1+l)n/M)$ sites change. The
odd monomials are centered under free motion, and Step~4 still
applies since cyclic shifts permute each block. Use minimizing
steps everywhere, ignoring the null cut locus.

For fixed $M$ take normal coordinates at each block start. Write
$u_i$ for successive coordinate differences and $r=\sum_i|u_i|$
within that block. The parallel steps satisfy $z_i=u_i+O_M(r^3)$
since geodesic symmetry negates both systems of coordinates and
the linearization is Euclidean.
For free motion the log density relative to independent $N(0,tI)$
increments $u_i$ is $O_M(t+r^2+r^4/t)$ by~\eqref{eq:stepkernel}
and the normal volume factors. Work on a small fixed ball depending
on $M$, losing exponentially small tails under either law.

Let $f$ be one block contribution to $F^{(M)}$ and $\phi$ its
characteristic function with Gaussian differences as steps. Under
that law the cubic is independent of the endpoint $\sum u_i$ since
the cyclic $D$ kills constants and Gaussian residuals are independent
of their mean. Thus, for fixed $\theta$, under free motion
\[
 \E\left|\E(e^{i\theta f}\mid\text{endpoint})-\phi(\theta)\right|
       =O_{M,\theta}(W^{-3/2}).
\]
Indeed test against any endpoint function bounded by one, extending
it boundedly outside the normal ball. Replacing
the steps costs $O_M(Wr^5)$ before averaging. The density error
multiplies the centered exponential of size $O_{M,\theta}(Wr^3+W^{-1/2})$.
Use $|e^x-1|\le |x|(1+e^x)$ and the Gaussian scale of $r$ under both laws.

The conditional law is unchanged on the bridge and Step~1 bounds
the averaged error there. Given all endpoints the blocks are
independent, so telescoping the product costs $O_M(nW^{-3/2})=o(1)$
even against bounded tests of the endpoints. Endpoint interpolation
recovers the paths in probability. The cubics of the Gaussian increments have
zero mean, third absolute moments $O_M(W^{-3/2})$ and total
variance $v_{M,n}=O(n/W)$ by coloring, identical for both fields.
Thus the two sums have joint characteristic function
$e^{-v_{M,n}(\theta_1^2+\theta_2^2)/2}+o(1)$ by Taylor expansion. Pass to a
subsequence where $v_{M,n}$ converges for each $M$, then let
$M\to\infty$ along a further limit of these variances. By
\eqref{eq:ip-gauss} the limiting cubics are independent centered
Gaussians of equal variance, independent of the paths.

Now $J_1+J_{-i}=-F_++iF_-+o_P(1)$ by the even cancellation,
$|e_n|\le C\gamma^n$ and Step~4. The two Gaussian exponential
moments multiply to one. Uniform integrability from Step~4 gives
the asserted limit on bounded continuous tests after restoring
\eqref{eq:nb-heat-ret}. For nonnegative tests the liminf with
absolute weights dominates the limit by the triangle inequality.
\end{proof}

\subsection{The same comparison on rings and arcs}\label{app:fixedrank-upper}
\label{gin-sec:kpos-transfer}\label{gin-sec:kpos-proof}

Let $\ell_i$ be the sum of absolute log singular values of $g_i$
on the cone and zero on the group. A step fails if its intrinsic
length exceeds the small fixed chart radius. On the cone let $V$
equal $\sum_{\rm failed}(1+\ell_i)$ plus the maximum number of
disjoint good intervals $[l,r)$ with
$\log\max(\|H_l^{-1}H_r\|,\|H_r^{-1}H_l\|)>1$.
Cutting at first crossings and failures gives $H_*\le e^{C(1+V)}$.
Set $V=0$ on the group. For intrinsic steps $u_i$ we have
\begin{equation}\label{eq:rough-V}
 V\le C\sum_{\rm good}|u_i|+\sum_{\rm failed}(1+\ell_i).
\end{equation}
Put $\epsilon=(nW)^{-1/2}$. For $\zeta=1,-i$ take the following
cost on intact pairs (two good steps in a common frame).
\[
 a_i^\zeta=\Re\{\zeta^{-2}(L_q-L_{q,1})(\zeta p_i,\zeta x_i)\}
       =Q_2(p_i,x_i)+\Re(\zeta)L_{q,3}(p_i,x_i)+O_4 .
\]
On every other pair take the sum of $\beta |u_j|^2$ for its good
members and $\beta_\delta(1+\ell_j)$ for its failed members.
Here $\beta>0$ is fixed independently of the chart radius $\delta$
and $\beta_\delta>0$ may depend on it.

\begin{lemma}[A common absolute bound]\label{gin-lem:globaltail}
Prescribe $m$ failed steps. Let $\mathcal D_\zeta$ denote the
density of $e^{-W\sum_i a_i^\zeta}$ times pinned invariant volume
in tangent units, restricted to this pattern, relative to the
probability below. For fixed $p\ge1$ and $K\ge0$, on a sufficiently
small chart,
\begin{equation}\label{eq:rough-cycle}
 \left\|\mathcal D_\zeta
  \exp\left\{K\left(V+\sum_{\rm failed}(1+\ell_i)
       +\sum_{\rm good}\big[(1+W\epsilon)|u_i|^2+W|u_i|^4\big]\right)\right\}
      \right\|_p\le C e^{-c Wm}.
\end{equation}
The reference is the heat bridge when $m=0$. On this regular chart the exponential weight alone also has
bounded fixed moments.
\end{lemma}
\begin{proof}
On a ring without failures use Lemma~\ref{lem:nb-bridges}.
By~\eqref{eq:sitecontraction} the step weights pass to the heat
steps at cost $1+O(W^{-1}+\epsilon)$ per free step by Step~4,
with $n\epsilon=O(1)$. Each counted interval has filtered
displacement greater than one, since the original displacement
exceeds two by the singular value formula and filtering moves
sites by at most $1/4$. Thus it contains an exit when recentering
at successive exits from balls of radius $1/3$. For free motion,
$j$ exits by time $v$ have probability at most
$e^{\lambda v}(\E e^{-\lambda\varsigma})^j$ by the strong Markov
property, with $\varsigma$ the first exit time. Take $\lambda$
large and split the bridge in halves, losing at most one interval
per cut. This also controls exits on free arcs.

For $m>0$ one failure pays for a loss $e^{O(\sqrt W)}$.
Pin after a failure, bound the closing penalty by its supremum
and use intrinsic steps for the $n-1$ free sites.
On each free failed step normalize invariant volume restricted
to failures with weight $e^{-W\beta_\delta(1+\ell_i)/2}$. Its
mass is at most $CW^{-d/2}e^{-c_\delta W}$ by compactness or
exponential volume growth. The unused penalties absorb all
failure weights in~\eqref{eq:rough-cycle}.

In parallel frames on good runs take the Gaussian $e^{-WP}$
normalized independently of these steps, extending the target
by zero off the chart. Here $P$ retains $Q_2$ on intact pairs
and the $\beta$ charges at run ends. Add dummy terms
$\sum_{\rm failed}|u_i|^2$ to $P$ and compare with the unconstrained
$P_\circ=\sum_iQ_2(u_{i-1},u_i)$. Both precisions are uniformly
elliptic by~\eqref{eq:paircost}, and only $O(m)$ rows change.
Thus only $O(m)$ relative eigenvalues differ from one and
\begin{equation}\label{eq:arc-precision}
 \int e^{-WP}\,du\le C^m\int e^{-WP_\circ}\,du .
\end{equation}
The tangent integral in metric units is the rightmost integral
times the density of $\sum_i u_i$ at zero, $(2\pi nt)^{-d/2}$
by the constant mode. Indeed eliminating the last step gives
unit Jacobian from pinned sites. Removing $m$ dummy integrals and
inserting $m-1$ failed masses thus costs at most
$C^m n^{d/2}e^{-c_\delta Wm}$ including the closing penalty.
Invariant volume constants cancel at the $n-1$ free sites.

Taylor expansion, the normal volume formula and~\eqref{eq:rough-V}
bound the remaining log cost by $C\sum_{\rm good}(|u_i|+W|u_i|^3)$
since $\epsilon\le W^{-1/2}$. Continue the cubic linearly in
the radius past $\delta$. The exponential stays convex, so by
Jensen we may add independent Gaussian noise to reach covariance
$CI/W$. The continued cubic is bounded by $3\delta |u_i|^2$.
For small $\delta$, $e^x-1\le xe^x$ and Gaussian scaling now give
a cost $1+C_p/\sqrt W$ per factor in the prescribed moment.
The loss $e^{C_p n/\sqrt W}$ is absorbed since $n=O(W)$.
\end{proof}

In particular, on the regular chart, for either the positive heat
reference or the normalized positive field, as $\mathsf h\to0$
\begin{equation}\label{gin-eq:k-positive-moments}
 \Bigl\|\max_i\bigl(\|H_i-I\|+\|H_i^{-1}-I\|\bigr)\Bigr\|_p+
 \|\sqrt W\theta_4\|_p=O_p(\sqrt{\mathsf h}),\qquad
 \E e^{A W\theta_4^2}\le C_A .
\end{equation}
Indeed the log eigenvalues of $F_i$ are bounded in modulus by
twice the maximal distance from the pin, with Gaussian tails at
scale $\sqrt{\mathsf T}$ by Step~1. Cholesky factors and inverses
are smooth near $I$ and grow at most exponentially in this distance.
For $\theta_4$ use the exponential bound and
$\E W^2\sum_i|x_i|^4\le Cn$ by~\eqref{eq:sitecontraction}, with
the same estimate in every fixed $L^p$.

For the source-free integral the pointwise bound $\psi_i\ge(1-q)J_i$
proved in Lemma~\ref{lem:nb-taper} below and the Taylor expansion
at intact pairs give the hypotheses of~\eqref{eq:rough-cycle}.
The intrinsic cutoff is admissible by Step~4 above.
Summing over $m\ge1$ gives $O(e^{-cW})$ in tangent units, even with
fixed exponential weights in $V$ and $W\sum_{\rm good}|x_i|^4$
by~\eqref{eq:rough-V}. This proves finiteness independently of
the flag formula (for arbitrary $n$ one can just integrate the
coercive bound after cutting). Hence
$Z_q/Z_{\rm tan}(P,q)=1+O(\mathsf h)$ as $\mathsf h\to0$.

\section{The ordinary coordinates and the compact bridge}\label{gin-sec:kbr-ordinary}
Write $n=\mathsf L$, $\mathsf h=n/W$, $\epsilon=N^{-1/2}$, $d=k^2$ and
$\mathsf n=W-k$. We work throughout with
$0<\mathsf h\le\mathsf h_{\max}$ and with bounded offsets: moving $a$
to the mean of the arguments, we write
\[
 Z=aI+\epsilon D,\qquad\tr D=0,\qquad\|D\|\le C .
\]
This changes the center by $O(\epsilon)$ inside a slightly larger
compact bulk disk. We use
\begin{equation}\label{eq:recenter}
 q=|a|^2,\qquad r=1-q,\qquad q_0=|\det Z|^{2/k}=q+O(\epsilon^2).
\end{equation}
Indeed, for $|a|>2\epsilon\|D\|$ the linear term of
$\det(I+\epsilon D/a)$ vanishes because $\tr D=0$, and otherwise both
$q$ and $q_0$ are $O(\epsilon^2)$.

\emph{Polar variables.} In~\eqref{gin-eq:higher-dual} we replace each
Gaussian pair $(Q_i,Q_i^*)$ by $(R_iU_i,U_i^*)$, with independent Haar
unitaries $U_i$ and independent positive matrices $R_i$ of law
$d\mu_W(R)\propto e^{-W\tr R}\one_{R>0}\,dR$. This does not change the
expectation of any polynomial. Indeed, the polar decomposition of the
Gaussian matrix is $Q=R^{1/2}U$ with $R=QQ^*$ of law $\mu_W$ and $U$
Haar and independent~\cite{forrester}, so
$(Q,Q^*)=(R^{1/2}U,U^*R^{1/2})$. At fixed $R$, the average over $U$ of a
polynomial in $(R^{1/2}R^sU,\,U^*R^{-s}R^{1/2})$ is entire in $s$ and
constant for $s\in i\mathbb R$, where $R^s$ is unitary; hence it is
constant, and $s=1/2$ gives the claim.

Put
\[
 \gamma_i=U_i^*U_{i+1},\quad
 \Psi_i=(PU)_i^*,\quad
 \Gamma_i=\Psi_iU_i=(\gamma_{i-1}+I+\gamma_i^*)/3,\quad
 \Xi_i=Z\Psi_i^{-1} Z^*U_i^* .
\]
(In this part $\Gamma_i$ has no relation to the total weight of
Part~\ref{part:poisson}.) By~\eqref{gin-eq:sp-def} the ordinary
coordinates contribute $\prod_if_i^{\mathsf n}$, where the Schur
complement formula gives
\begin{equation}\label{gin-eq:kbr-site}
 f_i=\det\begin{pmatrix}Z&-R_iU_i\\\Psi_i&Z^*\end{pmatrix}
 =\det\Psi_i\det(R_iU_i+Z\Psi_i^{-1}Z^*)
 =\det\Gamma_i\det(R_i+\Xi_i).
\end{equation}
The first expression is defined also for singular $\Psi_i$. The
remaining factor $B_{\rm sp}$ has degree at most $d$ in each $R_i$,
because $R_i$ enters a block of rank at most $d$.

\begin{lemma}[A single radial law]\label{gin-lem:radial}
Let $\Sigma=GG^*/W$ for a standard complex $k\times W$ Gaussian $G$.
Its law is $\det(R)^{\mathsf n}d\mu_W(R)/m_{\mathsf n}$, where
\begin{equation}\label{gin-eq:kbr-mn}
 m_{\mathsf n}=W^{-k\mathsf n}\prod_{j=0}^{k-1}\frac{(W-k+j)!}{j!} .
\end{equation}
Fix a small $\delta>0$ and write $D_\delta=\{\|\Sigma-I\|\le\delta\}$,
$v=\|\gamma_{i-1}-I\|_{\HS}^2+\|\gamma_i-I\|_{\HS}^2$.
For each pair choose a shift $B_i$, a scalar $b_i$ and
a complex weight $\vartheta_i$ supported on $D_\delta$ such that, for every
holomorphic polynomial $p$ in the matrix entries of degree at most $d$,
\begin{equation}\label{gin-eq:kbr-replace}
 \int p(R)f_i(R)^{\mathsf n}d\mu_W(R)
 =m_{\mathsf n} b_i\,\E[\vartheta_i(\Sigma)p(\Sigma-B_i)] .
\end{equation}
For intact pairs in a sufficiently small angular chart,
$B_i=\Xi_i$, $b_i=(\det\Gamma_i)^{\mathsf n}e^{W\tr\Xi_i}$ and
$\vartheta_i=1+O(e^{-cW})$ on $D_\delta$. Otherwise $B_i=qI$,
$b_i=e^{kWq}$ and $\|\vartheta_i\|_\infty\le Ce^{-cWv}$.
\end{lemma}
\begin{proof}
The density is the complex Wishart formula~\cite{forrester}, and
\eqref{gin-eq:kbr-mn} follows by taking the $\mathsf n$th moment
of $\det R$, since $W^k\det R$ under $\mu_W$ is a product of
independent gamma variables of shapes $1,\ldots,k$ by QR.

It suffices to match monomials up to exponentially small errors.
Indeed in orthonormal Hermitian coordinates let $m$ list the monomials
through degree $d$ in $Y=\sqrt W(\Sigma-I)$ and let $D=\{|Y|\le1\}$.
Then $H=\E[\one_D mm^t]$ has uniformly bounded inverse. Indeed $Y$
converges by the central limit theorem to a full Gaussian
($\Var(g^*Ag)=\tr A^2$ for a standard column $g$ and Hermitian $A$),
so $H$ converges to a positive definite moment matrix on the ball.
A residual vector $a$ on this basis is represented exactly by
$\one_D m^tH^{-1}a$, bounded by $C|a|$ and supported in $D_\delta$
for large $W$. The change of basis from $R=\Sigma-B_i$ costs only
powers of $W$ since Hermitian coordinates extend complex-linearly
and the shifts are bounded.

For intact pairs put $E=\Xi_i-qI$ and
$h(S)=e^{-W\tr S}\det(S)^{\mathsf n}p(S-\Xi_i)$.
After division by $m_{\mathsf n} b_i$ compare
$\int_{S>qI}h(S+E)\,dS$ with $\int_{S>0}h(S)\,dS$, both in
Wishart units. Insert a smooth cutoff $\chi$ supported in both
domains and equal to one near $I$. For $\|E\|\le\eta$,
$|\det(S+tE)|\le\det(S+\eta I)$ for $0\le t\le1$ by singular
values. Thus the omitted terms cost at most $e^{2kW\eta}$ times
a polynomially weighted Wishart tail, exponentially small for
small $\eta$ by a fixed net and scalar gamma bounds. The same holds
for the derivative $-\int(\partial_E\chi)h(S+tE)\,dS$ of the
cutoff integral, by complex-linear extension of integration by
parts. Restricting the second integral to $D_\delta$ costs another
tail. Apply the moment correction to $\one_{D_\delta}$.

For a damaged pair put $q_1=\|Z\|^2$. In an eigenbasis of $R$
each coefficient of degree $k-j$ in $\det\Gamma_i\det(R+\Xi_i)$
has modulus at most $q_1^j\|\bigwedge^{k-j}\Psi_i\|$ by complementary
minors, also at singular $\Psi_i$ by continuity. Since
$\|\Psi_i\|\le1$ and $|\det\Psi_i|\le e^{-v/18}$ by the variance
identity for three unitaries,
\[
 |f_i|\le\det(R+q_1 I)-(1-e^{-v/18})\det R .
\]
After shifting by $q_1 I$ the first term to power $\mathsf n$
gives a restricted Wishart law times $m_{\mathsf n} e^{kWq_1}$.
On $R\ge(1-q_*)I/4$ the subtraction saves $e^{-cWv}$ in this
power, and the complement costs $O(e^{-cW})$ with any fixed
polynomial weight. In particular for all angles and fixed $p\ge0$,
$\int(1+\|R\|)^p|f_i|^{\mathsf n}d\mu_W\le C_p m_{\mathsf n}e^{kWq_1-cWv}$
since $v$ is bounded. On damaged pairs $v$ is also bounded below.
As $q_1-q=O(\epsilon)$,
this absorbs both the base change and the polynomial cost of
representing the moments, with a smaller $c$.
\end{proof}

\subsection{One action for both fields}\label{gin-sec:kbr-angular}
For either $X=F$ or $X=G=U^*$ write $S_X=PX$. On the regular chart set
\begin{equation}\label{eq:two-actions}
 \mathcal A(X;A)=\sum_i\left[\log\det(S_{X,i}X_i^{-1})
       +\tr(X_i A S_{X,i}^{-1} A^*)-kq\right].
\end{equation}
Thus $\mathcal A(F;aI)=G_q$. For $G$ we have $S_G=\Psi$ and
$\tr(G_i Z\Psi_i^{-1} Z^*)=\tr\Xi_i$. After radial translation
the two exponential weights together are
$\exp W[\mathcal A(G;Z)-\mathcal A(F;A)]$, leaving the factor
$\prod_i(\det\Gamma_i)^{-k}$ with $B_{\rm sp}$. We use local
logarithms, immaterial in the exponential since $W$ is integral.
Write $\gamma_i=e^{i\xi_i}$ with Hermitian $\xi_i$.

\emph{Scalar part.} The compact action is
$\sum_i L_q(-i\xi_{i-1},-i\xi_i)$ as in Lemma~\ref{lem:nb-bridges}.
The linear trace terms telescope, odd terms are imaginary, and
$2-q>|1-2q|$ gives coercivity in~\eqref{eq:paircost}. Also
$\sum_i\log\det\Gamma_i=O(\sum_i|\xi_i|^2)$.

\emph{Sources.} For $\tr C=0$ the change
$\delta_X(C)=W[\mathcal A(X;aI+\epsilon C)-\mathcal A(X;aI)]$
is, with $S=PX$ locally,
\begin{equation}\label{gin-eq:kbr-source}
 \delta_X(C)=W\epsilon\,\tr(a L_X C^*+\bar a\,\widetilde L_X C)
   +\frac1n\sum_i\tr(X_i C S_i^{-1}C^*),
 \qquad L_X=\sum_i(X_i S_i^{-1}-I),
\end{equation}
by expansion and $W\epsilon^2=1/n$; $\widetilde L_X$ reverses
the products. For any scalar weights $w_i$ supported at invertible
averages put $T_i=w_iS_i^{-1}$ there and zero elsewhere. Shifting
indices gives, also in reverse order,
\begin{equation}\label{eq:nb-weight-ibp}
 3\sum_i (X_i-S_i)T_i=\sum_i(X_i-X_{i+1})(T_i-T_{i+1}).
\end{equation}
This applies to the intact-pair indicator on the group and the
smooth weights below on the cone. At $w=1$ the first term of
$\delta_G(D)$ costs $CW\epsilon\sum_i|\xi_i|^2$, hence
$O_{L^p}(\sqrt{\mathsf h})$ with bounded exponential moments by
Lemma~\ref{gin-lem:globaltail}. The average is bounded and equals
$\tr(U_1^*DU_1D^*)+O_{L^p}(\sqrt{\mathsf h})$ by the maximal bound.

\section{Exchange and the forward recurrence}\label{gin-sec:kbulk-special}
At nonzero offsets the two actions exchange with opposite signs.
We show that the accompanying determinant is invariant, then extract
its one nonlocal operation. Write
\[
 A=aI+C,\quad C=\epsilon D+T,\quad Z=aI+\epsilon D,\qquad
 \mathcal Q=\sum_i\tr(C^*F_i C S_i^{-1}),
\]
with $T$ strictly upper triangular. Use site diagonals
$F=HH^*,S=PF$ on the first tensor factor and $G=U^*,\Psi=PG$
on the second. Suppress identity factors and put
$B=Z-A=I\otimes Z-A\otimes I$, $M=(Z+A)/2$. Write $\iota$ for
constant extension, $\langle f\rangle=\iota^* f/n$ and
$\nabla v_i=v_{i+1}-v_i$.

\subsection{Exchange with sources}\label{sec:exchange}
Allow arbitrary independent $A,Z$. For a fixed insertion $\mathcal E$
on the tensor space set
\[
 Q=(FG)^{-1}+\mathcal E-F^{-1}Z\Psi^{-1}Z^*-G^{-1}AS^{-1}A^* .
\]
The translated radial variables give $\mathcal E=F^{-1}(\Sigma-I)G^{-1}$,
hence $Q=F^{-1}RG^{-1}-G^{-1}AS^{-1}A^*$ with $R=\Sigma-\Xi$.
Consider the form
\begin{equation}\label{eq:three-field}
 \begin{aligned}
 \mathcal H[x,v,w]&=x^*Qx+x^*(Bv-Mw)-(Bv-Mw)^*x\\
  &\quad+\sum_{ij}P_{ij}\,c_{ij}^*F_jG_i c_{ij},\qquad
 c_{ij}=v_j-v_i-(w_i+w_j)/2 .
 \end{aligned}
\end{equation}
Take $x,v$ of mean zero and $w$ unrestricted, using orthonormal
coordinates. Define the local form $\mathcal H_{\rm loc}$ by
dropping $Bv$ in both places, freeing $x$ and replacing
$v_{i+1}-v_i$ by an unrestricted edge variable $t_i$ (and reverse
differences by $-t_i$). In particular $c_{ii}=-w_i$.

\begin{lemma}[Exchange at arbitrary offsets]\label{lem:full-swap}
Both determinants
\begin{equation}\label{eq:source-exchange}
 \mathfrak Z=\frac{\det\mathcal H}{\det S\det\Psi}
    = B_{\rm sp}\prod_i(\det\Gamma_i)^{-k},\qquad
 \mathfrak L=\frac{\det\mathcal H_{\rm loc}}{\det S\det\Psi}
\end{equation}
are invariant under $(F,A)\leftrightarrow(G,Z)$, identifying
tensor orders and holding $\mathcal E$ fixed. The middle expression
uses the physical ordering and normalized frame. The assertion is
algebraic and does not exchange the integration laws.
\end{lemma}
\begin{proof}
Interchange $i,j$ and negate $v$ or $t$ in~\eqref{eq:three-field}.
Since $P$ is symmetric, $B$ changes sign and $M$ is fixed, both
forms are preserved.

For the physical identity shift $v$ by $(w-\iota\langle w\rangle)/2$.
Then $c_{ij}=v_j-v_i-w_i$ and the source becomes $Bv-Aw$
modulo constants. The $w,w$ and $w,v$ blocks are $GS,GS-GPF$.
Eliminating $w$ extracts $\det(GS)$ and gives on the mean-zero slots
\begin{equation}\label{eq:flat-schur}
 \mathcal M=\begin{pmatrix}
 F^{-1}RG^{-1}&Z-AS^{-1}PF\\
 -Z^*+FPS^{-1}A^*&F\Psi-FPGS^{-1}PF
 \end{pmatrix}.
\end{equation}
Indeed this compression has determinant $B_{\rm sp}$ for any $R$,
even at singular $\Psi$. To see it, exchange the block columns
in~\eqref{gin-eq:sp-def} and negate the new first one. Before
compression the regression blocks of Section~\ref{gin-sec:higher-dual}
give $\diag(H^*,H^{-1})\mathcal M\diag(H,H^{-*})$.
Border both slots by $H^*e$, $e=\iota/\sqrt n$, and their adjoints
with zero corner. This gives the required compression with sign
$(-1)^{2d}=1$. Removing the diagonal factors costs determinant one
and leaves borders $e,Fe$. Once the first slot is centered the
second constant row and column vanish internally (their couplings
are $-B^*e^*,eB$). Expansion there uses only $e^*Fe=I$.
Finally $\det(G\Psi^{-1})=\prod_i(\det\Gamma_i)^{-k}$.
\end{proof}

For the polynomial keep $R$ fixed and scale $C,\epsilon D$ and their
adjoints by $\omega$. The physical matching of $\mathcal E$ is at
$\omega=1$. No division by the singular Schur source $B$ is needed.

\subsection{One forward sum}\label{gin-sec:sp-scalar}
Let $(Jf)_i=\sum_{e<i}f_e$ and set
\[
 \Omega=\begin{pmatrix}0&B\\ B^*&0\end{pmatrix},\qquad
 X_i=\diag(H_i^*,U_iH_i^{-1}),\quad Y_i=\diag(H_iU_i^*,H_i^{-*}).
\]
Use these maps sitewise on $\C^{2d}$, with $B$ at marker one.
\begin{lemma}[Site and edge factorization]\label{gin-lem:sp-edge}
Set $(Lt)_i=S_i^{-1}(F_{i-1}t_{i-1}-F_{i+1}t_i)/3$,
$\Theta=H^*LH^{-*}$ and $K=\sum_i K_i\otimes G_i$, where $K_i$
acts on edges $i-1,i$ by
\[
 K_i[s,t]=\tfrac13(s^*F_{i-1}s+t^*F_{i+1}t)
 -\tfrac19(-F_{i-1}s+F_{i+1}t)^* S_i^{-1}(-F_{i-1}s+F_{i+1}t).
\]
Define the cyclic tridiagonal matrices $D_n,L_n$ by
\[
 D_n+\omega L_n=X
 \begin{pmatrix}
 F^{-1}RG^{-1}&(aI+\omega C)L\\
 \omega B^*-L^*(\bar a I+\omega C^*)&K
 \end{pmatrix}Y .
\]

For every complex marker $\omega$ multiplying both source blocks
(the integral uses $\omega=1$),
\begin{equation}\label{eq:border}
 \frac{B_{\rm sp}(\omega)}{n^{2d}}
 =\det\begin{pmatrix}
 D_n+\omega L_n+\omega X\Omega JY&X\iota\\
 \langle Y\,\cdot\,\rangle&0
 \end{pmatrix}.
\end{equation}
Thus the only nonlocal operation is the recurrence
\begin{equation}\label{eq:nb-Vol}
 h_1=0,\qquad h_{i+1}=h_i+Y_i f_i.
\end{equation}
The top rows use $\omega X_i\Omega h_i$, and the last row reads $h_{n+1}/n$.
\end{lemma}
\begin{proof}
The off-diagonals of~\eqref{eq:flat-schur} are $\omega B+(aI+\omega C)L\nabla$
and its negative adjoint for real $\omega$. The bottom block is
$\nabla^*K\nabla$: subtract $v_i$ in the three-point variance at
$i$, leaving the triple $(-s,0,t)$ of edge differences with weights
$F_{i-1},F_i,F_{i+1}$ divided by three. Eliminating its mean gives $K_i$.

On mean-zero vectors $\nabla$ has determinant modulus $n^d$ by
Fourier modes and inverse $J$ modulo constants. Extract $\nabla$
on both sides and use $-J^*=J+I-\iota\iota^*$ for the lower left.
Border by $\iota/\sqrt n$ and its adjoint, apply $X,Y$ of reciprocal
determinants and rescale the borders. This gives~\eqref{eq:border}
and hence its polynomial continuation.
\end{proof}

In $\mathcal H_{\rm loc}$ shift $t$ by $\nabla w/2$. The $w,t$
block is $GS L$, and eliminating $w$ again gives $K$. Thus

\begin{equation}\label{eq:midpoint}
 \mathfrak L=\det D_{\rm mid}\,\det(G\Psi^{-1}),\qquad
 D_{\rm mid}=X\begin{pmatrix}
 Q+M(GS)^{-1}M^*&ML\\-L^*M^*&K
 \end{pmatrix}Y .
\end{equation}
In particular at $A=Z=aI$, $\mathcal E=0$ we have $D_{\rm mid}=D_n$,
so
\begin{equation}\label{eq:field-exchange}
 \mathcal Z(F,G)=\det D_n\,\det(G\Psi^{-1})=\mathcal Z(G,F).
\end{equation}
The form~\eqref{eq:three-field} gives the analytic extension near
$I$ directly. In the eliminated formula $L^*$ means the adjoint
for positive $F$, then its analytic continuation, with no conjugation
of the continued field.

\begin{lemma}[The local inverse]\label{gin-lem:sp-local}
At $F_i=I$, equal $U_i$, $Z=aI$ and $R_i=rI$,
\[
 D_n^0=\begin{pmatrix}rI&a\Theta_0\\-\bar a\Theta_0^*&K_0\end{pmatrix}
 \otimes I_d,\quad
 (\Theta_0t)_i=(t_{i-1}-t_i)/3,\quad
 (K_0t)_i=(4t_i+t_{i-1}+t_{i+1})/9 ,
\]
and with $\lambda=1/r$, $\mu=3/2$,
\[
 n^{2d}(\lambda\mu)^d\det D_n^0=\Delta_q^d .
\]
On the regular chart, with $R_i=\Sigma_i-\Xi_i$ as
in~\eqref{gin-eq:kbr-replace}, let $\sigma_i=\Sigma_i-I$,
$y_i=\log(U_{i+1}U_i^*)$ and $u_i=|x_i|+|y_i|+\|\sigma_i\|$. There are
bounded real coefficients $c_1,c_2$ such that
\begin{align}
 |D_n^{-1}(i,j)|&\le C e^{-c\,\dist(i,j)},\nonumber\\
 \log\frac{\det D_n}{\det D_n^0}
 &=c_1\sum_i\tr\sigma_i+c_2\sum_i\tr y_i
                  +O\big(n\epsilon+\sum_i u_i^2\big).
 \label{eq:local-log}
\end{align}
\end{lemma}
\begin{proof}
\emph{The flat value.} At the flat point the formulas of
Lemma~\ref{gin-lem:sp-edge} give $\Theta_0$ and $K_0$, and
$R_i=\Sigma_i-\Xi_i$ has mean $I-qI=rI$. On constants $\Theta_0$
vanishes and $K_0=2/3$, so the inverse of $D_n^0$ on constants is
$\diag(\lambda,\mu)\otimes I_d$. On each other Fourier mode, with
eigenvalue $p$ of $P$, the original compressed
determinant~\eqref{gin-eq:sp-def} is $[r(1-p^2)+q(1-p)^2]^d
=[(1-p)(1+(1-2q)p)]^d$. The product over the modes is $\Delta_q^d$,
and~\eqref{eq:border} at the flat point gives the identity.

\emph{Decay of the inverse.} At the flat point the Schur complement of
the first block dominates $K_0\ge2I/9$, so $D_n^0$ is invertible with
bounded inverse. A common change of frame cancels, and the unitary
factors in $X,Y$ leave only the relative angles $\gamma_i$ when the
source is scalar. So the entries of $D_n$ are smooth local functions
of the small inputs $(x_i,y_i,\sigma_i)$, up to $O(\epsilon)$, and
invertibility persists on the chart. Expanding
$(D_n^*D_n)^{-1}$ geometrically about an upper spectral bound, the
term of order $l$ has bandwidth $O(l)$ and the tail is exponentially
small; this gives the decay.

\emph{The logarithm.} Expanding $\log\det$ to first order, the
remainder is bounded by the squared Hilbert--Schmidt norm of the
perturbation, which is $O(\sum_iu_i^2)$, plus $O(n\epsilon)$ from the
source. The linear term is a translation invariant linear functional
of the local inputs. Conjugation by diagonal matrices shows that it
does not depend on the shears, the diagonal logarithms of the $g_i$
telescope around the ring, and invariance under conjugation in the
flavor space leaves only the traces $\tr\sigma_i$ and $\tr y_i$. The
coefficients are real, by removing $\arg a$ and conjugating.

If some inputs fail, resetting them locally to their flat values
gives the same bounds for the corrected matrix $D_c$, with an extra
cost $C\sum_{\rm failed}\ell(g_i)$ for the missing diagonal
logarithms, where $\ell$ is the sum of the absolute logarithms of the
singular values.
\end{proof}

\subsection{Bounding the full source determinant}\label{gin-sec:sp-grades}
Write $D_n=D_c+\mathsf B$ as in Lemma~\ref{gin-lem:sp-local}.
Put
\[
 \mathcal B_{\rm err}=\prod_{j\in{\rm rowsupp}\,\mathsf B}
                  (1+\|\mathsf B_{j,\cdot}\|_2),\qquad
 m_i=\sqrt{\mathcal Q_i}+\epsilon\|D\|,\quad
 \kappa^2=n\sum_i m_i^2,
\]
where $\mathcal Q_i=\tr(C^*F_i C S_i^{-1})$.
Let $s_*$ count failed inputs and $V$ be the excursion count of
Lemma~\ref{gin-lem:globaltail}, including failed positive steps.

\begin{lemma}[Growth in the source]\label{gin-lem:sp-grades}
Put $M_*=\sum_i m_i\le\kappa$. For all $j\ge0$, including singular compressions,
\begin{equation}\label{eq:defect-grades}
 \frac{|[\omega^j]B_{\rm sp}(\omega)|}{n^{2d}|\det D_c|}
 \le \mathcal B_{\rm err}\, e^{C(1+s_*+V)}
           \frac{(CM_*)^j}{j!}.
\end{equation}
In particular the whole polynomial costs at most the same prefactor
times $\exp(C|\omega|\kappa)$ after normalization.
\end{lemma}
\begin{proof}
In~\eqref{eq:border} move $1/n$ to the upper border, right multiply
the interior columns by $D_c^{-1}$ and expand on the identity.
Of the surviving indices $I$ take $j$ rows $S$ from
$[L_n+X\Omega JY,0]$ and the rest from $[\mathsf B,X\iota/n]$.
Thus $f=D_c^{-1}u$ with $u$ supported on $I$.

Run~\eqref{eq:nb-Vol} only at distinct sites $i$ of $S$.
Use $(L_nf)_i+X_i\Omega Y_i h_i$ in the source rows there and append
\[
 h_i=Y_i^{-1}Y_l h_l+\sum_{l\le a<i}Y_i^{-1}Y_af_a
\]
for consecutive visits $l,i$, initially $l=1$ with the first term
omitted. This preserves the determinant by unit triangular elimination.
Divide each state equation by $\max_{l\le a\le i}\|Y_i^{-1}Y_a\|$.
Since $\|Y_i^{-1}Y_a\|=\max(\|H_i^{-1}H_a\|,\|H_a^{-1}H_i\|)$,
cutting the disjoint step intervals at failures and first crossings
bounds the product cost by $e^{C(j+V)}$.

Divide both borders by $H_*$, rows $\alpha\in I\setminus S$ by
$n^{-1}+\|\mathsf B_{\alpha,\cdot}\|_2$ and source rows at $i$ by
$e^{Ca_i}\widetilde m_i$, with $\widetilde m_i=m_{i-1}+m_i+m_{i+1}$
and $a_i$ the failed log lengths summed within two steps.
Indeed this last scale bounds $L_n$ and $X_i\Omega Y_i$ up to
constants by $F_i\le3S_i$ and
$\|H_i^*CH_i^{-*}\|_{\HS}\le\sqrt{\mathcal Q_i}\|S_i^{1/2}H_i^{-*}\|$.
Zero rows give zero.

Apply Hadamard by columns. State columns have bounded support,
and the $2d$ border columns have norms $O(\sqrt{|I|})$.
Interior columns have bounded absolute sum by~\eqref{eq:local-log},
since local rows are banded and each $f_a$ enters at most one state
equation. Thus the scaled determinant costs $C^{1+|I|}$. Now
$H_*\le e^{C(1+V)}$, $\sum a_i\le CV$ and summing over $I\setminus S$
costs $\prod_\alpha(1+C/n+C\|\mathsf B_{\alpha,\cdot}\|_2)
\le e^{C(1+s_*)}\mathcal B_{\rm err}$ by the $O(s_*)$ changed rows.
The products over $S$ sum to at most $(C\sum_i\widetilde m_i)^j/j!$.
\end{proof}

\section{Uniform integration of the flag}\label{sec:nb-rank-defects}
We now integrate~\eqref{gin-eq:flag} over the frame, the unitaries, the
radial variables and the strict entries $T$, and bound all terms other
than the leading one.

\emph{Units.} We measure integrals in units of
\[
 \mathcal N=m_{\mathsf n}^n Z_{B,0}Z_{U,0}(W)(\pi/N)^b ,
\]
the product of the radial masses~\eqref{gin-eq:kbr-mn}, the two tangent
volumes of Lemma~\ref{gin-lem:quadratic} and the Gaussian volume of the
strict entries at precision $N$. Let $C_{N,n,W,k}$ be the prefactor
of~\eqref{gin-eq:flag} including the Dirichlet normalizer. With
$\Gamma_k(v)=\pi^b\prod_{j=1}^k(v-j)!$ and $\mathsf A_k=\Gamma_k(k)$,
the two tangent constants multiply to
$n^d(\mathsf A_kW^{-d})^{n-1}$, and
$m_{\mathsf n}=W^{-k(W-k)}\Gamma_k(W)/\mathsf A_k$. Hence, exactly,
\begin{equation}\label{eq:tangent-exact}
 C_{N,n,W,k}\mathcal N=
 c_{N,k}(W/\pi)^{kN}\frac{\Gamma_k(N)}{\Gamma_k(W)^n}\mathcal N
 =\frac{N^{k+b}}{\pi^k\prod_{j=0}^{k-1}j!}.
\end{equation}
The two factors $\Delta_q^{-d/2}$ of the tangent volumes cancel the
factor $\Delta_q^d$ of the flat special determinant
(Lemma~\ref{gin-lem:sp-local}), and the factors $e^{\pm kNq}$ of the
frame integral and of~\eqref{gin-eq:kbr-replace} cancel as well.

\emph{Defects.} Record only failed positive and angular steps.
Lemma~\ref{gin-lem:radial} has already incorporated all radial
errors into one product law. Degree refers to the marker in~\eqref{eq:border}.

\begin{lemma}[Absolute degree bound]\label{revf:grades}
Uniformly for $0<\mathsf h\le\mathsf h_{\max}$ and bounded offsets, the
integral over the regular chart of the absolute value of the term of
degree $j$ is, in the units $\mathcal N$, at most
\begin{equation}\label{eq:degree}
 \mathsf a_j=C^{j+1}\mathsf h^{j/2}\Gamma(1+j/2)/j! .
\end{equation}
For $s_*\ge1$ prescribed defects there is an additional factor
$Ce^{-cW s_*}$. The bounds allow any fixed extra power of
$H_*$, with adjusted constants. On the regular chart one may
restrict to bounded heights and bounded $\sqrt N\,T$, at a cost that
vanishes uniformly as the cutoffs increase.
\end{lemma}
The proof is given after Lemma~\ref{lem:nb-taper}, which supplies the
Gaussian weight in $T$ and the penalty for failed positive steps.

\subsection{The positive action near a defect}
Put $\mathcal Q_i=\tr(C^*F_i C S_i^{-1})$, so that
$\mathcal Q=\sum_i\mathcal Q_i$, and
\[
 G_i=\log\det S_i-\log\det F_i,\qquad v_i=(P-I)(\log\det F)_i,\qquad
 J_i=G_i-v_i .
\]
Here $v_i$ is a scalar with $\sum_iv_i=0$; it is the linear part of
$G_i$, so $J_i$ starts at second order. The exponent
of~\eqref{gin-eq:flag} at $A=aI+C$ and the scalar action, each with
the linear term subtracted, are $W\sum_i\psi_i^+$ and
$W\sum_i\psi_i$ with
\[
 \psi_i^+=G_i+\tr(A^* F_i A S_i^{-1})-kq_0-(1-q_0)v_i,\qquad
 \psi_i=G_i+q\tr(F_i S_i^{-1}-I)-(1-q)v_i .
\]
In particular $\sum_i\psi_i=G_q$.

\begin{lemma}[Local coercivity]\label{lem:nb-taper}
For fixed bulk margin there are $\eta,c,K>0$ independent of
the chart such that on the entire configuration space
\begin{equation}\label{eq:nb-taper}
 \sum_i\psi_i^+\ge \eta\mathcal Q+
 \sum_i\max\{cJ_i,\ \psi_i-KJ_i^2\}-O(W^{-1}).
\end{equation}
In particular we retain the full scalar action with a quartic
error at every intact pair, and a fixed coercive bound elsewhere.
\end{lemma}
\begin{proof}
Write $d(B)=\tr(B-I)-\log\det B$ and $B_{ij}=S_i^{-1/2}F_jS_i^{-1/2}$
for $|i-j|\le1$ cyclically. Since $\sum_jB_{ij}=3I$,
\[
 3J_i=\sum_j d(B_{ij}),\qquad \psi_i=(1-q)J_i+q\,d(B_{ii}).
\]
For $e^x\le3$, $d(e^x)\asymp\min(x^2,|x|)$. Thus $\|B_{ij}-I\|\le C\sqrt{J_i}$ and comparison with
$B_{ii}$ controls the neighboring log singular values by
$C(\sqrt{J_i}+J_i)$. This pays the damaged costs in
Lemma~\ref{gin-lem:globaltail}. Locally the reverse quadratic bound
follows by Taylor.
For $B=S_i^{-1/2}A^*F_iAS_i^{-1/2}$ use
$\det B=q_0^k e^{-G_i}$ to obtain $\psi_i^+=(1-q_0)J_i+q_0d(B/q_0)$, with the last term $\tr B$ at $q_0=0$. Also
\[
 \psi_i^+-\psi_i=\mathcal Q_i+
 2\Re\{a\tr[C^*(F_i S_i^{-1}-I)]\}+(q-q_0)(k-v_i).
\]
The trace is $O(\sqrt{\mathcal Q_iJ_i})$. For small $J_i$
use $\|B_{ii}-I\|\le C\sqrt{J_i}$ and
$\|S_i^{1/2}CS_i^{-1/2}\|_{\HS}\le C\sqrt{\mathcal Q_i}$.
Otherwise use $\tr C=0$ and $B_{ii}\le3I$. Since
$|v_i|\le C(1+J_i)$, a small fraction of this expansion together
with the entropy bound and~\eqref{eq:recenter} gives
\begin{equation}\label{eq:taperpointwise}
 \psi_i^+\ge c_0(J_i+\mathcal Q_i)-C'\epsilon^2 .
\end{equation}

To keep the full scalar action use the expansion with weight
$w_i=[\alpha\log(J_*/J_i)]_0^1$ ($w_i=1$ at zero) and
\eqref{eq:taperpointwise} otherwise. Apply~\eqref{eq:nb-weight-ibp}
to the weighted trace. On an edge with $u=J_i\le v=J_j$ and $w_i>0$,
in the frame $S_i$ the first difference costs $C\sqrt u$ and the
second $C(w_i-w_j+w_j\sqrt v)$ by the same entropy bounds, comparing
the frames through $F_i$ when $w_j>0$. After reserving a small
fraction of $\mathcal Q_i$ for Young's inequality, the loss is at most
\[
 C u[(w_i-w_j)^2+w_j^2v]\le C\alpha(1-w_j)v+Cv^2\one_{v<J_*}
\]
since $w_i-w_j\le\min(1-w_j,\alpha\log(v/u))$. Choose $\alpha$
small to absorb the first term at $j$, then $J_*$ small to retain
$cJ_j$ after both incident edges. Below $J_*e^{-1/\alpha}$ the loss
at $j$ is only $O(J_j^2)$, and above it $\psi_j-KJ_j^2\le0$ for
large fixed $K$. Finally $n\epsilon^2=1/W$.
\end{proof}

\subsection{One envelope for all defect patterns}\label{sec:source-growth}

For a pattern $\mathcal P$ of $s_*$ failed steps use the two
references of Lemma~\ref{gin-lem:globaltail}, independent Wisharts
at all sites and the independent variable $t_0=\sqrt N\,T$ with
density $p(t_0)=c_b(1+\|t_0\|_{\HS}^2)^{-b-1}$ (unit mass for $b=0$).
Write $\PP_{\mathcal P}$ for this law, restoring the Haar origin,
and $I_{\mathcal P}(\omega)=\sum_j I_{\mathcal P,j}\omega^j$ for
the density in units $\mathcal N$, zero off the pattern.
Use $\PP_0,I,I_j$ for the empty pattern.

Fix $1\le p<\infty$ and $A\ge0$. On a sufficiently small chart
there is a single $Y\ge0$, independent of $j$, such that
\begin{equation}\label{eq:rough-all}
 (1+H_*+\|t_0\|_{\HS})^A e^{\eta W\mathcal Q}|I_{\mathcal P,j}|
 \le Y\,\mathsf a_j,\qquad
 \|Y\|_{L^p(\PP_{\mathcal P})}\le Ce^{-cWs_*}.
\end{equation}
In particular, for $R\ge0$,
\begin{equation}\label{eq:ip-all}
 \left\|(1+H_*+\|t_0\|_{\HS})^A e^{\eta W\mathcal Q}
     \sum_j R^j |I_{\mathcal P,j}|\right\|_{L^p(\PP_{\mathcal P})}
 \le C e^{C\mathsf h R^2-cWs_*}.
\end{equation}
\begin{proof}
Use~\eqref{gin-eq:kbr-replace} coefficientwise, since the degree in
each $R_i$ is at most $d$ independently of the marker. Thus the same
weights work throughout, with bounded translated inputs. Pin both
fields at their cuts by Lemma~\ref{gin-lem:gauge} and Haar invariance.

Put $x=W\mathcal Q$, let $J$ index intact angular pairs and use
$u$ for the intrinsic steps of either field. All costs will fit in
\[
 L=V+\sum_{\rm failed}(1+\ell_i)+
 \sum_{\rm good}[(1+W\epsilon)|u_i|^2+W|u_i|^4]
 +\Big|\sum_{i\in J}\tr\sigma_i\Big|+\sum_{i\in J}\|\sigma_i\|_{\HS}^2 .
\]
For each fixed $K$, $Y_K=\mathcal D_1\mathcal D_{-i}
e^{K(1+L)}\prod_i\one_{D_\delta}(\Sigma_i)$ has the norm bound
in~\eqref{eq:rough-all} by~\eqref{eq:rough-cycle}. Indeed for the
two radial costs the gamma transform gives
$\E e^{\pm K\tr\sigma_i}=e^{\mp Kk}(1\mp K/W)^{-kW}=1+O_K(1/W)$,
and the truncated square has the same exponential bound by the
fixed-net tail $\PP(\|\sigma_i\|_{\HS}>v)\le Ce^{-cW\min(v^2,v)}$.
Apply H\"older and independence.

We claim for fixed large $K$ and small $\eta_0>0$ that
\[
 |I_{\mathcal P,j}|\le Y_K\,\frac{(C\kappa)^j}{j!}
                   \frac{e^{-\eta_0 x}}{p(t_0)}.
\]
Indeed the scalar exponentials and tangent factors cancel as in
\eqref{eq:tangent-exact}. On the cone~\eqref{eq:nb-taper} retains
$\eta_0 x$ and pays the damaged pairs, losing only $O(1+W\sum_{\rm good}|u_i|^4)$
in the log since $N|q-q_0|=O(1)$ and $J_i$ is quadratic on intact
pairs. On the group the damaged costs follow from
Lemma~\ref{gin-lem:radial} by chord comparison. On intact pairs take
real parts in~\eqref{gin-eq:kbr-source} and use~\eqref{eq:nb-weight-ibp}
with $w=\one_J$. Each interior product costs squared steps, each
boundary $O(1)$. Including $(\det\Gamma_i)^{-k}$ and the intact
radial corrections thus costs $O(1+L+W\epsilon m_U)$ in the log,
where $m_U$ counts failed angles. Spend half their penalty on
the boundary terms, choosing $\beta,\beta_\delta$ small in~\eqref{eq:rough-cycle}.

Finally reset failed inputs and rows touching damaged angles.
In~\eqref{eq:local-log} the angular trace is imaginary and the
missing diagonal logs cost $CV$. In~\eqref{eq:defect-grades},
$\log\mathcal B_{\rm err}\le C(s_*+V)$ since only $O(s_*)$ rows
change, $S_i\ge F_i/3$ bounds the normalized inverse and each
failed neighboring transfer occurs boundedly often. This proves
the claim.

Now $\kappa^2\le C\mathsf h(1+x)$, while $x\ge H_*^{-2}\|t_0\|_{\HS}^2$
by $S_i\le H_*^2I$, $\sum F_i=nI$ and orthogonality of diagonal
and strict entries. One third of the decay pays the polynomial
and $1/p(t_0)$ by increasing $K$, since $H_*\le e^{C(1+V)}$.
A second third bounds $(1+x)^{j/2}$ at cost $C^{j+1}\Gamma(1+j/2)$
by maximization, proving~\eqref{eq:rough-all}. For~\eqref{eq:ip-all}
instead sum the exponential $e^{CR\kappa}$ and complete the square.
\end{proof}

\emph{Joint tails.} Mix the laws with probabilities
$\pi_{\mathcal P}\propto(2n)^{-2s_*}$ and call the result $\PP$.
Then $e^{cWs_*/2}Y/\pi_{\mathcal P}$ has bounded $L^p(\PP)$ norm
by~\eqref{eq:rough-all}, since there are at most $\binom{2n}{s_*}$
patterns and $\log n=o(W)$. For $E\subset\{s_*\ge m,W\mathcal Q\ge u^2\}$,
H\"older at radius $2R+\mathsf h^{-1/2}$ gives, for $p>1$,
\begin{equation}\label{eq:joint-tail}
 \E_{\PP}\left[\one_E(1+H_*+\|t_0\|_{\HS})^A
   \sum_{j\ge l} \frac{R^j|I_{\mathcal P,j}|}{\pi_{\mathcal P}}\right]
 \le C\chi_R^l e^{C\mathsf h R^2-cWm/2-\eta u^2}\PP(E)^{1-1/p},
\end{equation}
where $\chi_R=R\sqrt{\mathsf h}/(1+2R\sqrt{\mathsf h})$ and
$\chi_R^0=1$. This proves Lemma~\ref{revf:grades}, including the
cutoffs by varying $A$. In particular~\eqref{eq:ip-all} gives
\begin{equation}\label{eq:flag-L2}
 \left\|(1+H_*+\|t_0\|_{\HS})^A\sum_j|I_j|\right\|_{L^2(\PP_0)}
 \le C_A .
\end{equation}

\emph{The common integrand.}
Let $t=\sqrt N\,T$, $A=D+t$ (so $C=\epsilon A$), and let
$D_n^\circ$ denote $D_n$ at scalar sources with $\Sigma$ fixed:
$R_i^\circ=\Sigma_i-q\Psi_i^{-1}G_i$. Only $D_n^0$ also flattens
the fields and sets $\Sigma=I$. Collecting~\eqref{gin-eq:flag},
\eqref{gin-eq:kbr-replace} and~\eqref{eq:tangent-exact} gives
\begin{equation}\label{eq:common-I}
 \begin{aligned}
 \pi^bp(t)I(\omega)&=\vartheta\,\Lambda_B\Lambda_U\,
                 \mathcal R_n(\omega)\mathcal J_n\,e^{\delta_G(D)-\delta_F(A)},\\
 \mathcal R_n(\omega)&=\frac{B_{\rm sp}(\omega)}
        {n^{2d}(\lambda\mu)^d\det D_n^\circ},\qquad
 \mathcal J_n=\frac{\det D_n^\circ}{\det D_n^0}\prod_i(\det\Gamma_i)^{-k}.
 \end{aligned}
\end{equation}
Here $\vartheta=\prod_i\vartheta_i$ equals $1+O(ne^{-cW})$ on the Wishart
cutoff and vanishes outside, $\Lambda_B,\Lambda_U$ are the bridge
densities and $\mathcal S_n=\delta_G(D)-\delta_F(A)$, with
$\delta_F(A)=W(\mathcal Q+\mathsf E)$,
$\mathsf E=2\Re\{a\tr(C^*L_F)\}$. At $\omega=1$,
$\mathcal R_n\mathcal J_n=\mathfrak Z/\Delta_q^d$
by~\eqref{eq:source-exchange}.

\emph{One count estimate for all bounded times.}
At a Palm point $z$ put $w=z+u/\sqrt N$ and
$G_N(u)=e^{-\sqrt N\bar z u}\det(X_\perp-w)/\det(X_\perp-z)$.
In $\nu(z)\E_z^{\rm Palm}|G_N(u)|^2$ the denominator cancels the
Jacobian in~\eqref{gin-eq:flag}. The rank-one calculation now uses
$q=|z|^2$ for the frame and $q'=|w|^2$ for the angles and radial law.
There are no strict entries. Taking $M_*=n|w-z|$ for the source
$B=(w-z)I$ in~\eqref{eq:defect-grades}, the preceding
proof bounds the absolute contribution at degree $j$ on each pattern by
\begin{equation}\label{eq:crit-scalar-degree}
 C^{j+1}e^{|u|^2+Cn|q'-q|-cWs_*}(n|w-z|)^j/j! .
\end{equation}
Indeed the scalar exponentials combine to $e^{|u|^2}$, and changing
the angular tangent factor and the translated base costs
$e^{Cn|q'-q|}$ by~\eqref{eq:nb-hq} and the bounded inverse of
Lemma~\ref{gin-lem:sp-local} along the segment (the log determinant
has derivative $O(n)$). The two scalar
likelihoods use their own parameters. Summing gives
$\nu(z)\E_z^{\rm Palm}|G_N(u)|^2\le C_R$ for $|u|\le R$, since
$n/\sqrt N=\sqrt{\mathsf h}$ is bounded.

Let $K$ count points in a microscopic disk of radius $r_0$.
At each such point $G_N(0)=1$ and at least $K-1$ zeros lie within
$2r_0$. Jensen's formula at $R=2r_0e^{b/2}$ gives
$e^{b(K-1)}\le\int |G_N(Re^{it})|^2\,dt/(2\pi)$.
Sum over the centers and integrate the preceding intensity bound
over the disk to obtain $\E K e^{b(K-1)}\le C_{b,r_0}$ for every
$b>0$, uniformly on compact bulk sets.

\section{The Ginibre limit and eigenvector equidistribution}\label{sec:ginibre-limits}
\subsection{Calibration and the short-time limit}\label{gin-sec:join}
Let $u=(u_1,\ldots,u_k)$ be bounded offsets and
$D=\diag(u_i)-k^{-1}\sum_iu_i$ after the recentering of
Section~\ref{gin-sec:kbr-ordinary}. We show that, as $\mathsf h\to0$,
\begin{equation}\label{gin-eq:assembled}
 \frac{J_{N,k}(a+u/\sqrt N)}{C_{N,n,W,k}\mathcal N}
 =e^{-\tr D^*D}\int_{\mathrm U(k)}e^{\tr(U^*DUD^*)}\,dU+O(\sqrt{\mathsf h}).
\end{equation}
\begin{proof}
Keep the eigenvector mark by working before integration. For
$t=\sqrt N\,T$ put $\mathcal S_0=\tr(U_1^*DU_1D^*)-\|D+t\|_{\HS}^2$
and $I_*=e^{\mathcal S_0}/(\pi^bp(t))$. For fixed $1\le p<\infty$
on a sufficiently small chart,
\begin{equation}\label{eq:flat-mark}
 \big\|\,|I(0)-I_*|+\sum_{j>0}|I_j|\,\big\|_{L^p(\PP_0)}
 \le C_p\sqrt{\mathsf h}.
\end{equation}
Positive degrees follow from~\eqref{eq:rough-all}. For degree zero
restrict to a small fixed tube about $H_i=I,U_i=U_1,\Sigma_i=I$.
The maximum deviation $M$ is $O_{L^p}(\sqrt{\mathsf h})$ for every
fixed $p$ by~\eqref{gin-eq:k-positive-moments}, the heat maximum
bound and $\E\sum_i\|\sigma_i\|^p\le C_p nW^{-p/2}$ for $p\ge2$.
Its complement therefore costs arbitrarily high powers of $\mathsf h$
by~\eqref{eq:ip-all}. The heat and radial cutoffs cost $O(e^{-cW})$
by the step and Wishart tails.

On the tube take logarithms in~\eqref{eq:common-I}. By~\eqref{eq:border},
\[
 \mathcal R_n(0)\mathcal J_n=
 \frac{\det D_n}{\det D_n^0}
 \frac{\det\langle YD_n^{-1}X\iota\rangle}{(\lambda\mu)^d}
 \prod_i(\det\Gamma_i)^{-k}.
\]
The middle ratio is $1+O(M+\epsilon)$ by the resolvent identity
at the constant path. The other two logs are $O_{L^p}(\sqrt{\mathsf h})$
by~\eqref{eq:local-log} and Section~\ref{gin-sec:kbr-angular},
since winding vanishes, $n\epsilon=\sqrt{\mathsf h}$, the centered
radial sum has this scale and the squares cost $O_{L^p}(\mathsf h)$.
Step~4 of Lemma~\ref{lem:nb-bridges} controls the bridge logs.
The source averages change by $O(M(1+\|t\|^2))$. By~\eqref{eq:nb-weight-ibp}
with $w=1$ the linear terms cost $CW\epsilon(1+\|t\|)\sum_i u_i^2$
in the notation of Lemma~\ref{gin-lem:sp-local}. Including
$\log\vartheta=O(ne^{-cW})$ gives
$\log(I(0)/I_*)/(1+\|t\|^2)=O_{L^{2p}}(\sqrt{\mathsf h})$.
Apply $|e^z-1|\le |z|(1+|e^z|)$ and~\eqref{eq:ip-all} at $2p$.
Integrate the strict Gaussian and the Haar origin, adding
$O(e^{-cW})$ for defects by~\eqref{eq:joint-tail}. This gives
\eqref{gin-eq:assembled}, whose limiting exponent is invariant
under scalar shifts of $D$.
\end{proof}

\emph{The limit.} Insert~\eqref{eq:tangent-exact}
in~\eqref{gin-eq:assembled}. By the shift invariance just noted,
take $D=\diag(u_1,\ldots,u_k)$ here. The Harish-Chandra--Itzykson--Zuber
identity~\cite{hc,iz} gives
\[
 |\mathcal V(u)|^2\int e^{\tr(U^*DUD^*)}\,dU
 =\Big(\prod_{j=0}^{k-1}j!\Big)\det[e^{u_i\bar u_j}] ;
\]
for this, clear the two Vandermonde determinants in the identity for
Hermitian arguments and continue the two diagonal arguments
separately from real values to $u$ and $\bar u$. Since
$|\mathcal V(a+u/\sqrt N)|^2=N^{-b}|\mathcal V(u)|^2$, this proves
\eqref{eq:gin-main-rho}, including the estimate for the divided
density at coinciding arguments.

\begin{lemma}[Thinning]\label{gin-lem:thinning}
Consider point processes on a bounded window, with counts $K_N$. If
all factorial densities converge in $L^1$ and
$2^m\limsup_N\E\binom{K_N}m\to0$ as $m\to\infty$, then the laws
converge in total variation.
\end{lemma}
\begin{proof}
Given the configuration, retain each point independently with
probability $t$ and let $\phi(t)$ be the conditional probability
of an event after thinning. Differentiating in the individual
retention probabilities, $\phi^{(j)}(t)/j!$ sums the expected
$j$-fold add-point differences over $j$-subsets, thinning the rest.
Each difference is bounded by $2^{j-1}$ for $j\ge1$. Thus Taylor at
zero to order $m-1$ has expected remainder bounded at one by
$2^{m-1}\E\binom{K_N}m$. The expected coefficients integrate the
differences at the empty configuration against the factorial densities
divided by $j!$, so are uniformly Cauchy over events.
\end{proof}
By the count estimate following~\eqref{eq:crit-scalar-degree},
$2^m\E\binom Km\le(3/4)^m\E4^K\to0$ uniformly. Thus
\eqref{eq:gin-main-rho} gives total variation convergence on windows
and hence vague convergence to Ginibre, whose factorial densities
determine its law by the same lemma and Hadamard's bound
$\E\binom Km\le(|\Omega|/\pi)^m/m!$ on $\Omega$.

\subsection{The rank-one bridge and equidistribution}
\begin{proof}[Proof of Theorem~\ref{wide} and Corollary~\ref{cor:wide-que}]
\emph{Step 1. The rank-one comparison.}
Put $\mathsf h=n/W$, $r=1-|z|^2$, $F_i=n\|v_{B_i}\|^2$ and
$\Phi=b_1 I+sS$ as in~\eqref{eq:nb-hq}, with cyclic backward
shift $S$. For a standard real Brownian bridge $B$ set
\[
 x=\Phi^{-1}\mathsf Y,\qquad
 \mathsf Y_i=\sqrt{3\mathsf h/(2r)}\,B((i-1)/n),\qquad
 F_i^0=ne^{x_i}/\sum_j e^{x_j}.
\]
For either eigenline law, as $\mathsf h\to0$,
\begin{equation}\label{eq:masscomparison}
 |\E_{\mathsf Q_z}f(F)-\E f(F^0)|
 \le C\sqrt{\mathsf h}\,\|f(F^0)\|_2+Ce^{-cW}\|f\|_\infty
\end{equation}
for bounded Borel $f$. Adjoint symmetry gives the left law.
Indeed insert $f$ in~\eqref{gin-eq:flag} at $k=1$, $A=D=0$
in the recentered notation of~\eqref{eq:common-I}. The derivation is fiberwise in the frame, so this mass
mark passes unchanged through the Gaussian and radial integrations. On the regular chart the cone in log coordinates
is the real line, the site map is $\Phi$ and the heat bridge is
exactly $\mathsf Y$. Undoing the pin and normalizing gives $F^0$,
since $\Phi$ preserves constants. Here $I_*=1$. Thus Cauchy--Schwarz
in~\eqref{eq:flat-mark} gives the first error and~\eqref{eq:joint-tail}
gives the second. For normalization the test $1$ gives
$1+O(\sqrt{\mathsf h})$, and $|\E f(F^0)|\le\|f(F^0)\|_2$.

\emph{Step 2. The range of the masses.}
For $\mathcal R_F=\max\log F_i-\min\log F_i$,
$\|\Phi^{-1}\|_{\infty\to\infty}\le(b_1-|s|)^{-1}$ and the bridge
maximum tail give $\PP(\mathcal R_{F^0}>u\sqrt{\mathsf h})\le Ce^{-cu^2}$.
Thus~\eqref{eq:masscomparison} gives the same bound plus $Ce^{-cW}$
for $F$. Since $\mathcal E(v)\le\min(n,e^{\mathcal R_F}-1)$, integrating up to $\log(1+n)$ bounds its $p$th moment by
$C_p\mathsf h^{p/2}\int_0^\infty u^{p-1}e^{p\sqrt{\mathsf h}u-cu^2}\,du+
Cn^pe^{-cW}=O_p(\mathsf h^{p/2})$.

\emph{Step 3. Quadratic forms.} Given the masses, and with a uniform
global phase, block invariance gives
$v_{B_i}=\sqrt{F_i/n}\,U_ie_1$ with independent Haar unitaries $U_i$.
Replacing every $F_i$ by one moves $v$ by at most $\mathcal E(v)$ in
norm, hence the quadratic form $v^*Av$ of a matrix with $\|A\|\le1$
by at most $2\mathcal E(v)$. The new form has mean $\tr A/N$ and is
$2/\sqrt n$-Lipschitz in the product Hilbert--Schmidt distance on
$\mathrm U(W)^n$, so its tails are $2e^{-cNt^2}$
by~\cite[Theorem~5.17]{meckes}. This gives~\eqref{eq:wide-que}.

\emph{Step 4. All eigenvectors.} Integrate the moment bounds of
Steps~2--3 over fixed microscopic disks, using~\eqref{eq:gin-main-rho}
to pass from intensities to maxima over the eigenvalues in the disk;
enlarging the disks captures any fixed number of nearest eigenvalues,
because Ginibre counts have variance at most their mean.
Explicitly, for a disk of rescaled radius $R$ the mean number of
violations of a bound $M\sqrt{\mathsf h}$ is at most
$C_{p,R}M^{-p}$ by the intensity identity (use $K_{\delta/2}$).
For the nearest $j$ points, add the probability of having fewer
than $j$ points in this disk. Its limsup is bounded by
$R^2/(R^2-j)^2$ for $R^2>j$ by window convergence. Choose $R$ first
and then $M$. For all bulk
eigenvectors at once, a union bound with polynomial tails, which
includes the $\mathrm{Beta}(1,W-1)$ tails of the squared coordinates
of a Haar vector, costs at most the total intensity $2N$ of left and
right eigenlines. Thus $\mathcal R_F\le C\sqrt{\mathsf h\log N}$ and
\[
 \|v\|_\infty^2\le Ce^{\mathcal R_F}\log N/N=N^{-1+o(1)}
\]
for all bulk eigenvectors, with the stated probability. If
$\mathsf h\log N\to0$, both errors in Step~3 are
$O(\sqrt{\mathsf h\log N})$ simultaneously for the given family of
matrices $A$.
\end{proof}

\part{The critical crossover in the bulk}\label{part:critical}
\emph{Guide to Part~\ref{part:critical}.}
The formulas of Part~\ref{part:ginibre} hold uniformly for bounded
$\mathsf h$. When $\mathsf h\to\tau>0$ the two fields no longer
become flat but converge to Brownian bridges of total time
$3\tau/(2r)$. The actions in~\eqref{eq:two-actions} change places
under exchange while the determinant~\eqref{eq:source-exchange}
is invariant. Section~\ref{iv:center} passes this identity to the
ODE and applies the Gaussian rule~\eqref{eq:pair-rule} to the
remaining local weight. Only a winding sign survives the local
comparison after radial averaging. At rank one this identifies the
mass profile explicitly.

Section~\ref{rev:windows} uses the common count estimate of
Section~\ref{sec:nb-rank-defects} to identify the window laws and
both endpoints.

\section{The limiting correlations}\label{iv:center}\label{sec:nb-transfer}
Write $r=1-|a|^2$ and $\mathsf T_0=3\tau/(2r)$. This is the limit of
the total time $\mathsf T=nt$ of~\eqref{eq:nb-hq}, and it is the
parameter $\mathsf T$ of Definition~\ref{def:crit} when $\tau$ is
replaced by $\tau/r$. By~\eqref{gin-eq:flag} the divided microscopic
density is $N^{-k-b}J_{N,k}$.
\begin{theorem}[Divided correlations at positive time]\label{thm:critical-hierarchy}
Suppose $a_N\to a$ with $|a|<1$ and $\mathsf L/W\to\tau\in(0,\infty)$.
For every fixed $k$, locally uniformly in the microscopic offsets
including collisions,
\[
  \frac{\pi^k\prod_{j=0}^{k-1}j!}{N^{k+k(k-1)/2}}\,
  J_{N,k}(a_N+x_1/\sqrt N,\ldots,a_N+x_k/\sqrt N)
       \ \longrightarrow\ C_{\tau/r,k}(x_1,\ldots,x_k).
\]
The integral defining the limit is absolutely convergent. At rank one
the same convergence holds with a bounded continuous test of the
interpolated right mass profile inserted on both sides. The
microscopic factorial densities in the limit are translation and
rotation invariant.
\end{theorem}
\emph{Invariance.} In Definition~\ref{def:crit}, adding a common scalar
to $D$ and $A$ does not change $M_1=I_k\otimes D-A\otimes I_k$, and it
does not change $\mathcal S$ because $\tr A=\tr D$. A rotation of the
offsets multiplies the strict entries by a phase and conjugates the
differential equation by a constant matrix. So we may recenter as
in~\eqref{eq:recenter} and assume $\tr D=\tr A=0$.

\subsection{From the forward sum to the ODE}\label{iv:center-det}
With the sources $a_N I+\epsilon A,a_N I+\epsilon D$ of
Definition~\ref{def:crit}, let $\mathcal B_n(\omega)$ use the step
paths and replace $\sqrt{\mathsf T}$ in the ODE by
$\omega n\epsilon\sqrt{\lambda\mu}$, $\lambda=(1-|a_N|^2)^{-1}$,
$\mu=3/2$. Uniformly for bounded heights, inverse heights, $A,D,\omega$
and $n\epsilon$, we claim for small $\delta$ that
\begin{equation}\label{eq:ratio-exchange}
 \mathcal R_n(\omega)=\mathcal B_n(\omega)+O(\delta),\qquad
 \delta=\epsilon+\max_i(\|F_{i+1}-F_i\|+\|G_{i+1}-G_i\|+\|\Sigma_i-I\|).
\end{equation}

Undo $X,Y$ in~\eqref{eq:border} and multiply on the left by
$R=Y(D_n^\circ)^{-1}X$. With $e=\iota/\sqrt n$,
$\Omega_1=\Omega/\epsilon$, $M_1=B/\epsilon$, this gives
\begin{equation}\label{eq:exact-recur}
 (\lambda\mu)^d\mathcal R_n(\omega)
 =\det\begin{pmatrix}I+\epsilon R(\omega\Omega_1J+V)&Re\\e^*&0\end{pmatrix},
\end{equation}
where $V_{22}=0$, $V_{12}=\omega A L$, $V_{21}=\omega(M_1^*-L^*A^*)$,
and
$V_{11}=-F^{-1}(\bar a_N D\Psi^{-1}+a_N\Psi^{-1}D^*
+\epsilon D\Psi^{-1}D^*)$ has no marker since the radial translation
preceded the expansion. By Lemma~\ref{gin-lem:sp-local},
\[
 R_{ij}=Y_i[(D_n^0)^{-1}]_{ij}X_i+O(\delta e^{-c\,\dist(i,j)}),\qquad
 T_i:=\sum_jR_{ij}=\diag(\lambda F_iG_i,\mu(F_iG_i)^{-1})+O(\delta).
\]
Indeed use the resolvent identity with the banded $O(\delta)$
perturbation and $\|X_j-X_i\|\le C\delta\,\dist(i,j)$, then sum
using the constant mode.

Put $T=\diag(T_i)$, so $Re=Te$. The interior block equals
\begin{equation}\label{eq:short-arc-split}
 P_*+\epsilon K_*,\qquad P_*=I+\epsilon\omega T\Omega_1J,\quad
 K_*=RV+\omega(R-T)\Omega_1J .
\end{equation}
Use the maximum block column sum norm. Each column of $J$ is an
interval indicator, so $\|K_*\|_1=O(1)$ by exponential decay and
\[
 \sum_i\|[(R-T)J]_{ij}\|
 \le C\sum_h e^{-c|h|}\sum_i|J_{i+h,j}-J_{ij}|
 \le 2C\sum_h |h|e^{-c|h|}.
\]
Take one shortest representative per shift. Freezing
$R,V$ at site $i$ and $\epsilon=0$ costs $O(\delta)$ per diagonal
block in $K_*$. The frozen off-diagonals of $R$ are scalar and
the upper left blocks are multiples of $F_iG_i$, so all frozen
traces vanish by cyclicity and $\tr A=\tr M_1=\tr D=0$.

Summing increasing chains bounds each block of $P_*^{-1}-I$ by
$C\epsilon(1+C\epsilon)^n=O(\epsilon)$. Thus $\|P_*^{-1}\|_1=O(1)$
and the trace series gives
$\log\det(P_*+\epsilon K_*)=\epsilon\tr K_*+O(n\epsilon^2)=O(\delta)$.
Here each diagonal block of $(P_*^{-1}-I)K_*$ is $O(\epsilon)$.
The inverse changes by $O(\epsilon)$ in column norm, hence also
between $e^*$ and $Te$ since $\|e^*\|_1\|Te\|_1=O(1)$.
The Schur complement has even size, so its sign drops out.
Forward substitution gives
\[
 e^*P_*^{-1}Te=\langle T_i\Phi_i\rangle,\qquad
 \Phi_1=I,\qquad \Phi_{i+1}=(I-\epsilon\omega\Omega_1T_i)\Phi_i .
\]
Replace $T_i$ by its leading term above at cost $O((1+n\epsilon)\delta)$
by telescoping. Conjugation by $\diag(\sqrt\lambda I_d,-\sqrt\mu I_d)$
then gives Euler's scheme, with factor $(\lambda\mu)^d$ in the
averaged determinant. The product and quadrature errors are
$O(n\epsilon^2+\epsilon)$ by the cellwise exponential expansion.
This proves~\eqref{eq:ratio-exchange} even at zeros of the limit.

Exchange fixes $\mathsf P,\mathsf Q$ after tensor identification,
negates $M_1$ and hence preserves $\mathcal B$ by conjugation with
$\diag(I_d,-I_d)$. It negates $\mathcal S$, reading $U$ as the
inverse of the second field.

\subsection{One local comparison}\label{revf:compact}
\emph{The winding sign.}
Set $y_i=-i\log(U_i^*U_{i+1})$, $m=\sum_i\tr y_i/(2\pi)$.
To read the angular trace coefficient of~\eqref{eq:local-log}
test constant formal increments $y_i=\alpha I$, without imposing
closure. Multiply the lower rows at each edge by $e^{i\alpha/2}$.
The lower left phases at its ends are now $e^{\pm i\alpha/2}$,
and the $K_j$ contribution in edge row $l$ has phase
$e^{i(l+1/2-j)\alpha}$ in local indices. The top diagonal is
$1-3q/(1+2\cos\alpha)$. Thus reversal of sites $l\mapsto-l$
and edges $l\mapsto-l-1$, with a minus sign on differences,
conjugates this matrix to its value at $-\alpha$. Its determinant
is even. Undoing the row phases gives the linear term
$-(ik/2)\sum_i\tr y_i=-i\pi km$. The first variation of
$\sum_i\log\det\Gamma_i$ telescopes.

\begin{proof}[Proof of Theorem~\ref{thm:critical-hierarchy}]
In~\eqref{eq:common-I} impose continuous cutoffs on $t=\sqrt N\,T$,
heights and inverse heights. Under $\PP_0$ the maximal steps and
Wishart deviations vanish in probability. Thus $\vartheta=1+o_P(1)$
and~\eqref{eq:ratio-exchange} replaces $\mathcal R_n$ by the ODE
determinant on the tight interpolated paths up to $o_P(1)$ uniformly on each
fixed marker disk. We show on these paths
\begin{equation}\label{eq:local-pair-limit}
 \mathcal S_n=\mathcal S+o_P(1),\qquad
 \mathcal J_n=(-1)^{km}L+o_P(1)
\end{equation}
for a mean-one factor $L$ independent of the bridges.

\emph{One quadratic average.}
Use Step~5 of Lemma~\ref{lem:nb-bridges} with the linear steps
$V_i$ in the $H_i$ frame for $F$ and $V_i=-iy_i$ for $G$.
Thus the linear parts of $X_{i+1}-X_i$ are $H_i V_i H_i^*$ and
$V_iG_i$ respectively. Include also $\sigma_i=\Sigma_i-I$. The local sum argument in Step~4 applies jointly since
$\sqrt W\sigma_i$ are independent centered inputs of bounded fixed
moments and identity covariance in Hermitian coordinates. Thus
only on-site radial squares contribute in the mean.

For the sources,~\eqref{eq:nb-weight-ibp} with $w=1$ gives $L_X$
as the sum, up to local conjugation, of
$-V_i(V_{i-1}+V_i+V_{i+1})/9$ plus summed cubes $o_P(1)$.
Indeed differentiation of $S_i^{-1}$ negates the averaged step
in that frame. Reverse products for $\widetilde L_X$. The Gaussian
means are scalar by unitary invariance, so freezing the conjugations
on a mesh and using tracelessness and $W\epsilon=O(1)$ removes the
linear source terms. The averages in~\eqref{gin-eq:kbr-source}
then give $\mathcal S$ by Riemann summation.

For $\log\mathcal J_n$, Lemma~\ref{gin-lem:sp-local} gives geometric
lags in the quadratic term and trace remainder
$O(\max_i u_i\sum_i u_i^2)=o_P(1)$. At $\Sigma=I$ the pure field
terms cancel in the average by~\eqref{eq:field-exchange} and
\eqref{eq:pair-rule}. Indeed for each Hermitian basis vector $H$
and periodic primitive $s_i$, test $F_i=e^{v s_i H}$ or
$G_i=e^{-iv s_i H}$ with the other field flat. Exchange replaces
$v$ by $-iv$, and the linear functional vanishes on nearby closed
paths by telescoping and zero winding. Thus the coordinate changes
add no quadratic drift. These tests suffice by independence of the
Gaussian components, which also kills the mixed field average.

Let $\mathsf g$ be the scalar diagonal entry of the upper left
block of $(D_n^0)^{-1}$, $\theta=k\mathsf g$. The radial insertion
has multiplicity $k$, so the remaining terms besides the winding are
\[
 \theta\sum_i\tr\sigma_i-\tfrac k2\mathsf g^2\sum_i\tr\sigma_i^2
 =\log L+o_P(1),\qquad
 L=e^{\theta\sum_i\tr\sigma_i+\theta kn}(1-\theta/W)^{kWn}.
\]
Use $\E\tr\sigma_i^2=k^2/W$ and expand the logarithm.
The gamma transform gives $\E L=1$ and bounded fixed moments.

\emph{Integration.}
On the cutoffs the replacements in~\eqref{eq:common-I} hold in
$L^1$ of the disk supremum by~\eqref{eq:ip-all} and the bridge
moment bounds, since the ODE determinant and $1/p(t)$ are bounded
there. Integrate out $L$ and apply Lemma~\ref{lem:nb-bridges}
to the continuous path test, including the locally constant winding
sign. The strict measure is $d^{2b}t/\pi^b$, and the return in
\eqref{eq:nb-heat-ret} is $\xi_k(\mathsf T_0)$ at $\tau/r$ since
$\mathsf T_0|\rho|^2/2=(\tau/r)k(k^2-1)/16$.
Use~\eqref{eq:tangent-exact} for the normalization.

By~\eqref{eq:joint-tail} nonempty patterns cost $O(e^{-cW})$ and
tails beyond cutoff $M$ cost $O_A(M^{-A})$. The latter estimate
passes to the absolute limiting integral by the same $L^1$
replacement on bounded shells, the absolute liminf of
Lemma~\ref{lem:nb-bridges} and exhaustion. This permits the bounded
profile test as well. The argument applies along every converging
sequence of offsets by ODE stability, giving local uniformity
through collisions. Take $\omega=1$.
\end{proof}

\emph{Convergence by degree.}
At fixed recentered offsets let $c_{n,j}$ integrate
$I_{\mathcal P,j}$ over all patterns with normalization~\eqref{eq:tangent-exact}.
Let $c_j$ be the coefficient of $\omega^j$ in Definition~\ref{def:crit}
at $\tau/r$ with only the ODE generator multiplied by $\omega$.
For every finite $R\ge0$, locally uniformly in the offsets,
\begin{equation}\label{eq:marked-limit}
 \sum_{j\ge0} R^j|c_{n,j}-c_j|\longrightarrow0,\qquad c_{2j+1}=0 ,
\end{equation}
and even
\begin{equation}\label{eq:odd-absolute}
 \sum_{\mathcal P}\E_{\PP_{\mathcal P}}
      \sum_{j\ {\rm odd}}R^j |I_{\mathcal P,j}|\longrightarrow0 .
\end{equation}
Indeed Cauchy's formula on $|\omega|=2R+1$ bounds either sum
by twice the corresponding supremum error. For the first use
uniform convergence there. For the second take the odd part
before integrating. Its supremum tends to zero in $L^1$ on
the regular cutoffs by the replacement above, since conjugation
by $\diag(I_d,-I_d)$ makes the ODE determinant even. Remove the
cutoffs and sum the other patterns by~\eqref{eq:joint-tail}.

\subsection{The marked profile}\label{sec:nb-scalar}
Interpolate $F_i=\mathsf L\|v_{B_i}\|^2$ periodically at the points
$(i-1)/\mathsf L$, under the one-point Palm law at $a_N$. Put
$q=|a|^2$ and
\[
  \mathsf T_0 = \frac{3\tau}{2(1 - q)}, \qquad
  k_{\mathsf T_0}(u) = \sum_{m\in\mathbb{Z}} e^{-2\pi^2 m^2 / \mathsf T_0} e^{2\pi i m u},
  \qquad \mathsf C(x,y) = \min(x,y) - xy.
\]
Thus $k_{\mathsf T_0}$ is the heat kernel on the circle of length one
at time $1/\mathsf T_0$, and $\mathsf C$ is the covariance of the
standard Brownian bridge.
\begin{theorem}\label{thm:nb-scalar}
As $\mathsf{L}/W \to \tau \in (0,\infty)$ and $a_N \to a$ with $|a| < 1$,
the rescaled one-point intensity satisfies
$N^{-1}\rho_N^{(1)}(a_N) \to 1/\pi$, and the right-eigenvector profile $F$
converges in distribution in $C[0,1]$ to $e^{Y}/\int_0^1 e^{Y}$, where
\[
  Y(x) = \sqrt{\mathsf T_0}\, B^{\rm br}(x)
  + \mathsf T_0\bigl[\mathsf C(x,s) - \mathsf C(x,t)\bigr].
\]
Here $B^{\rm br}$ is a standard real Brownian bridge and, independently,
$(s,t)$ has density $k_{\mathsf T_0}(t - s + 1/2)$ on $[0,1]^2$. Both
conclusions remain valid when $a_N$ is replaced by $a_N + x/\sqrt{N}$
with $x$ bounded.
\end{theorem}
\begin{proof}
Recenter at the marked point, so that $D=A=0$ and $M_1=0$. At rank one
the differential equation of Definition~\ref{def:crit} has the
solution $\Phi_{\rm ev}=I_2$, $\mathcal S=0$, and the two bridges are scalar:
$\log\mathsf Y=\mathsf y=\sqrt{\mathsf T_0}\,B^{\rm br}$ on the half line, and
$U=e^{i\theta}$ with
\[
 \theta(u)=\theta_0+\sqrt{\mathsf T_0}\,\widetilde B^{\rm br}(u)+2\pi mu ,
\]
where $\widetilde B^{\rm br}$ is an independent bridge and the
winding $m$ has probabilities proportional to
$e^{-2\pi^2m^2/\mathsf T_0}$, by lifting the bridge on the circle to
the line. With $\mathsf P=e^{\mathsf y-i\theta}/K$ and $\mathsf Q=Ke^{-\mathsf y+i\theta}$, where
$K=\int_0^1e^{\mathsf y}$, the border is
\begin{equation}\label{eq:nb-borders}
 \mathcal B=\int_0^1\!\!\int_0^1
 e^{\mathsf y(s)-\mathsf y(t)+i[\theta(t)-\theta(s)]}\,ds\,dt .
\end{equation}
The relative return of the compact bridge is
$\sum_me^{-2\pi^2m^2/\mathsf T_0}$, which cancels the normalization
of the law of $m$.

Insert a bounded continuous test of the profile $e^{\mathsf y}/\int e^{\mathsf y}$ and
fix $(s,t)$. By the Cameron--Martin formula the tilt $e^{\mathsf y(s)-\mathsf y(t)}$
shifts $\mathsf y$ by
$\mathsf T_0[\mathsf C(\cdot,s)-\mathsf C(\cdot,t)]$ and has the
normalizer $\exp(\mathsf T_0|t-s|(1-|t-s|)/2)$. The average of
$e^{i[\theta(t)-\theta(s)]}$ over $\widetilde B^{\rm br}$ is
$e^{2\pi im(t-s)}\exp(-\mathsf T_0|t-s|(1-|t-s|)/2)$, so the two
Gaussian factors cancel. The remaining sum over the winding, with
the sign $(-1)^m=e^{i\pi m}$, is
\[
 \sum_me^{-2\pi^2m^2/\mathsf T_0}e^{2\pi im(t-s+1/2)}
 =k_{\mathsf T_0}(t-s+1/2),
\]
a positive periodized Gaussian of integral one over $[0,1]^2$. This
gives the law of the profile, and with the test equal to one,
$C_{\tau/(1-q),1}=1$, that is, the intensity $1/\pi$.
\end{proof}

\section{Counting in a critical window}\label{rev:windows}
\begin{corollary}[Bulk window laws]\label{thm:nb-fixedrank}
For $a_N\to a$ in the open disk and $\mathsf L/W\to\tau>0$, the
microscopic process converges on every bounded Borel window in total
variation to $\mathcal X_{\tau/(1-|a|^2)}$.
\end{corollary}
\begin{proof}
Theorem~\ref{thm:critical-hierarchy} gives $L^1$ convergence of
all factorial densities on bounded windows. The count estimate
after~\eqref{eq:crit-scalar-degree} and Lemma~\ref{gin-lem:thinning}
apply exactly as at zero time. The limits on increasing disks are
consistent, simple and have the stated factorial densities by uniform
integrability. These determine the law since they determine the
exponential count moments by binomial expansion, hence the window
laws by thinning. This also transfers stationarity and isotropy.
\end{proof}

\begin{corollary}[Uniform interpolation]\label{cor:oneparameter}
Let $\mathcal X_0$ be the infinite Ginibre process and
$\mathcal X_\infty$ the Poisson process of intensity $1/\pi$.
Fix disjoint bounded rectangles $D_1,\ldots,D_p$ and write
$K(\xi)=(\xi(D_i))_{i=1}^p$. For $W\to\infty$ set
\[
 s_N(a)=\frac{N}{W^2(1-|a|^2)},\qquad
 \xi_N^a=\sum_j\delta_{\sqrt N(\lambda_j-a)}.
\]
The law of $K(\mathcal X_s)$ is continuous in $W_1$ on $[0,\infty]$,
and
\[
 \sup_{a\in K_\delta}W_1\!\left(
  \Law(K(\xi_N^a)),\Law(K(\mathcal X_{s_N(a)}))\right)\to0.
\]
On the range $s_N(a)\le\mathsf h_{\max}<\infty$ the corresponding
assertion holds in total variation for the point processes restricted
to any fixed bounded Borel window. No total variation assertion at
infinite time is needed.
\end{corollary}
\begin{proof}
Along any sequence with $a_N\to a\in K_\delta$ and $s_N(a_N)\to s$
the asserted matrix limits follow from Theorem~\ref{thm:gin-bulk},
Corollary~\ref{thm:nb-fixedrank} or Theorem~\ref{thm:bulkppp}
according as $s=0$, $0<s<\infty$ or $s=\infty$.
At finite times the one-point formulas supply convergence of first
moments, upgrading count convergence to $W_1$.

If $0<s_j<\infty$ tends to $s$, approximate each $\mathcal X_{s_j}$
at center zero by a ring with $W\ge j$ and $|\mathsf h-s_j|<1/j$,
within $1/j$ in both window total variation and count $W_1$.
Applying the preceding limits to this diagonal sequence gives
continuity in each claimed topology, including the endpoints where
applicable. The uniform assertions follow by taking a convergent
subsequence of $(a_N,s_N(a_N))$ from any putative counterexample.
\end{proof}

\section*{Use of AI tools}
The author used AI assistance for the Poisson range,
the spectral column comparison of Appendix~\ref{app:growing-density}, the positive expansion of the mixed discriminant, the paired bridges,
the scalar normalization, the determinant estimate, the rank-one bridge proof of equidistribution and the endpoints.
The joint Gaussian comparison, the estimate for the full source
determinant and the weighted bounds for its coefficients were
developed with AI assistance. This includes the local coercivity
estimate, the analytic comparison of the two bridges, the forward
recurrence, the cycle and open-arc comparisons, the exchange identity with
sources, the determinant bound by the forward recurrence, the uniform bound over defect
patterns, the column sum estimate for the continuum limit and the
convergence by degree. The common radial measure, the beta density
estimate for a column direction and the two translations
in Appendix~\ref{app:growing-density} were also developed with AI
assistance, as were the short-time comparison for the rank-one
mass law, the finite-ring calculations and conditioning on block
endpoints in Lemma~\ref{lem:nb-bridges}. The conditional sign
calculation and the translation proof of the transmission moments
also used AI assistance. The author also used AI to simplify the
row averaging, the overlap estimates, the multiple-hit argument
and the Poisson coupling. AI assistance also covered the derivative
proof of Gaussian duality and the chain Gram matrices.

AI assistance was also used for the introductory examples, the
profile illustration and the calculation for a single eigenvalue.

The additional moment estimates for the bridge and flag measures
and the two-column comparison in Appendix~\ref{app:growing-density}
were also developed with AI assistance.

\begin{quotation}
During this work the author used GPT-6.2 and Claude Opus 5.5. The idea of
basing the analysis on a Kac--Rice formula for eigenpairs was inspired by
discussions with GPT-6.2. Both tools were also used for technical assistance
with the mathematical proofs and for revising the exposition. The author takes
full responsibility for the content.
\end{quotation}
\appendix

\section{Regularity}\label{app:tech}\label{app:nonvanishing}
\emph{Eigenlines and flags.}
Almost surely $X$ has simple spectrum disjoint from that of each
$X^{(i)}$, so every projector entry
$P_j(i,i)=\det(\lambda_jI-X^{(i)})/\chi_X'(\lambda_j)$ is nonzero.
Indeed the discriminant and the corresponding resultants are
nonzero polynomials on the support. Test the symmetric tridiagonal
matrix with diagonal $4,8,\ldots,4N$ and unit off-diagonals.
The recurrence determines each eigenvector from its first entry,
giving simplicity. No entry vanishes, since an interior zero would
give a common eigenvalue of the two subpaths, whose Gershgorin
discs are disjoint across the cut. The cofactor identity now
certifies the resultants. Scalar shifts preserve these properties.

On the ring every $k$ eigenvectors, $k\le W$, also have independent
restrictions to each block. Form the minors of
$\operatorname{adj}(\lambda I-X)e_N$ on the first $k$ rows of
each block using every $k$-subset of roots as columns. The product
of their algebraic squares is symmetric in the roots and hence
polynomial in $X$. At the supported cyclic shift these columns
are nonzero multiples of Fourier modes, giving nonzero Vandermonde
minors. Absolute continuity proves both assertions.

\emph{Rectangular constraints.}
For fixed $z$, deleting any row of $X-zI$ gives a kernel line
with all coordinates nonzero almost surely. Test its signed maximal
minors at the Laplacian of the spanning path, whose row sums vanish
and whose cofactors have modulus one by triangular elimination.
Any prescribed diagonal shifts can be absorbed into $X$.

For fixed lines $r,l$ of positive block masses rotate within blocks
on each side so that all coordinates are nonzero. A dependence
among $(Yr,l^*Y)$ requires $\alpha_a/\bar l_a=-\beta_b/r_b$
on every allowed entry. The bipartite support is connected, so
these ratios are constant. Removing the one relation therefore
gives a nonsingular real Gaussian value. Section~\ref{sec:kacrice-general}
applies in smooth orthonormal frames since derivatives of the frame
multipliers multiply zero at a solution.

\section{A common allocation table for the two Jacobians}\label{app:kernel}

This appendix describes the Jacobian factor $\Phi$ of two laws at once:
the eigenline law of Lemma~\ref{lem:jac}, and the law of the kernel
line of the matrix with one row deleted, which is used in
Sections~\ref{sec:spatial}--\ref{u:multi}. Both are expanded as in
Section~\ref{prf:lem:jac}; for the kernel there is no spectral column.
The expansion is organized as a table of integers, and the main results
are a concentration estimate for the table
(Lemma~\ref{lem:tablelocal}) and the drift estimate~\eqref{eq:drift}.

Let $n$ be the number of blocks. We allow squared shifts $q_i=q$,
except that either or both physical endpoints of a path with a
deleted row may have $q_i=0$. In the conditional law at fixed $u$,
the replacement by $(1-u)q_s$ is in the energy alone: the forced
counts and the surviving mean row still use the original $q_s$.
The energy is $V=\sum_i(\log D_i+3q_i/D_i)$ up to an additive constant,
and as before $\mu_i=e^{x_i}$, $D_i=S_i/\mu_i$, $p_{ij}=\mu_j/S_i$.

\subsection{The omitted direction}
Delete the row $k$ of block $s$, let $R$ be a kernel vector of the
remaining rows with block masses $\mu_i$, and let
$u=|R_k|^2/\mu_s$ be the share of the mass of block $s$ at the deleted
site. Put $t=3q_s/D_s$. For $W\ge2$ the joint density of the
increments $y$ and of $u$ is, up to a constant,
\begin{equation}\label{eq:openlaw}
 e^{-WV+Wtu}\{uJ_D(y)+(1-u)J_T(y)\}\,dy\,(W-1)(1-u)^{W-2}du ,
\end{equation}
where $J_D$ and $J_T$ are the Jacobian factors of two \emph{branches}
defined below. On a ring $dy$ is restricted to $\sum_iy_i=0$.

\emph{Derivation.} Conjugate by an independent Haar unitary in block
$s$, which rotates the deleted direction together with the kernel.
This preserves $u$ and the masses. In the chart
$R_{B_i}=\sqrt{\mu_i}e_1$ the deleted row is then the row in the
direction of a uniform unit vector $o$ of block $s$, with $u=|o_1|^2$;
the law of $|o_1|^2$ is the beta measure $(W-1)(1-u)^{W-2}du$.

The constraint density is that of Step~2 of Lemma~\ref{lem:jac} with
one row fewer in block $s$: it loses one factor $S_s^{-1}$, and its
exponent loses the contribution $3Wq_s|R_k|^2/S_s=Wtu$ of that row.

For the tangent determinant take the regressed array $\mathcal C$ of
Section~\ref{prf:lem:jac} without the spectral column, and project its
output at block $s$ onto $o^\perp$. The regression commutes with this
projection, because the output covariance within a block is a
multiple of the identity. The maximal minors of the projection onto
$o^\perp$ are, up to signs and a common phase, the coordinates of $o$
or their conjugates. Averaging over the phases of these coordinates in
the Cauchy--Binet formula gives
\[
 u\,\E|\det\mathcal C^{(s,1)}|^2+
 \frac{1-u}{W-1}\sum_{h=2}^W\E|\det\mathcal C^{(s,h)}|^2 ,
\]
where the superscript deletes the indicated row. The first term is the
\emph{distinguished} branch $D$, in which the deleted row is the
amplitude row of block $s$, and the second is the \emph{transverse}
branch $T$. After the extraction of the transverse columns the common
mass factor is $S_s/\prod_i\mu_i$.

\subsection{Counting once for both laws}
We describe one term of the expansion of Step~5 of
Lemma~\ref{lem:jac} by a table. Write $\iota_i=\ind{i=s}$ when a row
of block $s$ is deleted and $\iota_i=0$ for the eigenline (this symbol
is used only for the row counts). In block $i$:
\begin{itemize}
\item $l_i$ transverse diagonals are forced, which leaves
$a_i=W-\iota_i-l_i$ rows;
\item $d_i$ of these rows supply amplitude slots (this is $r_i$ in
Lemma~\ref{lem:jac});
\item $b_{ij}$ of the other rows are matched with transverse columns
of block $j\in J_i$.
\end{itemize}
So the matrix $b$ has row sums $a_i-d_i$ and column sums $W-1-l_j$.
At fixed $(l,b)$ the squared determinant contributes, apart from the
common mass term, a quantity proportional to
\begin{equation}\label{eq:tablecommon}
 \tau\,\mathcal D(\mathcal H_\bullet)
 \prod_i\frac{(3Wq_i)^{l_i}}{l_i!}
       \frac{a_i!\,S_i^{d_i}}{d_i!\prod_j b_{ij}!},
 \qquad
 \tau=\begin{cases}a_s/(W-1)&\text{in branch }T,\\1&\text{otherwise}.\end{cases}
\end{equation}
Blocks without rows carry no form. Indeed, the forced diagonals can be
chosen in $\binom{W-1}{l_i}$ ways, each with weight $(3Wq_i)^{l_i}$; at
a transverse deletion this number is $\binom{W-2}{l_s}$, which is
$\binom{W-1}{l_s}$ times $(W-1-l_s)/(W-1)=a_s/(W-1)$. The amplitude
rows can be chosen in $\binom{a_i}{d_i}$ ways, and the remaining rows
and columns are matched by
$\prod_i(a_i-d_i)!(W-1-l_i)!/\prod_{ij}b_{ij}!$ labeled bijections.
Multiplying,
\[
 \binom{W-1}{l_i}\binom{a_i}{d_i}(a_i-d_i)!\,(W-1-l_i)!
 =(W-1)!\,\frac{a_i!}{l_i!\,d_i!},
\]
and the factor $((W-1)!)^n$ is common to all terms.

\emph{The forms.} $\mathcal D(\mathcal H_\bullet)$ is the mixed
discriminant of the forms $\mathcal H_i$, each repeated $d_i$ times,
where $\mathcal H_i$ is~\eqref{eq:groupedrow} with $n_i$ replaced by
the remaining count $a_i$. After a deletion we put $\xi=0$, and in
branch $D$ we drop the mean at $s$. In the outward edge coordinates of
Section~\ref{prf:lem:jac} the forms after deletion are restrictions of
\[
 K_i=\diag(p)+(\beta_i q_i-1)pp^*,\qquad
 p=(p_{ij})_{j\sim i},\qquad \beta_i=3Wp_{ii}/a_i ,
\]
with $\beta_s=0$ in branch $D$. On a ring we impose the constraint
that the increments sum to zero, in globally oriented coordinates.
Equivalently, the rows are realized by independent centered Gaussian
vectors with these second moments, and the restricted determinant is
proportional to $\sum_e\mathcal C_e$, where $\mathcal C_e$ is the
signed maximal minor that omits the edge $e$. For the present we
consider each diagonal term $Q_e=\E|\mathcal C_e|^2$ separately; the
cross terms on the ring are treated in
Appendix~\ref{app:growing-density}.

\emph{A table with equal margins.}
Fix one assignment as in Lemma~\ref{lem:direct}, using the
chosen tree for a diagonal term on the ring. Add a unit to
$b_{ij}$ for each edge supplied by $i$ and owned by $j$, calling
$i$ its \emph{receiver}. Include the spectral slot at $(s,s)$ for
an eigenline, but no dummy slot for a deletion, since the column at
$s$ then already has total $a_s$. The resulting $B$ has both
margins $a_i$. This is a change of variables at fixed slot counts.
As each changed column gains one unit, $1/b_{ij}!=B_{ij}/B_{ij}!$
there. Thus apart from constants, forms, $S_i^{d_i}$ and $1/d_i!$,
\eqref{eq:tablecommon} becomes

\[
 \Pi(l,B)\,\tau\prod_{\rm slots}\frac{B_{{\rm receiver},{\rm owner}}}{W},
 \qquad
 \Pi=\prod_i\PP\{\mathrm{Pois}(Wq_i)=l_i\}
       \PP\{\mathrm{Mult}(a_i;\tfrac13,\tfrac13,\tfrac13)=B_{i\cdot}\}.
\]
Here cells outside the physical graph must be zero, and the powers of
three coming from $(3Wq_i)^{l_i}$ and from the multinomial law combine
to $3^{l_i+a_i}=3^{W-\iota_i}$, a constant. Thus, up to the slot
factors, the table is distributed as independent rows: a Poisson
number of forced diagonals and a uniform allocation of the remaining
rows to the three neighboring blocks, conditioned on the column
margins.

\emph{The slot factors.} On a path after a deletion, and for each
diagonal term on a ring, the receivers of the edges are determined by
$d$ when the term is nonzero, by removing leaves successively;
equivalently, one may sum over signs that choose the receiver of each
edge. The moment contributed by block $i$ is $d_i!$ times the
principal minor of its form on the set $E_i$ of the edges it receives,
which cancels $d_i!$ in~\eqref{eq:tablecommon}. If $a,b$ are the
endpoints of the tree, $\prod_{ij\ {\rm in\ tree}}\sqrt{\mu_i\mu_j}
=\prod_i\mu_i/\sqrt{\mu_a\mu_b}$ and~\eqref{eq:residual} turn the sum over a
branch into, up to the same common factors,
\begin{equation}\label{eq:profilealloc}
 D_s\frac{\mu_s}{\sqrt{\mu_a\mu_b}}
 \sum_{l,B,\mathrm{signs}}\Pi(l,B)\,\tau
 \prod_{\rm edges}\frac{B_{{\rm receiver},{\rm owner}}}{W}
 \prod_i U_i(E_i),\qquad U_i(E)=T_i(E),
\end{equation}
with $T_i(E)$ as in~\eqref{eq:residual} for the coefficients
$\beta_i,q_i$ just specified. Each nonzero $U_i$ has bounded
logarithmic derivatives in the increments at $i$, because its second
factor in~\eqref{eq:residual} is a positive combination of shares. In
the cyclic case, where the omitted edge is $e=(e,e+1)$, the mass
factor in~\eqref{eq:profilealloc} is
\begin{equation}\label{u:masscycle}
 D_s\mu_s/\sqrt{\mu_e\mu_{e+1}} .
\end{equation}

\subsection{Local concentration by conditioning on the two boundary edges}
\begin{lemma}\label{lem:tablelocal}
Fix the masses, a branch if there is one, and any contributing slot
counts in~\eqref{eq:tablecommon}. One may also fix the omitted edge of
a diagonal term, or all signs in~\eqref{eq:profilealloc}. For
$n\le W^2$, $L=\log(2W)$ and $b_0=(1-q)/3$, put
\[
 e_i=W^{-1}\Big[(l_i-Wq)^2+\sum_{j\in J_i}(B_{ij}-Wb_0)^2\Big].
\]
For each fixed $K$ there are $C<\infty$ and $\theta<1$, depending on
$K$ and $\delta$, such that under the normalized table weights, except
with probability $O(W^{-K})$,
\[
 e_i\le C(L+W\theta^{d_i^\partial})\quad\text{for every }i ,
\]
where $d_i^\partial$ is the distance from $i$ to the physical ends,
infinite on a ring.
\end{lemma}
So away from the ends every entry of the table deviates from its
typical value $Wq$ or $Wb_0$ by at most $C\sqrt{WL}$.
\begin{proof}
Write $E(I)=\sum_{i\in I}e_i$. At fixed masses and slot counts,
altering $k$ rows between feasible tables changes the weight
relative to the independent rows $\Pi$ by at most $(CW)^{Ck}$
in either direction. Indeed the slot factors and $\tau$ have
this property, and by~\eqref{eq:spectralrowbound}
\[
 c(\Sigma_i+p_{ii}|\xi|^2)\le\mathcal H_i
 \le CW(\Sigma_i+p_{ii}|\xi|^2)
\]
also after restriction or deletion. Use monotonicity in the
at most three slots per changed row, also for a fixed minor.

Let $F_e$ be the contribution to $E$ of the two cells crossing
edge $e$. We show simultaneously for all intervals $I$ that
\begin{equation}\label{u:localenergy}
 E(I)\le C_K\left(|I|L+\sum_{e\in\partial I}F_e\right),
 \qquad F_{\rm physical}=W ,
\end{equation}
where a physical end counts whenever it belongs to $I$.
First take the whole graph. On feasible rows the Poisson and
multinomial tails up to deviations $W$ give
$\E_\Pi[e^{ce_i}\one_{\rm feasible\ row}]\le C$ for small $c$,
allowing $e^{CW}$ at an end. Here the conditional multinomial
mean differs from $Wb_0$ by at most $(|l_i-Wq|+1)/3$ in the
interior. A reference table takes $l_i=\lfloor Wq_i\rfloor$,
all off-diagonal cells on the graph equal to $\lfloor Wb_0\rfloor$,
and the diagonal from the margins. Its available cells exceed
$c_\delta W$, so all designated slots are feasible for large $W$.
Stirling gives it probability at least
$\exp(-CnL-CW\one_{\rm path})$ under $\Pi$, also at $q=0$.
The weight comparison and exponential Markov inequality now give
\eqref{u:localenergy} with failure probability $O(W^{-K-5})$.

Equal margins make $s'=B_{i,i+1}-B_{i+1,i}$ constant, zero on a
path. On a ring $n(s')^2/W\le2E([1,n])$, so $(s')^2/W\le C_KL$
on the preceding event. For a proper interval condition on this
flux and the exterior rows, which fix both cells of each boundary
edge. If each nonphysical boundary has $F_e\le\varepsilon W$,
use the same reference inside with internal forward and backward
cells $\lfloor Wb_0\rfloor$ and $\lfloor Wb_0\rfloor-s'$.
The margins agree and all available cells remain comparable to
$W$ for small fixed $\varepsilon$. The logarithmic cost under
$\Pi$ is at most the right side of~\eqref{u:localenergy} by
Stirling and the quadratic entropy bound on a compact subsimplex,
since the flux costs $O(|I|(s')^2/W)$. The same comparison on
$|I|$ rows gives conditional failure $O(W^{-K-5})$ whenever
the conditioning data meet these bounds. Take a union bound
over $O(n^2)$ intervals.

This already implies~\eqref{u:localenergy} for arbitrary boundaries.
If one fails the threshold, enlarge $I$ across failing edges until
the estimate applies, possibly on the whole graph. Each of the
$k$ added vertices crosses a distinct edge costing more than
$\varepsilon W$, all but at most two charged entirely outside $I$.
Hence
\[
 E(I)\le C_K((|I|+k)L+2W)-(k-2)_+\varepsilon W
       \le C'_K(|I|L+W).
\]
The original failing boundary pays for $W$.

Finally take the balls $I_t$ of integer radius $t$ about $i$.
The nonphysical boundary cells of $I_{t+1}$ lie entirely in
$I_{t+2}\setminus I_t$. Thus~\eqref{u:localenergy} there gives,
after moving the inner energy to the left,
\[
 E(I_t)\le \rho E(I_{t+2})+
 C_K\big((t+1)L+W\one_{t+1\ge d_i^\partial}\big),\qquad \rho<1 .
\]
This remains true when a ball fills the graph. Iterate from zero
and sum the geometric series to obtain the claim.
\end{proof}

\subsection{The drift from a single conditional mean}\label{app:reflection}
Consider~\eqref{eq:profilealloc} on a path with a deletion in block
$s$, in either branch. For $j<s$ put $w=\one_{[j,s)}$, $d=s-j$.
On the box~\eqref{eq:seedcube} we estimate $\partial_w\log\Phi$
for the branch Jacobian by averaging the logarithmic derivatives
of the positive terms in~\eqref{eq:profilealloc}. Write $\E$ for
expectation on tables and receivers with those weights at fixed
masses. Write $\sigma_e=1$ if edge $(e,e+1)$ is received on the left
and $-1$ otherwise, and $m_e=\E\sigma_e$.

At a flat interior vertex with $a_i/W=1-q$, the factor
$U_i(E_i)$ in~\eqref{eq:residual} is $w_l=1+\alpha l/3$, where
$\alpha=q/(1-q)-1$ and
$l=\one_{\sigma_{i-1}=-1}+\one_{\sigma_i=1}$.
Thus for successive signs in the order $(+,-)$ the vertex weights are
$\left(\begin{smallmatrix}w_1&1\\w_2&w_1\end{smallmatrix}\right)$.
If the two cell choices on edge $e$ also have equal weight, conditioning
on its neighbors $a,b\in\{\pm1\}$ gives mean
\[
 \rho(a+b)/2,\qquad
 \rho=\frac{w_1^2-w_2}{w_1^2+w_2}\in[0,1-c_\delta].
\]
Indeed opposite neighbors give equal weights, and two plus signs
give odds $w_1^2:w_2$. Here $w_1^2-w_2=\alpha^2/9$ and $w_2\ge1/3$.

Let $u_e=\eta_W+\theta^{d_e}$ with $d_e$ as in~\eqref{eq:seedcube}
and $\theta<1$ sufficiently close to one. We claim
\begin{equation}\label{eq:driftaverage}
 m_e=\tfrac12\rho(m_{e-1}+m_{e+1})+O_\delta(u_e)
 \qquad (m_0=m_n=0).
\end{equation}
Condition on $(l,B)$ and every other sign. Only the two adjacent
vertex factors and the cell chosen by this edge enter the odds.
By Lemma~\ref{lem:tablelocal} with $K=3$, applied first at fixed
signs and then averaged, the scaled cells are $b_0+O(u_e)$ and
the adjacent $a_i/W$ are $1-q+O(u_e)$ except with probability
$O(W^{-3})$. For small $u_e$ both choices are feasible, since
the margins are independent of the signs and each owner column
loses at most one unit. The three factors are smooth perturbations
of strictly positive weights by~\eqref{eq:seedcube}. This proves
\eqref{eq:driftaverage} after averaging. For $u_e$ bounded below
the claim is trivial. Summing absolute values over $j\le e<s$
costs only two boundary terms, so
$(1-\rho)\sum_{e=j}^{s-1}|m_e|\le C_\delta(1+d\eta_W)$.

Finally $\partial_w(x_s-(x_1+x_n)/2)=d/2$ and
$|\partial_w\log D_s|\le1$ in the prefactor of~\eqref{eq:profilealloc}. At $j<i<s$ the two
outward log ratios move at speeds $-1,1$. At flat masses
$p_{ii}'=\beta_i'=0$, so~\eqref{eq:residual} gives
\[
 \partial_w\log U_i(E_i)
 =\left(\tfrac12+\frac{\alpha}{3w_1}\right)
      \frac{\sigma_{i-1}+\sigma_i}{2}
\]
at the reference counts. Indeed the two contributions cancel
unless exactly one edge is received. The same local comparison
costs $O_\delta(u_i)$ in expectation, using the uniform derivative
bound following~\eqref{eq:profilealloc} on the exceptional set and
at $j,s$. Summing and using the bound on $\sum |m_e|$ gives
\begin{equation}\label{eq:drift}
 \partial_w\log\Phi=d/2+O_\delta(1+d\eta_W).
\end{equation}
This holds also for positive mixtures with mass-independent coefficients.

\section{Comparing the spectral column with a marked row}\label{app:growing-density}
\begin{proposition}[One-point estimates]\label{u:onemean}\label{prop:growing-density}
The rate in \eqref{eq:bulk-density-limit} holds.
On either the ring or the ordinary path, for $m=nW$ with
$n/W\to\infty$ and $n\le W^{5/3}$, the per-site intensity tends to
$1/\pi$ uniformly on compact bulk disks.
\end{proposition}

\emph{Strategy.} Let $F(q)$ be the expected fraction of eigenvalues
with $|\lambda|^2\le q$, on either graph. By rotation invariance
and~\eqref{eq:radialmark},
\[
 F'(q)=\pi\nu(z),\qquad 1-F(q)=\pi\sigma_z(1),\qquad q=|z|^2 ,
\]
with the right derivative at $q=0$. The densities are continuous, by
averaging over the independent scalar shift of
Section~\ref{subsec:intensity}. For the uniform law on the disk,
$F(q)=q$ and $F'=(1-F)/(1-q)$. We show that this differential equation
holds approximately. The two quantities $\nu$ and $\sigma_z(1)$ are
Kac--Rice integrals that differ in one column of the Jacobian only:
the spectral column for $\nu$, and a random column for $\sigma_z(1)$.
We compare them at the same $q$ and at fixed masses and tables, and
then integrate the equation. Put $L=\log(2W)$ and $\eta=\sqrt{L/W}$.

\subsection{Regularity of the two mass profiles}\label{u:scores}
For any fixed $c_0>0$ and $c_0 W\le n\le W^2$, with exceptional probability $O_A(W^{-A})$ for
every fixed $A$, the right eigenline and the kernel line obtained by
deleting one row both satisfy
\begin{equation}\label{eq:regboth}
 |y_e|\le C_A(\eta+\theta^{d_e^\partial}),\qquad
 \min_i(1-3q/D_i)\ge c_\delta ,
\end{equation}
where $0<\theta<1$ and $d^\partial$ is the distance to the physical
ends, infinite on a ring.

\emph{One tail estimate for both laws.}
For a deleted row first condition on the branch and share $u$
in~\eqref{eq:openlaw}, so $q_s=(1-u)q$ at the exceptional site $s$.
For eigenlines put $u=0$. For either score,~\eqref{eq:rough}
and~\eqref{eq:scoretail} in the coordinate directions give
\[
 \PP\{\|g\|_\infty>C\sqrt{v/W}\}\le 2ne^{-v},\qquad v\ge1 ,
\]
using the projection and weighted sum identity after~\eqref{eq:scoretail}
on a ring. Take $\log(2n)\le c_2W$ and $v=4c_2W$ with $c_2$ small.
Lemma~\ref{lem:edgescore} then gives $1-3q_s/D_s\ge c_\delta$
except with probability $e^{-3c_2W}$, uniformly in $u$ for sufficiently
long graphs.

In each nonzero branch set $t=3q/D_s\le3$ and
$\mathsf Z(u)=\int e^{-WV+Wtu}J\,dy$ with $V$ at the original $q$.
Thus $(1-u)(\log\mathsf Z)'=W\E_u[(1-u)t]\in[0,W(1-c_\delta/2)]$.
For $a=0,1$ in branches $T,D$ respectively the share density
before normalization satisfies
\[
 u^a(1-u)^{W-1-a}\le
 u^a(1-u)^{W-1-a}\mathsf Z(u)/\mathsf Z(0)
 \le u^a e^{-cWu}.
\]
The lower bound integrates to at least $cW^{-1-a}$ on $[0,1/W]$.
Hence $\PP(Wu>v)\le Ce^{-cv}$ and
$\E_{\ext}(q/v_i)=\E Wtu\le C$ for $i\in B_s$.

Restoring $q$ changes the score by $O(u)$. For $n\le W^2$ take
$v=C_A\log W$ in both tails and apply Lemma~\ref{lem:edgescore}
again, now with only physical ends exceptional. This proves
\eqref{eq:regboth} and~\eqref{u:reg}. For longer paths take
$v=4c_2W$ in the score bound and restrict to $u\le u_*$ for
a fixed small $u_*$. Choose $u_*$ and then $c_2$ so that the
restored score is at most $g_\delta$ and $Ce^{-cWu_*}\le e^{-2c_2W}$.
Thus for $\log(2n)\le c_2W$ we also have

\begin{equation}\label{eq:longpathscore}
 \PP\{\max_e3q/D_e>1-c_0\}\le e^{-c_2W},\qquad
 \E_{\ext}(q/v_i)\le C .
\end{equation}

\subsection{Two column insertions}
For a real block multiplier $x$ let $\nu[x]$ use $x_i$ times
the original spectral column on $B_i$. Let $\sigma_i$ use the
independent column of variance $S_i$ supported on $B_i$.
The replacement rule in Lemma~\ref{lem:density} and the block
sum of~\eqref{eq:rowmark} give
\begin{equation}\label{eq:insert}
 \nu[x]=\nu\,\E_{\mathsf Q_z^{\rm RL}}
 \left|\frac{\sum_i x_i L_{B_i}^*R_{B_i}}{L^*R}\right|^2,\qquad
 \sigma_i=\nu\,\E_{\mathsf Q_z^{\rm RL}}\Omega_i\le \frac1{\pi n}.
\end{equation}

Thus $\sum_i\sigma_i=\sigma_z(1)$, $\nu[\ones]=\nu$, and
$\sqrt{\nu[\cdot]}$ is a seminorm. For $|x_i|\le1$ supported on
$I$, Cauchy--Schwarz and $\mu_i\le S_i$ give, also restricted to
any right-mass event,
\begin{equation}\label{eq:ends}
 \nu[x]\le3W|I|\sum_{i\in I}\sigma_i .
\end{equation}

\emph{A generating polynomial.} We now fix the masses and the forced
counts $l_i$ of Appendix~\ref{app:kernel}. Set $a_i=W-l_i$ and
$\beta_i=3Wp_{ii}/a_i$, and introduce formal variables $t_i$, with
$w_i=S_it_i$ and $\bar w=\sum_iw_i$. Orient each edge $e=(i,j)$
forward. Let $K_i$ be the edge part of the
form~\eqref{eq:groupedrow} in the coordinates of the oriented edges;
relative to the outward convention of Appendix~\ref{app:kernel} the
left edge at $i$ changes sign. Put $K=\sum_iw_iK_i$ and
\[
 (\mathsf H,R_*)=\begin{cases}
  (\det K,\operatorname{adj} K)&\text{on a path},\\
  [u]\big(\det(K+u\ones\ones^t),\operatorname{adj}(K+u\ones\ones^t)\big)
    &\text{on a ring},
 \end{cases}
\]
where $[u]$ extracts the coefficient of $u$. On the ring replace the last increment by the sum of all increments.
This change has determinant one and puts $u$ only in the last
diagonal, imposing zero sum upon extraction.

For $P$ homogeneous of degree $n$ define $\langle P\rangle$ by
taking
\begin{equation}\label{eq:coeff}
 [t_1^{a_1}\cdots t_n^{a_n}]\ P(t)
 \prod_{j=1}^n\frac{(\sum_{i\in J_j}t_i)^{a_j-1}}{(a_j-1)!},
\end{equation}
multiplying by $\prod_i(3Wq)^{l_i}a_i!/l_i!$, summing over $l$ and
integrating with~\eqref{eq:tablecommon} including normalization per
site. Indeed $[t^d]\det(\sum_i t_i\mathcal H_i)$ is the mixed
discriminant with multiplicities $d_i$ divided by $\prod_i d_i!$.
The remaining factors assign the $a_j-1$ transverse columns with
weights $\prod_{ij}1/b_{ij}!$, fixing the row totals by extraction
as in Appendix~\ref{app:kernel}.

In~\eqref{eq:groupedrow} replace $\xi$ by $x_i\xi$.
Since $\bar\alpha_i-\alpha_i$ has forward and backward coefficients
$p_{i,i+1},-p_{i,i-1}$, the spectral diagonal is
$\sum_iw_i\beta_ix_i^2$ and the mixed column is $-z\mathsf g$
up to conjugation. For the independent insertion instead omit
$\xi$ in the mean and add $S_i|\xi|^2$ to each surviving row in
block $i$. The same averaging applies even at $a_i=1$, since two
copies of the rank-one mean vanish. The spectral entry is then
$w_i$ with no mixed column or extra row count, by~\eqref{eq:coeff}.
Expansion in the spectral slot gives

\begin{align}
 \sigma_i&=\langle w_i\mathsf H\rangle,\qquad
 \nu[x]=\Big\langle\mathsf H\sum_i w_i\beta_i x_i^2
 -q\,\mathsf g^t R_*\mathsf g\Big\rangle,
 \label{eq:column}\\
 \mathsf g_e&=\mu_j\beta_i x_i t_i-\mu_i\beta_j x_j t_j,\qquad e=(i,j).
 \nonumber
\end{align}
The first term of $\nu[x]$ is the \emph{diagonal term} and the second
the \emph{cofactor term}. Our aim is to approximate the diagonal term by $\sigma_z(1)/(1-q)$
and to show that the two ends of each edge nearly cancel in the
cofactor term.

\subsection{Two column choices at each edge}\label{subsec:switch}
Set $x_i=1$ except in a fixed layer at each physical end of a path,
where $x_i=0$. Call $i$ active when $x_i=1$.
Write $\zeta_e=w_i+w_j$ for $e=(i,j)$ and
$\Delta_A=\det K_{A^c,A^c}$, using $\Delta_e,\Delta_{ef}$ for
one or two deletions. Write $\preceq$ for coefficientwise comparison
and $|P|_{\rm c}$ for the polynomial of absolute coefficients.
In this proof $R=R_*$ and $g=\mathsf g$ in~\eqref{eq:column}.

Restrict first to the regular masses of \eqref{eq:regboth}, for which adjacent ratios
are bounded above and below. This costs $O(W^{-A})$ for any prescribed
$A$ in the two positive integrals by \eqref{eq:insert}--\eqref{eq:ends}, choosing their
exceptional probabilities sufficiently small. Every $K_i$ dominates
$cI$ on its support, since $\diag(p)-pp^t\ge p_{ii}\diag(p)$.
By expanding in rank-one summands all principal determinants have
nonnegative coefficients, and the coefficients of $R$ are positive
semidefinite. For the latter assertion test against a vector $v$ by
adding $hvv^*$ and extracting $[h]$, or $[hu]$ on the ring.
Extracting a single coordinate summand in a determinant gives
\begin{equation}\label{eq:ip-coordinate}
 \zeta_e R_{ee}\preceq C\mathsf H,\qquad
 \zeta_e\Delta_e\preceq C\det K,\qquad
 \zeta_e\Delta_{ef}\preceq C\Delta_f\quad(e\ne f).
\end{equation}
Indeed one can split off $c\zeta_e\,{\bf e}_e{\bf e}_e^t$ from the
pencil, retaining positive semidefinite coefficients. Deleting $e$
erases precisely that summand.

\emph{Grouping the two column choices.}
Use $\varepsilon_i=\eta+\theta^{d_i^\partial}$ with the end term zero on a ring
and $\theta<1$ taken sufficiently close to one, and
$\varepsilon_e=\max_{i\in e}\varepsilon_i$.
Call a table typical if $|l_i-Wq|$ and all
$|b_{ij}-W(1-q)/3|$ are bounded by $C_AW\varepsilon_i$.
Enlarged typical sets use fixed multiples of this constant.
By Lemma~\ref{lem:tablelocal} this cutoff in $\bar w\mathsf H$ costs $O(W^{-A})$.
Indeed, with a fixed marked slot the remaining slots assign to a tree,
and the equal-margin table differs by at most one in each cell.
At fixed multiplicities this follows by expanding a nonzero minor
in the edge columns. The remaining local forms are comparable to
$\diag(p)-pp^t$ up to polynomial factors for each modified site
and have fixed ranges, as required by the table comparison.
Consequently the same tail estimate, up to a polynomial loss, holds
even for the unsigned expansion of the second term in \eqref{eq:column}, since
\[
 |g_e|_{\rm c}\preceq CW\zeta_e,\qquad
 2|R_{ef}|_{\rm c}\preceq R_{ee}+R_{ff},\qquad
 \sum_{e,f}\zeta_e\zeta_f|R_{ef}|_{\rm c}\preceq Cn\bar w\mathsf H
\]
by \eqref{eq:ip-coordinate}. These comparisons hold before summing the tables at fixed
powers of $t$. The diagonal term has the same property. We may thus
discard even a boundary strip of any fixed number of cells in the
cutoff by first choosing its threshold twice as large as needed.

At active sites $\beta_i=(1-q)^{-1}+O(\varepsilon_i)$ on the enlarged
set, by choosing the fixed end layer sufficiently wide. The first
term of \eqref{eq:column} is $\sigma_z(1)/(1-q)+O(\eta+1/n)$ since
$\sum\varepsilon_i\sigma_i=O(\eta+1/n)$. For the other term we obtain
\begin{equation}\label{eq:ip-switch}
 |\ipbracket{g^t Rg}|\le
 C\left\langle\sum_{e,f}\varepsilon_e\varepsilon_f z_e z_f |R_{ef}|_{\rm c}
 \right\rangle_+ +O(W^{-5}),\qquad
 z_e=\sum_{i\in e} x_iw_i ,
\end{equation}
where the brackets on the right restrict to regular masses and an
enlarged typical set.

To see this fix a monomial of $R_{ef}$. If both ends of
$e=(i,j)$ are active, switch from $t_i$ to $t_j$ by adding
$D_e=E_{ii}-E_{ji}$ to the table. This preserves column sums,
restores row sums and gives unsigned ratio
\[
 r_e(b)=\frac{\mu_i\beta_j}{\mu_j\beta_i}\frac{b_{ji}}{b_{ii}+1}
       =1+O(\varepsilon_e).
\]
Distinct edges use distinct columns, so relative to the first
weight the signed sum factors as $(1-r_e)(1-r_f)$.
For $e=f$ add $r_e(b)[r_e(b+D_e)-r_e(b)]=O(W^{-1})$
since the cells are of order $W$. A crossing edge has just one
choice and $\varepsilon_e\gtrsim1$. This gives the required product
bound, since each first coefficient is $O(z_e)$ coefficientwise.
Incomplete groups lie in the discardable boundary strip.

\subsection{The same minor calculation for both graphs}
For edges meeting active sites, there is a $\rho<1$ such that
on the enlarged typical set
\begin{align}
 \text{path:}\quad |R_{ef}|_{\rm c}
  &\preceq C\rho^{\dist(e,f)}\Delta_e, \label{eq:ip-path}\\
 \text{ring:}\quad \sum_e\Delta_e&\preceq C\mathsf H,\nonumber\\
 |R_{ef}|_{\rm c}
  &\preceq C\rho^{\dist(e,f)}\sum_{a\ne e}\Delta_{ea}
       +C\one_{e\ne f}\Delta_{ef}. \label{eq:ip-ring}
\end{align}
The last term of \eqref{eq:ip-ring} is omitted for $e=f$.

Fix $t^d$ and take $d_i$ independent real Gaussian rows of covariance
$S_iK_i$ at each $i$. By determinant expansion the coefficients
of the signed minors with $r$ deletions are the Gram matrix of the
signed maximal minors of these rows (ordering the omitted columns
first) divided by $\prod_i d_i!$.
In particular the diagonal gives $[t^d]\Delta_A$. For $r=1$ we get
$\operatorname{adj}K$, and for $r=2$ adjoining a final row $\one^t$
gives $R$ on the ring.

Join consecutive edge columns across each interior vertex with
one row. Two rows force both columns and contribute their local
determinant, and a row at a physical end forces its column.
No chain closes since there are fewer rows than columns.
A chain of $h$ edges has $h-1$ joining rows, so either one end
is forced or exactly one column must be omitted. In either case
the remaining choices are unique. Discarding zero minors leaves
$r$ free chains. Group their columns consecutively. By independence
the Gram matrix factors, up to a common positive scalar, as the
tensor product of their signed one-omission Gram matrices $G$.

Moving the omission by one changes only one row choice. Hence
$G_{ab}/G_{aa}$ is the product along the segment of signed
off-diagonal to diagonal ratios. At active vertices the local
forms are close to the flat form with equal diagonals and absolute
correlation $|\lambda-1|/(2+\lambda)<1$, $\lambda=q/(1-q)$.
Thus $|G_{ab}|\le\rho^{|a-b|}G_{aa}$ on active segments, proving
\eqref{eq:ip-path} since the intervening vertices are active.
Also on a ring $h(G)=\one^tG\one\asymp\tr G$. For the lower bound
normalize the vectors to unit length. Their correlations multiply,
so subtracting from each its projection on its predecessor gives
orthogonal vectors of squared length at least $1-\rho^2$.
The change has norm at most two, whence $G\ge c\diag G$.

This proves the trace bound for $r=1$ on a ring. For $r=2$ let
$g_j=G_j\one$, $h_j=h(G_j)$. Expanding in the added row gives,
on the free columns and with the common scalar suppressed,
\[
 [t^d]R=
 \begin{pmatrix}h_2G_1&-g_1g_2^t\\-g_2g_1^t&h_1G_2\end{pmatrix}.
\]
Indeed for signed minor vectors $a,b$ the new vector is
$(a\one^tb,-b\one^ta)$ up to overall sign. Now $|(g_j)_e|\le
C(G_j)_{ee}$, and $(G_1)_{ee}(G_2)_{ff}$ gives the diagonal
for deletions $e,f$ in distinct chains. The diagonal and off-diagonal
blocks give the two terms of~\eqref{eq:ip-ring} respectively.

On a path combine \eqref{eq:ip-path} with \eqref{eq:ip-coordinate}, spending the factor $z_e$ on
$\Delta_e$ and summing the geometric kernel in $e$.
The result in \eqref{eq:ip-switch} is $O(\sum_f\varepsilon_f\ipbracket{z_f\mathsf H})+O(W^{-5})
=O(\eta+1/n)$. On a ring the first term of \eqref{eq:ip-ring} works the same way
using $\zeta_e\Delta_{ea}\preceq C\Delta_a$. The second uses
$\zeta_e\zeta_f\Delta_{ef}\preceq C\det K$. Thus the remaining bound is
\begin{equation}\label{eq:ip-error}
 C\eta^2\left(\ipbracket{\bar w\mathsf H}+n^2\ipbracket{\det K}_+\right)+O(W^{-5}).
\end{equation}

\subsection{Pairing opposite translations on a ring}
We claim that
\begin{equation}\label{eq:ip-average}
 nJ\ipbracket{\det K}_+\le C\ipbracket{\bar w\mathsf H},\qquad J=\min(n,W).
\end{equation}
For each $e_i=(i,i+1)$,
\begin{equation}\label{eq:ip-origin}
 \det K\preceq C(w_i+w_{i+1})\Delta_{e_i}.
\end{equation}
Indeed on the typical set replace $K_i,K_{i+1}$ by identity
forms on their supports. This changes every principal minor
coefficient by bounded factors, by uniform ellipticity on these supports, positivity
of mixed discriminants and degree at most two in either variable.
Column $e_i$ now decouples with diagonal $w_i+w_{i+1}$.

Fix $c_d=[t^d]\det K$ and a typical table $b$ of weight
$p(b)=\prod(b_{uv}!)^{-1}$. For an arc $i\to a=i+j$, $0\le j<J$,
apply~\eqref{eq:ip-origin} at \emph{both} ends to this same $d,b$.
At $i$ the right side marks $h=i$ or $i+1$ with weight
$S_h[t^{d-\mathbf e_h}]\Delta_{e_i}$. Move this mark to $i$
if necessary, then along the arc to $a$. From $a$ do the reverse.
As in~\eqref{eq:ip-switch}, use $D_u=E_{uu}-E_{u+1,u}$ for a
forward move and $-D_u$ backwards. This preserves column sums and
compensates the changed row demands. The arc gains are
\[
 A=\frac{S_a}{S_i}\prod_{u=i}^{a-1}\frac{b_{u+1,u}}{b_{uu}+1},
 \qquad B=\frac{S_i}{S_a}\prod_{u=i}^{a-1}\frac{b_{uu}}{b_{u+1,u}+1}.
\]
The preliminary move costs a bounded factor by adjacent mass
ratios and changes at most one factor of the gain. Each cell
changes by at most two. Since $AB\ge e^{-Cj/W}\ge c$, the two
directions together give at least $c'c_dp(b)$.

Sum over the $nJ$ arcs. In $\bar w\sum_e\Delta_e$ the deleted
edge identifies the origin, the final mark and direction fix $j$,
and choosing $h$ recovers $d,b$ by reversal. Thus multiplicity is
bounded. Enlarge the cutoff by two and use~\eqref{eq:ip-ring}
to obtain~\eqref{eq:ip-average}.

\subsection{Integration of the radial equation}
The ring error in \eqref{eq:ip-error} is $O(\eta^2(1+n/J))$. Add the diagonal
error. On a path \eqref{eq:ends} gives $\nu[\one-x]=O(W/n)$.
Since $\nu[x]=O(1)$, the seminorm inequality
$|\sqrt{\nu}-\sqrt{\nu[x]}|\le\sqrt{\nu[\one-x]}$
gives a further $O(\sqrt{W/n})$ error.
Thus $\nu=\sigma_z(1)/(1-q)$ up to the indicated errors.
By \eqref{eq:radialmark} the expected radial distribution function $F(q)$ satisfies
$F'=\pi\nu$, $1-F=\pi\sigma_z(1)$. Integrate
$((F-q)/(1-q))'=(F'-(1-F)/(1-q))/(1-q)$ from zero and substitute
back. Thus for $c_0W\le n\le W^2$ we obtain
\begin{equation}\label{eq:longringdirect}
 \sup_{z\in K_\delta}|\pi\nu_{W,nW}(z)-1|\le C_{\delta,c_0}
 \begin{cases}
  \sqrt{L/W}+\sqrt{W/n}, &\text{on a path},\\
  \sqrt{L/W}+nL/W^2, &\text{on a ring}.
 \end{cases}
\end{equation}
This proves the path assertion. The exchange identity
\eqref{eq:field-exchange} makes the critical limit independent of
this density estimate.
For longer rings use the existence estimate in Lemma~\ref{lem:density},
which uses only \eqref{eq:pinnedmass} and \eqref{eq:pinlocal}.
For $n\ge n_0=\lceil BWL\rceil$ the distance of either density
$\nu_{W,nW}$ or $\nu_{W,n_0W}$ to $\nu_W$ is bounded above by
$CW^Ae^{-cn_0/W}=O(W^{-6})$ if $B$ is large.
Since $n_0L/W^2=O_B(L^2/W)$ this gives
\begin{equation}\label{eq:improvedring}
 \sup_{n\ge W}\ \sup_{z\in K_\delta}
 |\pi\nu_{W,nW}(z)-1|
 +\sup_{z\in K_\delta}|\pi\nu_W(z)-1|
 \le C_\delta\sqrt{\log(2W)/W}.
\end{equation}
This completes the proof of Proposition~\ref{prop:growing-density}.

\end{document}